\documentclass[11pt,a4paper]{article}
\usepackage[T1]{fontenc}
\usepackage{lmodern,amsmath,amssymb,amsthm,mathtools,mathrsfs,geometry,microtype}
\usepackage[numbers,sort&compress]{natbib}
\usepackage[title,titletoc]{appendix}
\usepackage{enumitem}
\usepackage[hidelinks]{hyperref}
\hypersetup{pdfauthor={Pei-Sen Li, Jie Xiong, Xu Yang}}
\numberwithin{equation}{section}
\newcommand{\R}{\mathbb R}
\newcommand{\E}{\mathbb E}
\newcommand{\Pp}{\mathbb P}
\newcommand{\e}{\mathrm e}
\renewcommand{\d}{\mathrm d}
\newcommand{\1}{\mathbf1}
\newcommand{\MF}{\mathcal M_F(\R)}
\newcommand{\Cc}{C_c(\R)_+}
\newcommand{\norm}[1]{\left\lVert#1\right\rVert}
\newcommand{\ip}[2]{\left\langle#1,#2\right\rangle}
\newcommand{\condHone}{\hyperlink{condition-H1}{\textnormal{\textbf{(H1)}}}}
\newcommand{\condHtwo}{\hyperlink{condition-H2}{\textnormal{\textbf{(H2)}}}}
\newcommand{\condCone}{\hyperlink{condition-C1}{\textnormal{\textbf{(C1)}}}}
\newcommand{\condCtwo}{\hyperlink{condition-C2}{\textnormal{\textbf{(C2)}}}}
\newcommand{\condCthree}{\hyperlink{condition-C3}{\textnormal{\textbf{(C3)}}}}

\DeclareMathOperator{\Lip}{Lip}
\DeclareMathOperator{\clamp}{clamp}
\newtheorem{theorem}{Theorem}[section]
\newtheorem{lemma}[theorem]{Lemma}
\newtheorem{proposition}[theorem]{Proposition}
\newtheorem{corollary}[theorem]{Corollary}
\theoremstyle{plain}
\newtheorem{definition}[theorem]{Definition}
\theoremstyle{remark}

\title{Well-posedness and particle approximation\\
for a stochastic heat equation\\
with density-dependent branching noise}
\author{Pei-Sen Li\thanks{\raggedright School of Mathematics and Statistics,
Beijing Institute of Technology, Beijing, China.
\mbox{E-mail: \href{mailto:peisenli@bit.edu.cn}{\nolinkurl{peisenli@bit.edu.cn}}.}}
\and Jie Xiong\thanks{\raggedright Department of Mathematics and SUSTech International
Center for Mathematics, Southern University of Science and Technology,
Shenzhen, China.
\mbox{E-mail: \href{mailto:xiongj@sustech.edu.cn}{\nolinkurl{xiongj@sustech.edu.cn}}.}}
\and Xu Yang\thanks{\raggedright School of Mathematics and Information Science,
North Minzu University, Yinchuan, China.
\mbox{E-mail: \href{mailto:xuyang@mail.bnu.edu.cn}{\nolinkurl{xuyang@mail.bnu.edu.cn}}.}}}
\date{}
\begin{document}
\makeatletter
\let\standardfnsymbol\@fnsymbol
\renewcommand{\@fnsymbol}[1]{%
  \ifcase#1\or\textdagger\or\textasteriskcentered\or\textdaggerdbl
  \else\standardfnsymbol{#1}\fi}
\maketitle
\let\@fnsymbol\standardfnsymbol
\makeatother

\begin{abstract}
We establish existence and uniqueness in law of nonnegative weak solutions
to the stochastic heat equation
\[
 \partial_t u=\frac12\partial_{xx}u+\sqrt{uG(x,u)}\,\dot W
\]
on $\R$, where $\dot W$ is space-time white noise and $G$ is bounded,
continuous, strictly positive,
and locally Lipschitz in space uniformly on bounded density intervals.

We construct nonnegative weak solutions by approximation with interacting
critical branching random walks. To prove uniqueness in law, we construct
auxiliary diffusions on finite lattices and obtain derivative estimates
for their backward equations, uniformly in the lattice spacing.
These estimates yield common lower and upper bounds for the joint Laplace
transforms of arbitrary weak solutions; spatial rescaling and short-time
semigroup estimates then show that these bounds coincide.
\end{abstract}


\tableofcontents

\section{Introduction}\label{sec:introduction}
We consider the stochastic heat equation
\begin{equation}\label{eq:spde}
 \partial_t u_t(x)=\frac12\partial_{xx}u_t(x)
       +\sqrt{u_t(x)G(x,u_t(x))}\,\dot W(t,x),
       \qquad t>0,\ x\in\R,
\end{equation}
where $\dot W$ is space--time Gaussian white noise and
$G:\R\times[0,\infty)\to[0,\infty)$ is a nonnegative function.
Weak solutions of \eqref{eq:spde} are defined in
Definition~\ref{def:solution} below.

\par\begingroup
When $G\equiv c>0$, \eqref{eq:spde} reduces to the
Konno--Shiga--Reimers equation~\cite{KonnoShiga1988,Reimers1989} for the
density of one-dimensional super-Brownian motion, which arises as the
measure-valued scaling limit of a system of independently branching
Brownian particles (Perkins~\cite[Theorem~II.5.1(c)]{Perkins2002}).
With this constant branching rate, the branching property yields
exponential duality through a deterministic
log-Laplace equation, giving uniqueness in law for nonnegative solutions of
\eqref{eq:spde} (Konno and Shiga~\cite{KonnoShiga1988}; see also
Perkins~\cite[Corollary~III.4.3(a)]{Perkins2002}).

In an interacting system, particles can influence one another, so a
particle's branching rate may depend on the current population.
Perkins~\cite[Section~V.5, pp.~313--314]{Perkins2002} formulated a
measure-valued martingale problem with population-dependent branching rates
and noted that uniqueness in law was open in general.
On a countable state space, Bass and Perkins~\cite{BassPerkins2004}
proved uniqueness in law for a class of super-Markov chains with
H\"older continuous, population-dependent branching rates.
{Ji, Xiong and Yang~\cite{JXY2023} proved uniqueness in law for
a class of population-dependent branching rates that are constant on each
interval of a fixed finite partition of $\R$.}
{Mytnik, Perkins and Sturm~\cite[Introduction]{MPS2006}
noted that scaling limits of critical branching particle systems with local
branching rate $\gamma(u_t(x))$ lead to the noise coefficient
$\sqrt{u\,\gamma(u)}$.}
In \eqref{eq:spde} we consider general local branching rates
of the form $G(x,u_t(x))$, allowing explicit dependence on $x$.

Proving uniqueness in law for \eqref{eq:spde} faces two basic obstacles.
First, for continuous $G$ with $G(x,0)>0$, the noise coefficient exhibits
square-root behavior near zero, placing \eqref{eq:spde} outside standard
Lipschitz uniqueness theory~\cite[Chapter~3]{Walsh1986}. Second, once $G$ depends on the density, the
branching property fails and the deterministic log-Laplace equation no
longer closes. Mytnik~\cite{Mytnik1998} proved uniqueness in law
for $G(x,r)=r^{2\gamma-1}$ ($1/2<\gamma<1$) via an approximate random dual.
Nakashima~\cite[Theorem~2.1]{Nakashima2015} used exponential
duality to prove uniqueness in law for the affine rate $G(x,r)=a+br$,
$a,b>0$, arising from branching random walks in a random environment.
Both duality arguments rely on special algebraic structure and do not apply
to general $G(x,r)$. In fact, Mueller, Mytnik and
Perkins~\cite[Example~2]{MuellerMytnikPerkins2014} noted that uniqueness in
law for \eqref{eq:spde} remained open even for nonconstant smooth $G(x,r)$
bounded between two positive constants.

In this paper, we bypass duality by combining Laplace comparison bounds
with short-time semigroup estimates to prove uniqueness in law for
\eqref{eq:spde} (Theorem~\ref{thm:main}; the proof strategy is outlined
in Subsection~\ref{sec:strategy}). Our conditions \condHone{} and \condHtwo{}
below relax the assumptions in \cite[Example~2]{MuellerMytnikPerkins2014}
by dropping both smoothness and the uniform positive lower bound.
\par\endgroup

\subsection{Main results}\label{sec:main-results}

\begin{samepage}
We introduce the following two conditions on $G$.\par\nopagebreak

\noindent\hypertarget{condition-H1}{\textbf{(H1)}} The nonnegative function $G$ is continuous on
$\R\times[0,\infty)$, and there exists a constant $\overline{G}<\infty$ such that
\begin{equation}\label{pl:G}
 G(x,r)\le \overline{G},\qquad x\in\R,\quad r\ge0.
\end{equation}
\noindent\hypertarget{condition-H2}{\textbf{(H2)}} We have $G(x,r)>0$ for all
$x\in\R$ and $r\ge0$. For every $A,R>0$ there exists
$L_{A,R}<\infty$ such that
\begin{equation}\label{ass:H2}
 \sup_{0\le r\le R}|G(x,r)-G(y,r)|
       \le L_{A,R}|x-y|,\qquad |x|,|y|\le A.
\end{equation}
\end{samepage}

We now define weak solutions of \eqref{eq:spde}.
For a topological space $E$, let $C_b(E)$ denote the bounded continuous
real-valued functions on $E$. For an open set $D\subseteq\R^d$ and
$r\in\mathbb N\cup\{\infty\}$, $C_b^r(D)$ consists of the functions in
$C_b(D)$ with bounded continuous partial derivatives up to order $r$.
We write $C_c(D)$ for the continuous functions with compact support in $D$
and set $C_c^r(D):=C^r(D)\cap C_c(D)$. A subscript $+$ on a function
space denotes its nonnegative elements.
For a measure space $(E,\nu)$ and $1\le p<\infty$, $L^p(E,\nu)$
consists of the functions $f$ with
\[
 \|f\|_{L^p(E,\nu)}:=\left(\int_E |f|^p\,\d\nu\right)^{1/p}<\infty .
\]
We use Lebesgue measure in $L^p(D)$ for measurable $D\subseteq\R^d$
and the underlying probability measure in $L^p(\Omega)$.
Let $\MF$ denote the space of finite nonnegative measures on $\R$,
with weak convergence against $C_b(\R)$.
For $\mu\in\MF$ and a nonnegative or $\mu$-integrable Borel function $\phi$,
write $\mu(\phi):=\int_\R\phi\,\d\mu$.
On $C([0,T],\MF)$, convergence $\mu^n\to\mu$ means that
$\sup_{0\le t\le T}|\mu_t^n(\phi)-\mu_t(\phi)|\to0$ for every $\phi\in C_b(\R)$.
On $C([0,\infty),\MF)$ we require this for every finite $T$.

All filtered probability spaces
$(\Omega,\mathcal F,(\mathcal F_t)_{t\ge0},\Pp)$ considered below satisfy
the usual conditions: the filtration is right-continuous and
$\mathcal F_0$ contains all subsets of $\Pp$-null sets in $\mathcal F$.
By a space--time Gaussian white noise $W$ on such a probability space
we mean a centered Gaussian random measure on $[0,\infty)\times\R$
such that, for every $\phi\in L^2(\R)$, the process
\[
 W_t(\phi):=\int_0^t\int_\R\phi(x)\,W(\d s,\d x)
\]
is an $(\mathcal F_t)$-Brownian motion with variance
$t\int_\R\phi(x)^2\,\d x$.
The processes $W(\phi)$ and $W(\psi)$ are independent whenever
$\int_\R\phi(x)\psi(x)\,\d x=0$.

\begin{definition}\label{def:solution}
Fix $u_0\in C_b(\R)_+\cap L^1(\R)$.
Let $u=(u_t(x))_{t\ge0,\,x\in\R}$ be a nonnegative predictable random field
on some filtered probability space, with initial value $u_0$.
We call $u$ a weak solution of \eqref{eq:spde} if $(t,x)\mapsto u_t(x)$
is almost surely continuous on $(0,\infty)\times\R$ and there exists a
space--time Gaussian white noise $W$ on the same probability space such that,
for every $\phi\in C_b^2(\R)$, all the integrals below are well defined
and, almost surely for all $t\ge0$,
\begin{equation}\label{eq:weak-spde}
\begin{aligned}
 \ip{u_t}{\phi}
 ={}&\ip{u_0}{\phi}
 +\frac12\int_0^t\ip{u_s}{\phi''}\,\d s\\
 &+\int_0^t\int_\R
 \phi(x)\sqrt{u_s(x)G(x,u_s(x))}\,W(\d s,\d x).
\end{aligned}
\end{equation}
Here $\ip{v}{\phi}:=\int_\R v(x)\phi(x)\,\d x$ whenever the integral is defined.
\par\begingroup
Moreover, we call $(u_t)_{t\ge0}$ the unique weak solution if all weak
solutions with the same initial value $u_0$ induce the same law for
$(u_t(x)\,\d x)_{t\ge0}$ on $C([0,\infty),\MF)$.
\par\endgroup
\end{definition}

\begin{theorem}[Well-posedness]\label{thm:main}
Suppose that \condHone{} and \condHtwo{} hold. Then, for every initial value
$u_0\in C_b(\R)_+\cap L^1(\R)$, there exists a unique weak solution $(u_t)_{t\ge0}$
of \eqref{eq:spde}.
\end{theorem}

For the particle approximation, fix a compactly supported initial density
$u_0\in\Cc$ and a positive sequence $(h_N)$ such that
\begin{equation}\label{pl:scales}
 h_N\longrightarrow0,\qquad Nh_N\longrightarrow\infty.
\end{equation}
For each integer $N\ge1$, particles have mass $N^{-1}$ and move on
$h_N\mathbb Z$. For $i\in\mathbb Z$, let $x_i:=ih_N$ and
$C_i^{h_N}:=[x_i-h_N/2,x_i+h_N/2)$. If $Z_i^N(t)$ is the number of
particles at $x_i$, write $Z^N(t)=(Z_i^N(t))_{i\in\mathbb Z}$ and define
\begin{equation}\label{pl:fields}
 X_t^N:=\frac1N\sum_{i\in\mathbb Z}Z_i^N(t)\delta_{x_i},\qquad
 U_i^N(t):=\frac{Z_i^N(t)}{Nh_N},\qquad
 U^N(t,x):=U_i^N(t)\quad (x\in C_i^{h_N}).
\end{equation}
Take initial counts
\begin{equation}\label{pl:initial}
 Z_i^N(0)=\left\lfloor N\int_{C_i^{h_N}}u_0(x)\,\d x\right\rfloor.
\end{equation}
The particles evolve as follows.
\begin{enumerate}[label=\textup{(\roman*)},leftmargin=*]
\item \emph{Spatial motion.} Each particle performs a symmetric random
walk, independently of the others, jumping from $x_i$ to $x_i\pm h_N$
at rate $(2h_N^2)^{-1}$ in each direction.
\item \emph{Branching.} At time $t$, each particle at $x_i$ branches
at rate $NG(x_i,U_i^N(t-))$. At each branching event, the particle
either dies or splits into two offspring at $x_i$, with
equal probability.
\end{enumerate}
At any nonempty configuration, the waiting time to the next spatial jump or
branching event is exponential with parameter equal to the sum of the rates
of all spatial jumps and branching events.
Interaction between particles enters through the branching rates,
which depend on the current configuration.
Under \condHone{}, these rules define a nonexplosive continuous-time
Markov chain; see Lemma~\ref{plp:construction}.

For $T>0$, let $D([0,T],\MF)$ denote the space of right-continuous
$\MF$-valued paths with left limits, equipped with the Skorokhod $J_1$
topology based on the weak topology of $\MF$.
On $L^2([0,T]\times\R)$ we use the norm
$\bigl(\int_0^T\int_\R |f(t,x)|^2\,\d x\,\d t\bigr)^{1/2}$.

\begin{theorem}[Particle approximation]\label{pl:main}
Assume \condHone{} and \condHtwo{}. Then, for the particle systems defined above
and every $T<\infty$, the laws of $(X^N,U^N)$ converge weakly to
the law of $((u_t(x)\,\d x)_{0\le t\le T},u)$ as $N\to\infty$ on
\[
 D([0,T],\MF)\times {L^2([0,T]\times\R)},
\]
with the product topology. Here $u$ is the weak solution with initial
density $u_0$.
\end{theorem}

For a weak solution $u$, write $X=(X_t)_{t\ge0}$ for its associated
measure-valued process, with
\begin{equation}\label{eq:measure-process}
 X_t(\d x):=u_t(x)\,\d x,\qquad
 X_t(\phi):=\ip{u_t}{\phi}=\int_\R\phi(x)u_t(x)\,\d x,
\end{equation}
for bounded Borel functions $\phi:\R\to\R$.
To identify the particle limit in Theorem~\ref{pl:main}, we use
the following equivalent formulation of \eqref{eq:weak-spde} in terms of $X$.

\begin{definition}\label{def:martingale-problem}
Let $u_0\in\Cc$.
Let $\mu=(\mu_t)_{t\ge0}$ be a continuous $(\mathcal F_t)$-adapted
$\MF$-valued process with $\mu_0=u_0(x)\d x$, admitting a nonnegative
predictable density $\varrho$ for $\Pp\otimes\d t$-almost every $(\omega,t)$.
The process $\mu$ is called a solution of the martingale problem
if, for every $\phi\in C_b^2(\R)$,
the process
\begin{equation}\label{eq:mp}
 M_t(\phi):=\mu_t(\phi)-\mu_0(\phi)
 -\frac12\int_0^t \mu_s(\phi'')\,\d s
\end{equation}
is a continuous square-integrable $(\mathcal F_t)$-martingale
with quadratic variation
\begin{equation}\label{eq:bracket}
 \langle M(\phi)\rangle_t
 =\int_0^t\int_\R\varrho_s(x)G(x,\varrho_s(x))\phi(x)^2\,\d x\,\d s.
\end{equation}
Uniqueness for this martingale problem means uniqueness of the law of
$\mu$ on $C([0,\infty),\MF)$.
\end{definition}

\begin{proposition}\label{prop:martingale-wellposed}
Assume \condHone{} and \condHtwo{}, and let $u$ be the weak
solution of \eqref{eq:spde} with initial value $u_0\in\Cc$. Then the
martingale problem in Definition~\ref{def:martingale-problem} has a unique
solution in law, given by $X_t(\d x)=u_t(x)\,\d x$.
\end{proposition}

The proof is given in
\hyperref[proof:martingale-wellposed]{Appendix~\ref*{plr:sec}}.

\subsection{Proof strategy}\label{sec:strategy}
\begingroup
In this subsection we outline our strategy for proving uniqueness in law in
Theorem~\ref{thm:main}. To see why classical duality fails for
density-dependent $G$, let $u$ be a
weak solution of \eqref{eq:spde} and take a deterministic test function
$\phi\in C_b^{1,2}([0,T]\times\R)_+$ with $\phi_T=f\in C_b^2(\R)_+$.
Here $\phi$, $\partial_t\phi$, $\partial_x\phi$ and $\partial_{xx}\phi$
are bounded and continuous on $[0,T]\times\R$.
Applying It\^o's formula to $\e^{-\ip{u_t}{\phi_t}}$ gives
\[
 \E\!\left[\e^{-\ip{u_T}{f}}\right]-\e^{-\ip{u_0}{\phi_0}}
 =\int_0^T\E\!\left[\e^{-\ip{u_s}{\phi_s}}
   \ip{u_s}{-\partial_s\phi_s-\tfrac12\partial_{xx}\phi_s
            +\tfrac12 G(\cdot,u_s)\phi_s^2}\right]\d s.
\]
When $G\equiv c>0$, solving the deterministic backward equation
$\partial_s\phi_s+\frac12\partial_{xx}\phi_s-\frac c2\phi_s^2=0$ ($\phi_T=f$)
cancels the drift and makes $\e^{-\ip{u_s}{\phi_s}}$ a bounded martingale,
which determines all finite-dimensional distributions
(Perkins~\cite[Section~II.5]{Perkins2002}).
When $G$ depends on the density, the backward equation for
$\phi$ involves $G(x,u_s(x))$, so we can no longer determine $\phi$ from
its terminal value $f$ alone.

Rather than seeking a closed dual equation, we exploit monotonicity of
Laplace transforms in the branching variance $q(x,r)=rG(x,r)$.
Intuitively, a larger variance
increases fluctuations, so the convexity of $z\mapsto\e^{-z}$ suggests
that the expected Laplace functional increases
(see also~\cite{ChenKim2020,CFG1996}). By a truncation argument
(Subsection~\ref{pl:completion}), we may assume that $G$ has a uniform
lower bound $c_0>0$ and is globally $L$-Lipschitz in $x$.
First, we construct two time-homogeneous Markov families
$u^-$ and $u^+$ of weak solutions to \eqref{eq:spde}.
For every weak solution $u$ and every joint Laplace functional $H$,
\[
 \E[H(u^-)]\le \E[H(u)]\le \E[H(u^+)]
 \qquad (u_0^-=u_0=u_0^+).
\]%
Second, we show that the transition semigroups $P_t^-$ and $P_t^+$
coincide, yielding uniqueness in law (Subsection~\ref{sec:uniqueness-criterion}).

To construct $u^-$ and $u^+$, we compare an arbitrary weak solution
$u$ with a solution $u^{(0)}$ of a reference equation whose variance $q_0$
is smooth in $r$ (Section~\ref{sec:comparison-proof}). When $q_0\le q$, this gives
$\E[H(u^{(0)})]\le \E[H(u)]$, with the reverse inequality when $q\le q_0$.
This is proved using finite-lattice diffusions for $q_0$: smoothness of $q_0$
yields nonnegative diagonal second derivatives and derivative estimates
uniform in the lattice spacing for their backward Laplace functions
(Appendix~\ref{fd:jets-proof}), allowing us to pass the lattice comparison to
any weak solution $u$ as the lattice spacing tends to zero. Taking $q=q_0$ gives uniqueness in law (and
hence the Markov property) for each smooth reference equation; approximating
$q$ from below and above by smooth coefficients and using compactness
(Section~\ref{sec:compactness-proof}) then yields $u^-$ and $u^+$
(Section~\ref{sec:global-wellposed-proof}).

To prove that their semigroups agree at time $T$, we set $h=T/n$ and
establish an averaged $O(h^2)$ bound on $P_h^+-P_h^-$, so that the $n$
one-step errors sum to $O(nh^2)=O(T^2/n)\to0$. Freezing $q$ outside any
sufficiently short interval $I$ yields a coefficient $q^I$ whose spatial
variation is outweighed by the factor $b>1$ produced by parabolic scaling
around the center of $I$ (scaling time by $b^2$ and space by $b$);
comparing with smooth reference variances and letting $b\downarrow1$ then
gives uniqueness in law for $q^I$.
We then couple $u^-$ and $u^+$ separately with the unique $q^I$-solution
via particle approximations; over time $h$, their discrepancy on interior
subintervals of $I$ is controlled by Brownian exit from $I$. Covering $\R$
by such intervals gives an exponentially small bound on the difference
between the second moments of the total masses of $u_h^+$ and $u_h^-$.
Comparison for the single-time cylinder functions of Lemma~\ref{cr:cone}
then yields the $O(h^2)$ one-step bound (Section~\ref{sec:global-wellposed-proof}).\par
\endgroup

\section{Proof of the main results}\label{sec:main-proofs}
{In this section we prove Theorem~\ref{thm:main}.
Subsection~\ref{sec:uniqueness-criterion} imposes global bounds on $G$,
states well-posedness in that setting (Theorem~\ref{thm:global-wellposed}),
and proves a general uniqueness criterion (Theorem~\ref{thm:criterion}).
Subsection~\ref{sec:uniqueness-inputs} collects the comparison and
compactness results needed to pass between coefficients.
Subsection~\ref{pl:completion} then removes the global bounds by truncation
to complete the proof.}

\subsection{Global bounds and a uniqueness criterion}\label{sec:uniqueness-criterion}
{Under \condHtwo{}, $G$ is only strictly positive and locally
Lipschitz in $x$, which makes it difficult to prove uniqueness directly. We
therefore first work under the stronger global bounds, for constants
$c_0>0$ and $L<\infty$,}
\begin{equation}\label{eq:global-bounds}
 0<c_0\le G(x,r)\le \overline{G},\qquad
 |G(x,r)-G(y,r)|\le L|x-y|,
 \quad x,y\in\R,\ r\ge0.
\end{equation}
{Once well-posedness is established under
\eqref{eq:global-bounds}, Subsection~\ref{pl:completion} will pass back to
general $G$ satisfying \condHone{} and \condHtwo{} by truncating $G$ on
expanding rectangles $[-A,A]\times[0,R]$.}
\begin{theorem}[Well-posedness under global bounds]\label{thm:global-wellposed}
Suppose that \condHone{} and \eqref{eq:global-bounds} hold.
Then, for every initial value $u_0\in C_b(\R)_+\cap L^1(\R)$,
there exists a unique weak solution of \eqref{eq:spde}.
Uniqueness also holds for weak solutions defined on any finite interval $[0,T]$.
\end{theorem}

To prove uniqueness in Theorem~\ref{thm:global-wellposed}, we
establish the following criterion (Theorem~\ref{thm:criterion}) and verify
its three conditions in Section~\ref{sec:global-wellposed-proof}.

We now state conditions \condCone{}, \condCtwo{} and \condCthree{}
for the uniqueness criterion, beginning with a comparison of joint Laplace
transforms.
{For $0\le t_1<\cdots<t_k$ and $\phi_i\in C_c(\R)_+$, write
$\boldsymbol t=(t_1,\ldots,t_k)$ and
$\boldsymbol\phi=(\phi_1,\ldots,\phi_k)$, and define
\begin{equation}\label{red:laplace}
 H_{\boldsymbol t,\boldsymbol\phi}(u)
 :=\exp\left\{-\sum_{i=1}^k\ip{u_{t_i}}{\phi_i}\right\}.
\end{equation}
Since joint Laplace transforms determine the finite-dimensional distributions
of a continuous measure-valued process, uniqueness in law reduces to showing
that $\E[H_{\boldsymbol t,\boldsymbol\phi}(u)]$ is the same for all weak
solutions $u$ with the same initial density $u_0$. The first condition bounds
these expectations from below and above using two Markov families.}
\begin{enumerate}[label=\textnormal{\textbf{(C\arabic*)}},leftmargin=*,start=1]
\item\hypertarget{condition-C1}{} There exist two time-homogeneous Markov
families of weak solutions $(u_t^-)_{t\ge0}$ and $(u_t^+)_{t\ge0}$
to \eqref{eq:spde}, with state space $C_b(\R)_+\cap L^1(\R)$
equipped with the $L^1(\R)$ distance $\|v-w\|_1:=\int_\R |v(x)-w(x)|\,\d x$,
such that, for every initial value $u_0$ in this space, the solutions
with $u_0^-=u_0^+=u_0$ satisfy
\begin{equation}\label{red:bracket}
 \E[H_{\boldsymbol t,\boldsymbol\phi}(u^-)]
 \le\E[H_{\boldsymbol t,\boldsymbol\phi}(u)]
 \le\E[H_{\boldsymbol t,\boldsymbol\phi}(u^+)],
\end{equation}
for every weak solution $u$ with initial value $u_0$ and all
$\boldsymbol t,\boldsymbol\phi$ as in \eqref{red:laplace}.
\end{enumerate}

It remains to make the two bounds in \eqref{red:bracket} equal.
The transition semigroups of the two families are defined by
\[
 P_t^\pm F(v):=\E[F(u_t^\pm)],\qquad
 t\ge0,\quad v\in C_b(\R)_+\cap L^1(\R),
\]
where the expectation is taken for the corresponding solution started
from $v$, and $F$ is a bounded or nonnegative Borel function on this space.
For $F:D\to\R$ with $D\subset L^1(\R)$, define its Lipschitz seminorm by
\[
 \Lip_{L^1(\R)}(F):=\sup_{\substack{v,w\in D\\v\ne w}}
 \frac{|F(v)-F(w)|}{\|v-w\|_1}.
\]
For the comparison, we use
\begin{equation}\label{red:BL}
 \mathcal B_1:=\{F:C_b(\R)_+\cap L^1(\R)\to\R:\norm F_\infty\le1,
                              \ \Lip_{L^1(\R)}(F)\le1\}.
\end{equation}
To apply the same estimate on successive intervals, we require
this class to be preserved by both semigroups.
\begin{enumerate}[label=\textnormal{\textbf{(C\arabic*)}},leftmargin=*,start=2]
\item\hypertarget{condition-C2}{} For every $t\ge0$, $P_t^\pm\mathcal B_1\subset\mathcal B_1$.
\end{enumerate}

We next bound the expected error over each short interval.
\begin{enumerate}[label=\textnormal{\textbf{(C\arabic*)}},leftmargin=*,start=3]
\item\hypertarget{condition-C3}{} For every $T>0$ and $u_0\in\Cc$,
there is a constant $C_{T,u_0}<\infty$ such that the solution $u^+$
started from $u_0$ satisfies
\begin{equation}\label{red:averaged-step}
 \sup_{F\in\mathcal B_1}
 \E\!\left[\left|(P_h^+-P_h^-)F(u_s^+)\right|\right]
 \le C_{T,u_0}h^2
\end{equation}
for $0\le s\le T$ and $0<h\le1/2$.
\end{enumerate}
Summing over $n$ intervals of length $h=T/n$ gives an error of order
$nh^2=T^2/n\to0$ as $n\to\infty$.
The following criterion makes the argument precise.

\begin{theorem}[Uniqueness criterion]\label{thm:criterion}
Suppose that $G$ satisfies \condHone{} and that \condCone{}, \condCtwo{}
and \condCthree{} hold.
Then uniqueness holds for
weak solutions of \eqref{eq:spde} with any given initial value
$u_0\in C_b(\R)_+\cap L^1(\R)$.
\end{theorem}

\begin{proof}
\emph{Step 1.}
We first prove that, for every bounded $F$ that is Lipschitz in the $L^1(\R)$ distance,
\begin{equation}\label{red:semigroup-equality}
 P_t^+F(v)=P_t^-F(v),\qquad
 t\ge0,\quad v\in C_b(\R)_+\cap L^1(\R).
\end{equation}
To this end, we first restrict $F$ to the smaller class
$\mathcal B_1$ and the initial density $v$ to $\Cc$.
Fix $T>0$ and let $u^+$ start from $v$.
For all sufficiently large integers $n$, put $h=T/n\le1/2$.
The semigroup identity gives
\begin{equation}\label{red:telescope}
 P_T^+F-P_T^-F
 =\sum_{j=0}^{n-1}P_{jh}^+
          (P_h^+-P_h^-)
          P_{(n-1-j)h}^-F.
\end{equation}
By \condCtwo{}, $P_{(n-1-j)h}^-F\in\mathcal B_1$ for
$j=0,\ldots,n-1$. Applying \condCthree{} with $s=jh$ to
the summands in \eqref{red:telescope} yields
\begin{equation}\label{red:iteration}
 \begin{aligned}
 |P_T^+F(v)-P_T^-F(v)|
 &=\left|\sum_{j=0}^{n-1}\E\!\left[
    (P_h^+-P_h^-)P_{(n-1-j)h}^-F(u_{jh}^{+})
                              \right]\right|\\
 &\le\sum_{j=0}^{n-1}\E\!\left[
    \left|(P_h^+-P_h^-)P_{(n-1-j)h}^-F(u_{jh}^{+})\right|
                              \right]\\
 &\le C_{T,v}nh^2
 =\frac{C_{T,v}T^2}{n}\longrightarrow0,
 \qquad n\longrightarrow\infty.
 \end{aligned}
\end{equation}
Thus $P_T^+F(v)=P_T^-F(v)$ for $v\in\Cc$ and
$F\in\mathcal B_1$.

We now extend the equality from compactly supported initial densities
to all $v\in C_b(\R)_+\cap L^1(\R)$. Choose $v_m\in\Cc$ with
\[
 \norm{v_m-v}_1=\int_\R|v_m(x)-v(x)|\,\d x
 \longrightarrow0,\qquad m\longrightarrow\infty.
\]
By \condCtwo{}, $P_T^\pm F\in\mathcal B_1$, so
\[
 |P_T^\pm F(v)-P_T^\pm F(v_m)|\le\norm{v-v_m}_1.
\]
Since $P_T^+F(v_m)=P_T^-F(v_m)$, we obtain
\[
 \begin{aligned}
 |P_T^+F(v)-P_T^-F(v)|
 &\le |P_T^+F(v)-P_T^+F(v_m)|\\
 &\quad+|P_T^+F(v_m)-P_T^-F(v_m)|\\
 &\quad+|P_T^-F(v_m)-P_T^-F(v)|\\
 &\le2\norm{v-v_m}_1\xrightarrow[m\to\infty]{}0,
 \quad v\in C_b(\R)_+\cap L^1(\R).
 \end{aligned}
\]
Rescaling $F$ removes the normalization
$\norm F_\infty\le1$ and $\Lip_{L^1(\R)}(F)\le1$.
This proves \eqref{red:semigroup-equality}.

\medskip
\noindent\emph{Step 2.}
Since bounded Lipschitz functions determine probability measures on
$L^1(\R)$~\cite[Theorem~13.11(i)]{Klenke2014},
\eqref{red:semigroup-equality} implies that $P_t^+=P_t^-$ on all bounded
Borel functions for every $t\ge0$.
For any common initial value $v\in C_b(\R)_+\cap L^1(\R)$, the Markov
property therefore gives equality of the finite-dimensional distributions
of $u^+$ and $u^-$; see~\cite[Proposition~4.1.6]{EthierKurtz1986}.
In particular, for arbitrary $\boldsymbol t,\boldsymbol\phi$
as in \eqref{red:laplace}, writing $H=H_{\boldsymbol t,\boldsymbol\phi}$,
\[
 \E[H(u^+)]=\E[H(u^-)].
\]
For any two weak solutions $u$ and $\widetilde u$ with the same initial value $v$,
condition \condCone{} now yields
\[
 \left|\E[H(u)]-\E[H(\widetilde u)]\right|
 \le \E[H(u^{+})]-\E[H(u^{-})]=0.
\]
By uniqueness of Laplace functionals
\cite[Lemma~II.5.9]{Perkins2002}, applied to the disjoint union of
$k$ copies of $\R$, this implies
\[
 \bigl(u_{t_i}(x)\,\d x\bigr)_{i=1}^k
 \ \stackrel{\mathrm d}{=}\
 \bigl(\widetilde u_{t_i}(x)\,\d x\bigr)_{i=1}^k.
\]
Since $k$ and $t_1,\ldots,t_k$ are arbitrary, all finite-dimensional
distributions agree. Both measure-valued processes have
continuous paths by Lemma~\ref{plr:regularization}. Hence, by
\cite[Lemma~16.1]{Kallenberg2002}, applied on each finite time
interval, their laws on $C([0,\infty),\MF)$ coincide.
\end{proof}

\subsection{Comparison and compactness}\label{sec:uniqueness-inputs}
For the comparison arguments below, write $q(x,r):=rG(x,r)$.
By \condHone{}, $0\le q(x,r)\le\overline{G}r$, and \eqref{eq:spde}
can be written as
\begin{equation}\label{eq:spde-q}
 \partial_t u_t(x)=\frac12\partial_{xx}u_t(x)
       +\sqrt{q(x,u_t(x))}\,\dot W(t,x),
       \qquad t>0,\ x\in\R.
\end{equation}
For a given $q:\R\times[0,\infty)\to[0,\infty)$, weak solutions of
\eqref{eq:spde-q} are defined as in Definition~\ref{def:solution}, with stochastic
integrand $\phi(x)\sqrt{q(x,u_s(x))}$ in \eqref{eq:weak-spde}.

Let $(S_t)_{t\ge0}$ be the heat semigroup on $\R$ with generator
$\tfrac12\partial_{xx}$. We have $S_0f=f$ and, for $t>0$,
\[
 p_t(x):=\frac{1}{\sqrt{2\pi t}}\exp\!\left(-\frac{x^2}{2t}\right),
 \qquad (S_tf)(x):=\int_\R p_t(x-y)f(y)\,\d y.
\]

\begingroup
\begin{lemma}\label{lem:weak-mild}
Let $q:\R\times[0,\infty)\to[0,\infty)$ be continuous and satisfy $q(x,r)\le Cr$.
Let $u$ be a weak solution of \eqref{eq:spde-q} on $[0,T]$, driven by $W$,
with initial value $u_0\in C_b(\R)_+\cap L^1(\R)$.
Then, for each fixed $t\in(0,T]$ and $x\in\R$,
\begin{equation}\label{cr:mild}
 u_t(x)=(S_tu_0)(x)+
\int_0^t\!\int_\R p_{t-s}(x-y)\sqrt{q(y,u_s(y))}\,W(\d s,\d y)
 \quad\text{almost surely}.
\end{equation}
The stochastic integral is square-integrable and has mean zero. In particular,
\begin{equation}\label{plr:pointwise-mean}
 \E[u_t(x)]=(S_tu_0)(x),\qquad t\in[0,T],\quad x\in\R.
\end{equation}
\end{lemma}
\endgroup

The proof is given in Appendix~\ref{plr:sec}.

Theorem~\ref{fd:smoothref} gives conditions for weak existence and
proves uniqueness in law for the reference equations. Theorem~\ref{fd:comparison}
compares arbitrary weak solutions with these reference solutions.
Both proofs are in Section~\ref{sec:comparison-proof}.

\begin{theorem}[Existence and uniqueness in law]\label{fd:smoothref}
Let $q:\R\times[0,\infty)\to[0,\infty)$ be continuous.
If $q(x,r)\le Cr$ for some $C<\infty$, then \eqref{eq:spde-q} admits a
weak solution for every initial value $u_0\in C_b(\R)_+\cap L^1(\R)$.
The weak solution is unique in law under the following two conditions.
\begin{enumerate}[label=\textup{(\roman*)},ref=\roman*,leftmargin=*]
\item\label{fd:reference-density}
For some $C<\infty$, $q(x,0)=0<q(x,r)\le Cr$ for all $x\in\R$ and $r>0$.
The coefficient $q$ and its first three partial derivatives in $r$
are jointly continuous on $\R\times[0,\infty)$. For every $K>0$,
\[
 \sup_{|x|\le K,r\ge0}|\partial_r^j q(x,r)|<\infty,
 \qquad j=1,2,3.
\]
\item\label{fd:reference-space}
For every $K>0$,
\[
 \lim_{a\downarrow0}
 \sup_{\substack{|x|,|y|\le K,\ |x-y|\le a\\r>0}}
 \frac{|q(x,r)-q(y,r)|}{r}=0.
\]
\end{enumerate}
\end{theorem}

Lemma~\ref{red:smooth-envelopes} constructs coefficients satisfying
\textup{(\ref{fd:reference-density})} and~\textup{(\ref{fd:reference-space})}.

Given $T>0$ and $u_0\in C_b(\R)_+\cap L^1(\R)$, fix any joint
Laplace functional $H=H_{\boldsymbol t,\boldsymbol\phi}$ of the form
\eqref{red:laplace} with $0<t_1<\cdots<t_k\le T$ and $\phi_i\in C_c^\infty(\R)_+$.
Choose $R_H$ such that all test functions are supported in $[-R_H,R_H]$.

\begin{theorem}[Local one-sided comparison]\label{fd:comparison}
Let $q:\R\times[0,\infty)\to[0,\infty)$ be continuous with
$q(x,r)\le Cr$ for some finite $C\ge0$, and let $q_0$
satisfy conditions~\textup{(\ref{fd:reference-density})}
and~\textup{(\ref{fd:reference-space})} of Theorem~\ref{fd:smoothref}.
Let $(u_t)_{0\le t\le T}$ and $(u_t^{(0)})_{0\le t\le T}$
be weak solutions on $[0,T]$ with the same initial value $u_0$ and noise coefficients
$\sqrt{q}$ and $\sqrt{q_0}$, respectively.
Then, for every $A>R_H$ and $R>\norm{u_0}_\infty$, the following bounds
hold with a nonnegative error $\varepsilon_{A,R}$. For fixed
$T,u_0,\boldsymbol t,\boldsymbol\phi,C$, this error is independent of
$q,q_0,u,u^{(0)}$ and tends to zero as $A,R\to\infty$.

\begin{enumerate}[label=\textup{(\roman*)},ref=\roman*,wide=0pt,nosep]
\item\label{fd:comparison-lower-part}
If $q_0\le q$ on $[-A,A]\times[0,R]$, then
\[
 \E[H(u)]\ge\E[H(u^{(0)})]-\varepsilon_{A,R}.
\]
\item\label{fd:comparison-upper-part}
If $q\le q_0$ on $[-A,A]\times[0,R]$, then
\[
 \E[H(u)]\le\E[H(u^{(0)})]+\varepsilon_{A,R}.
\]
\end{enumerate}
\end{theorem}

The following theorem allows simultaneous approximation of the coefficient
and the initial value. Its proof is given in
Section~\ref{sec:compactness-proof}.

\noindent\begin{minipage}{\linewidth}
\begin{theorem}[Compactness and identification]\label{cr:closedness}
Fix $0<T<\infty$ and assume the following.
\begin{enumerate}[label=\textup{(\roman*)},leftmargin=*]
\item The initial values $u_0^n,u_0\in C_b(\R)_+\cap L^1(\R)$
satisfy $0\le u_0^n\le u_0$ for every $n\ge1$, and $u_0^n\to u_0$
uniformly on every compact interval in $\R$.
\item The functions $q_n$ are continuous on $\R\times[0,\infty)$ and
converge to $q$ uniformly on $[-A,A]\times[0,R]$ for every $A,R>0$.
There is a constant $C<\infty$ such that $0\le q_n(x,r)\le Cr$
for all $n\ge1$, $x\in\R$ and $r\ge0$.
\end{enumerate}
For each $n\ge1$, let $u^n$ be a weak solution of \eqref{eq:spde-q}
on $[0,T]$ with initial value $u_0^n$ and noise coefficient $\sqrt{q_n}$.
Then the laws of $u^n$ are tight on
$C([0,T],L^1(\R))$ with the norm $\sup_{0\le t\le T}\|f_t\|_1$.
Every subsequential limit is the law of a weak solution of \eqref{eq:spde-q}
on $[0,T]$ with initial value $u_0$ and noise coefficient $\sqrt q$.
\end{theorem}
\end{minipage}

\subsection{Localization}\label{pl:completion}
We return to $G$ satisfying \condHone{} and \condHtwo{}.
For sufficiently large truncation levels, Theorem~\ref{fd:comparison} bounds the joint
Laplace expectations from both sides. We use Theorem~\ref{cr:closedness}
and uniqueness for the truncated equation to pass to the limit in these
bounds, and then let the truncation levels tend to infinity.

\begin{lemma}\label{red:smooth-envelopes}
Let $G$ be continuous on $\R\times[0,\infty)$, with
$0<c_0\le G(x,r)\le\overline G<\infty$, and write $q(x,r):=rG(x,r)$.
Then there are smooth coefficients $q_n^\pm(x,r)=rG_n^\pm(x,r)$
satisfying conditions~\textup{(\ref{fd:reference-density})}
and~\textup{(\ref{fd:reference-space})} of Theorem~\ref{fd:smoothref} such that
\[
 \tfrac12c_0r\le q_n^-(x,r)\le q(x,r)\le q_n^+(x,r)\le2\overline G r,
 \qquad x\in\R,\ r\ge0,
\]
and $G_n^\pm\to G$ locally uniformly on $\R\times[0,\infty)$.
In particular, $q_n^\pm\to q$ locally uniformly.
\end{lemma}

\begin{proof}
Extend $G$ to negative density arguments by $G(x,r)=G(x,0)$ for $r<0$.
Choose $\rho\in C_c^\infty(\R^2)_+$ with $\int_{\R^2}\rho=1$, and set
$\rho_\delta(z):=\delta^{-2}\rho(z/\delta)$.
For each $n$, choose a smooth function $0\le\chi_n\le1$ which equals $1$
on $[-n,n]\times[0,n]$ and vanishes outside
$[-n-1,n+1]\times[0,n+1]$, within $\R\times[0,\infty)$.
Choose $e_n\downarrow0$ with $e_n\le c_0/4$, and then $\delta_n>0$
so that
\[
 \widetilde G_n:=\rho_{\delta_n}*G,\qquad
 \sup_{\substack{|x|\le n+1\\0\le r\le n+1}}
       |\widetilde G_n(x,r)-G(x,r)|\le e_n.
\]
Define $q_n^\pm(x,r):=rG_n^\pm(x,r)$, where
\[
 \begin{aligned}
 G_n^-&:=(1-\chi_n)c_0/2+\chi_n(\widetilde G_n-e_n),\\
 G_n^+&:=(1-\chi_n)2\overline G+\chi_n(\widetilde G_n+e_n).
 \end{aligned}
\]
On the support of $\chi_n$, we have
$\widetilde G_n-e_n\le G\le\widetilde G_n+e_n$.
Since $c_0\le\widetilde G_n\le\overline G$, the convex combinations above
give the stated bounds. On $[-n,n]\times[0,n]$, $|G_n^\pm-G|\le2e_n$,
so $q_n^\pm\to q$ locally uniformly.
Each $G_n^\pm$ is smooth and constant outside a compact set.
Consequently the first three density derivatives of $q_n^\pm$
are bounded and jointly continuous, and $q_n^\pm(x,r)/r=G_n^\pm(x,r)$
is uniformly Lipschitz in $x$ for $r>0$.
\end{proof}

\begin{proof}[Proof of Theorem~\ref{thm:main}]
Fix $v\in C_b(\R)_+\cap L^1(\R)$. Under \condHone{}, Theorem~\ref{fd:smoothref}
with $q(x,r)=rG(x,r)$ gives a weak solution from $v$.

For uniqueness, fix $T>0$ and let $u=(u_t)_{0\le t\le T}$ and
$\widetilde u=(\widetilde u_t)_{0\le t\le T}$ be two weak solutions of
\eqref{eq:spde} on $[0,T]$ with $u_0=\widetilde u_0=v$.
Fix a joint Laplace functional $H_{\boldsymbol t,\boldsymbol\phi}$
as above, and write $H=H_{\boldsymbol t,\boldsymbol\phi}$.

\emph{Step 1.}
We first check that the truncated coefficient satisfies \eqref{eq:global-bounds}.
Fix $A>R_H$ and $R>\norm v_\infty$, and set
\[
 G_{A,R}(x,r):=G\bigl((-A)\vee(x\wedge A),r\wedge R\bigr),
 \qquad q_{A,R}(x,r):=rG_{A,R}(x,r).
\]
By \condHone{}, \condHtwo{} and compactness, there are constants
$c_{A,R}>0$ and $L_{A,R}<\infty$ such that, for all
$x,y\in\R$ and $r\ge0$,
\begin{equation}\label{red:truncated-bounds}
 c_{A,R}\le G_{A,R}(x,r)\le \overline{G}
 \qquad\text{and}\qquad
 |G_{A,R}(x,r)-G_{A,R}(y,r)|
       \le L_{A,R}|x-y|.
\end{equation}
By Theorem~\ref{thm:global-wellposed}, equation~\eqref{eq:spde-q} with
$q=q_{A,R}$ and initial value $v$ has a weak solution $u^{A,R}$, unique in law.

\emph{Step 2.}
We now prove that $\E[H(u)]=\E[H(\widetilde u)]$.
{First note that Theorem~\ref{fd:comparison} does not apply directly to
$q_{A,R}$, since the three derivatives in $r$ required by
Theorem~\ref{fd:smoothref}\textup{(\ref{fd:reference-density})} need not exist.
Instead, Lemma~\ref{red:smooth-envelopes}
applied to $G_{A,R}$ yields smooth coefficients $q_n^-$ and $q_n^+$
satisfying conditions~\textup{(\ref{fd:reference-density})} and~\textup{(\ref{fd:reference-space})}.
They converge locally uniformly to $q_{A,R}$ and satisfy}
\begin{equation}\label{red:reference-bounds}
 \tfrac12c_{A,R}r\le q_n^-(x,r)\le q_{A,R}(x,r)\le q_n^+(x,r)\le2\overline G r.
\end{equation}
Let $u_n^\pm$ denote the corresponding unique weak solutions
with initial density $v$.
On $[-A,A]\times[0,R]$, we have $q_{A,R}=q$, so
\eqref{red:reference-bounds} gives $q_n^-\le q\le q_n^+$.
By Theorem~\ref{fd:comparison}, applied to both $u$ and $\widetilde u$,
we obtain, for every $n\ge1$,
\begin{equation}\label{red:reference-sandwich}
 \E[H(u_n^-)]-\varepsilon_{A,R}
 \le\E[H(u)],\ \E[H(\widetilde u)]
 \le\E[H(u_n^+)]+\varepsilon_{A,R},
\end{equation}
{where $\varepsilon_{A,R}$ is independent of $n$.}

{Fix $A,R$. Since $q_n^\pm\to q_{A,R}$ locally uniformly and
$q_n^\pm(x,r)\le2\overline G r$ by \eqref{red:reference-bounds},
Theorem~\ref{cr:closedness} gives tightness of each sequence of laws
on $C([0,T],L^1(\R))$. Every subsequential limit is the law of a weak
solution of the truncated equation with initial value $v$. By Step~1,
each such solution induces the same measure-path law as $u^{A,R}$.
Since $H$ in \eqref{red:laplace} depends only on these measures and is
bounded and continuous on $C([0,T],L^1(\R)_+)$, we obtain}
\begin{equation}\label{red:reference-limit}
 \lim_{n\to\infty}\E[H(u_n^-)]
 =\E[H(u^{A,R})]
 =\lim_{n\to\infty}\E[H(u_n^+)].
\end{equation}
Taking $n\to\infty$ in \eqref{red:reference-sandwich} and using
\eqref{red:reference-limit}, we obtain
\begin{equation}\label{red:localization-residual}
 |\E[H(u)]-\E[H(\widetilde u)]|\le2\varepsilon_{A,R},
 \qquad A>R_H,\ R>\norm v_\infty.
\end{equation}
Letting $A,R\to\infty$ in \eqref{red:localization-residual} and using
$\varepsilon_{A,R}\to0$ from Theorem~\ref{fd:comparison}, we conclude that
\[
 |\E[H(u)]-\E[H(\widetilde u)]|
 \le2\lim_{\substack{A\to\infty\\R\to\infty}}\varepsilon_{A,R}=0.
\]
The equality for all such $H$ shows that the measure-valued processes
$u_t(x)\,\d x$ and $\widetilde u_t(x)\,\d x$ have the same joint Laplace
transforms, and hence the same finite-dimensional distributions.
Since both processes have continuous paths, their laws on
$C([0,T],\MF)$ coincide. Thus uniqueness holds on every finite interval,
and hence also on $[0,\infty)$.
\end{proof}

\section{Particle approximation}\label{sec:particles}
We construct weak solutions by particle approximation and prove
Theorem~\ref{pl:main}.

Fix an initial value $u_0\in\Cc$. Recall that $X^N$ and $U^N$,
defined in \eqref{pl:fields}, are respectively the empirical measures
and cell densities of the particle systems constructed in
Section~\ref{sec:introduction}.
Since $h_N\to0$ by \eqref{pl:scales}, we may omit finitely many
indices and assume $h_N\le1$ throughout this section.

\begin{proposition}\label{red:particle}
Assume \condHone{}. Then, for every $T>0$, the laws of $(X^N,U^N)$
are relatively compact for weak convergence on
$D([0,T],\MF)\times {L^2([0,T]\times\R)}$
with the product topology.

{Every subsequential limit is the law of
$\bigl((u_t(x)\,\d x)_{0\le t\le T},u\bigr)$ for some weak solution $u$
of \eqref{eq:spde} on $[0,T]$ with initial value $u_0$.}
\end{proposition}

Subsection~\ref{plp:sec-tightness} proves that the laws of $X^N$
are relatively compact for weak convergence. Starting from these measure limits,
Subsection~\ref{plk:sec} uses spatial averaging to recover their
densities and prove {convergence of $U^N$ in $L^2([0,T]\times\R)$}
{along each subsequence on which the measures converge in law.}
Subsection~\ref{pli:sec} identifies the limiting martingale problem
and proves Proposition~\ref{red:particle}. If \condHtwo{} also holds,
then uniqueness in law from Theorem~\ref{thm:main} gives convergence
of the whole sequence, proving Theorem~\ref{pl:main}.

\subsection{Construction and measure-path tightness}\label{plp:sec-tightness}
We prove that the laws of $X^N$ are relatively compact for weak convergence.

\begin{proposition}
\label{plp:C-tightness}
Assume \condHone{}. Then, for every $T<\infty$, the laws of $X^N$
are relatively compact for weak convergence on $D([0,T],\MF)$.
Every subsequential limit of $X^N$ in distribution belongs to
$C([0,T],\MF)$ almost surely.
Moreover, if $X^{N_k}\to\bar X$ almost surely in $D([0,T],\MF)$, then,
for every $\phi\in C_b(\R)$,
{
\begin{equation}\label{plp:uniform-test}
 \sup_{t\le T}|X_t^{N_k}(\phi)-\bar X_t(\phi)|\longrightarrow0
       \quad\text{almost surely}.
\end{equation}}
\end{proposition}

For the proof, we first establish the following auxiliary lemmas.

\begin{lemma}\label{plp:construction}
Assume \condHone{}. Then the following hold.
\begin{enumerate}[label=\textup{(\roman*)}]
\item For each $N$, $X^N$ is a nonexplosive continuous-time Markov chain
on $\MF$.
\item The initial values $X_0^N$ converge weakly to $u_0(x)\,\d x$
as $N\to\infty$, and
\begin{equation}\label{plp:initial-bounds}
 \sup_N X_0^N(1)+\sup_N X_0^N(\cosh)<\infty.
\end{equation}
\end{enumerate}
\end{lemma}

\begin{proof}
\textup{(i)} Fix $N$. When the process is in the state
$N^{-1}\sum_{i\in\mathbb Z}z_i\delta_{x_i}$, with
$z_i\in\mathbb N_0$ and $\sum_i z_i<\infty$, the total rate of spatial
jumps and branching events satisfies, by \eqref{pl:G},
\[
 \sum_{i\in\mathbb Z}z_i
 \left[h_N^{-2}+NG\!\left(x_i,\frac{z_i}{Nh_N}\right)\right]
 \le (h_N^{-2}+N\overline{G})\sum_{i\in\mathbb Z}z_i.
\]
Since each event adds at most one particle, the number of events up to
time $t$ is dominated by the number of births up to time $t$ in a
pure-birth process with linear birth rates.
Its mean grows exponentially, so it is nonexplosive
\cite[Example~2.5.1]{Norris1997}, and hence so is $X^N$.

\textup{(ii)} Since $u_0\in\Cc$, choose $R_0>0$ such that
$\operatorname{supp}u_0\subset[-R_0,R_0]$.
By the definition of $C_i^{h_N}$ and \eqref{pl:fields}--\eqref{pl:initial},
\begin{equation}\label{plp:initial-support}
 \operatorname{supp}X_0^N\subset[-R_0-h_N/2,R_0+h_N/2]
 \subset[-R_0-1,R_0+1].
\end{equation}
Moreover, \eqref{pl:initial} and the fact that $\cosh$ is even and
increasing on $[0,\infty)$ give
\[
 X_0^N(1)\le\sum_k\int_{C_k^{h_N}}u_0(x)\,\d x=\norm{u_0}_1,
 \qquad X_0^N(\cosh)\le\cosh(R_0+1)\norm{u_0}_1.
\]
This proves \eqref{plp:initial-bounds}.

We next prove weak convergence. For any $f\in C_b(\R)$,
\eqref{pl:fields} gives
\[
\begin{aligned}
 &\left|X_0^N(f)-\int_\R f(x)u_0(x)\,\d x\right|\\
 &\quad=\left|\sum_i\left[
       \frac{f(x_i)Z_i^N(0)}{N}
       -\int_{C_i^{h_N}}f(x)u_0(x)\,\d x\right]\right|\\
 &\quad=\left|\sum_i f(x_i)\left[
       \frac{Z_i^N(0)}{N}-\int_{C_i^{h_N}}u_0(x)\,\d x\right]
       +\sum_i\int_{C_i^{h_N}}[f(x_i)-f(x)]u_0(x)\,\d x\right|\\
 &\quad\le\sum_i|f(x_i)|\left|
       \frac{Z_i^N(0)}{N}-\int_{C_i^{h_N}}u_0(x)\,\d x\right|
       +\sum_i\int_{C_i^{h_N}}|f(x_i)-f(x)|u_0(x)\,\d x.
\end{aligned}
\]
We estimate the two terms separately. For the first, \eqref{pl:initial} gives
\[
 0\le\int_{C_i^{h_N}}u_0(x)\,\d x-\frac{Z_i^N(0)}{N}<\frac1N.
\]
Using the support of $u_0$, \eqref{plp:initial-support} and
\eqref{pl:scales}, we obtain
\[
\begin{aligned}
 &\sum_i|f(x_i)|\left|
       \frac{Z_i^N(0)}{N}-\int_{C_i^{h_N}}u_0(x)\,\d x\right|\\
 &\quad\le\frac{\norm{f}_\infty}{N}
       \sum_{|x_i|\le R_0+h_N/2}1
       \le\frac{2R_0+4}{Nh_N}\norm{f}_\infty\longrightarrow0.
\end{aligned}
\]
For the second term, $x\in C_i^{h_N}$ implies $|x_i-x|\le h_N/2$, so
\[
 \sum_i\int_{C_i^{h_N}}|f(x_i)-f(x)|u_0(x)\,\d x
 \le\norm{u_0}_1
       \sup_{\substack{x,y\in[-R_0-1,R_0+1]\\|x-y|\le h_N/2}}
       |f(x)-f(y)|\longrightarrow0.
\]
Here the convergence follows from $h_N\to0$ and the uniform continuity
of $f$ on $[-R_0-1,R_0+1]$. The two estimates prove weak convergence.
\end{proof}

We first record the generator and martingale formulas used in the
estimates below. Let
\[
 \mathcal Z
 :=\left\{z=(z_i)_{i\in\mathbb Z}\in\mathbb N_0^{\mathbb Z}:
          \sum_{i\in\mathbb Z}z_i<\infty\right\}.
\]
Write $e_i\in\mathcal Z$ for the vector with $1$ at site $i$ and $0$
elsewhere.
We use the natural filtration of $Z^N$, with its usual augmentation.

\begin{lemma}\label{plp:configuration}
Assume \condHone{}. Then, for each $N$, the process $Z^N$ defined in
Section~\ref{sec:introduction} is a nonexplosive
continuous-time Markov chain on the countable state space $\mathcal Z$.
For $F:\mathcal Z\to\R$ and $z\in\mathcal Z$, the
generator of $Z^N$ is given by
\begin{equation}\label{plp:configuration-generator}
\begin{aligned}
 (\mathcal A_NF)(z)
 &=\sum_{i:z_i>0}\frac{z_i}{2h_N^2}
      \sum_{\epsilon\in\{-1,1\}}
      \big[F(z-e_i+e_{i+\epsilon})-F(z)\big]\\
 &\quad+\frac N2\sum_{i:z_i>0}z_iG\!\left(x_i,\frac{z_i}{Nh_N}\right)
      \big[F(z+e_i)+F(z-e_i)-2F(z)\big].
\end{aligned}
\end{equation}
Moreover, the process
\begin{equation}\label{plp:configuration-martingale}
 M_t^{N,F}
 :=F(Z^N(t))-F(Z^N(0))
   -\int_0^t(\mathcal A_NF)(Z^N(s))\,\d s
\end{equation}
is a local martingale, with predictable quadratic variation
\begin{equation}\label{plp:configuration-bracket}
 \langle M^{N,F}\rangle_t
 =\int_0^t
   \big[\mathcal A_N(F^2)-2F\mathcal A_NF\big](Z^N(s))\,\d s.
\end{equation}
\end{lemma}

\begin{proof}
Since $Z^N(t)$ and $X_t^N$ determine each other,
Lemma~\ref{plp:construction} gives the Markov property and
nonexplosion. Write $a_N(z,z')$ for the transition rate from $z$
to $z'$ in $\mathcal Z$. The particle rules give
\[
 (\mathcal A_NF)(z)
 =\sum_{z'\ne z}a_N(z,z')\big[F(z')-F(z)\big],
\]
which is \eqref{plp:configuration-generator}.

Choose finite sets $E_m\uparrow\mathcal Z$ containing $Z^N(0)$, and set
$\tau_m:=\inf\{t:Z^N(t)\notin E_m\}$.
Each $E_m$, together with the states reachable from it in one jump,
is finite. The jump rates and increments of $F$ are therefore bounded
up to $\tau_m$, and the compensated jump sum
\[
\begin{aligned}
 M_{t\wedge\tau_m}^{N,F}
 &=\sum_{0<s\le t\wedge\tau_m}
       \big[F(Z^N(s))-F(Z^N(s-))\big]\\
 &\quad-\int_0^{t\wedge\tau_m}
       \sum_{z'\ne Z^N(s-)}a_N(Z^N(s-),z')
       \big[F(z')-F(Z^N(s-))\big]\,\d s
\end{aligned}
\]
is a square-integrable martingale. Its predictable quadratic variation is
\[
 \langle M^{N,F}\rangle_{t\wedge\tau_m}
 =\int_0^{t\wedge\tau_m}
       \sum_{z'\ne Z^N(s-)}a_N(Z^N(s-),z')
       \big[F(z')-F(Z^N(s-))\big]^2\,\d s.
\]
For each $z\in\mathcal Z$,
\[
\begin{aligned}
 \sum_{z'\ne z}a_N(z,z')\big[F(z')-F(z)\big]^2
 &=\sum_{z'\ne z}a_N(z,z')\big[F(z')^2-F(z)^2\big]\\
 &\quad-2F(z)\sum_{z'\ne z}a_N(z,z')\big[F(z')-F(z)\big]\\
 &=\big[\mathcal A_N(F^2)-2F\mathcal A_NF\big](z).
\end{aligned}
\]
Nonexplosion gives $\tau_m\uparrow\infty$, proving
\eqref{plp:configuration-martingale} and
\eqref{plp:configuration-bracket}.
\end{proof}

For spatial test functions, let
\begin{equation}\label{plp:Ah}
 A_{h_N}\phi(x)
 :=\frac{\phi(x+h_N)+\phi(x-h_N)-2\phi(x)}{2h_N^2}.
\end{equation}
This is the generator of a single particle's spatial motion.
The following martingale formula will be used to prove tightness and
identify the limit.

\begin{lemma}\label{plp:martingales}
Assume \condHone{}. Let $\phi\in C_b^2(\R)$. Then the process
{\begin{equation}\label{plp:semimartingale}
 Q^N_t(\phi):=X_t^N(\phi)-X_0^N(\phi)
       -\int_0^t X_s^N(A_{h_N}\phi)\,\d s
\end{equation}}
is a square-integrable martingale, with predictable quadratic variation
{\begin{align}\label{plp:bracket}
 \langle Q^N(\phi)\rangle_t
 &=\int_0^t X_s^N\bigl(G(\cdot,U^N(s,\cdot))\phi^2\bigr)\,\d s\\
 &\quad+\frac1{2Nh_N^2}\int_0^t
 X_s^N\bigl((\phi(\cdot+h_N)-\phi)^2+(\phi(\cdot-h_N)-\phi)^2\bigr)
 \,\d s.\nonumber
\end{align}}
Moreover, for every $T>0$,
{\begin{equation}\label{plp:coordinate-jumps}
 \sup_{0<t\le T}\bigl|X_t^N(\phi)-X_{t-}^N(\phi)\bigr|
 \le\frac{2\norm{\phi}_\infty}{N}\quad\hbox{almost surely}.
\end{equation}}
\end{lemma}

\begin{proof}
Define $F_\phi(z):=N^{-1}\sum_i z_i\phi(x_i)$. Then
{$F_\phi(Z^N(t))=X_t^N(\phi)$} by \eqref{pl:fields}.
Substituting $F_\phi$ into \eqref{plp:configuration-generator} gives
\[
\begin{aligned}
 (\mathcal A_NF_\phi)(z)
 &=\frac1{2Nh_N^2}\sum_{i:z_i>0}z_i
      \big[\phi(x_i+h_N)+\phi(x_i-h_N)-2\phi(x_i)\big]\\
 &\quad+\frac N2\sum_{i:z_i>0}z_iG\!\left(x_i,\frac{z_i}{Nh_N}\right)
      \left[\frac{\phi(x_i)}N-\frac{\phi(x_i)}N\right]\\
 &=\frac1N\sum_i z_iA_{h_N}\phi(x_i),
\end{aligned}
\]
where in the last equality we used the fact that births and deaths have equal rates.
Applying Lemma~\ref{plp:configuration} to $F_\phi$ shows that
$Q^N(\phi)$ is a local martingale, and
\eqref{plp:configuration-bracket} gives \eqref{plp:bracket}.

We next prove that $Q^N(\phi)$ is square integrable.
Taking $\phi=1$ shows that
$X^N(1)$ is a nonnegative local martingale, hence a supermartingale.
In particular,
\[
 \E[X_t^N(1)]\le X_0^N(1),\qquad t\ge0.
\]
Since $G\le\overline G$ and
\[
 (\phi(x+h_N)-\phi(x))^2+(\phi(x-h_N)-\phi(x))^2
 \le 2h_N^2\norm{\phi'}_\infty^2,
\]
substituting these bounds into the two integrals in \eqref{plp:bracket}
gives, almost surely, for all $t\ge0$,
\begin{equation}\label{plp:coeff-bounds}
\begin{aligned}
 \langle Q^N(\phi)\rangle_t
 &\le\overline G\norm{\phi}_\infty^2\int_0^t X_s^N(1)\,\d s
   +\frac{2h_N^2\norm{\phi'}_\infty^2}{2Nh_N^2}
        \int_0^t X_s^N(1)\,\d s\\
 &=\left(\overline G\norm{\phi}_\infty^2+
          \frac{\norm{\phi'}_\infty^2}{N}\right)
        \int_0^t X_s^N(1)\,\d s.
\end{aligned}
\end{equation}
Taking expectations and using
$\E[X_s^N(1)]\le X_0^N(1)$, we obtain
\[
\begin{aligned}
 \E[\langle Q^N(\phi)\rangle_t]
 &\le\left(\overline{G}\norm{\phi}_\infty^2+
          \frac{\norm{\phi'}_\infty^2}{N}\right)
          \int_0^t\E[X_s^N(1)]\,\d s\\
 &\le\left(\overline{G}\norm{\phi}_\infty^2+
          \frac{\norm{\phi'}_\infty^2}{N}\right)tX_0^N(1)<\infty.
\end{aligned}
\]
Choose stopping times $\tau_m\uparrow\infty$ such that
$Q^N_{\cdot\wedge\tau_m}(\phi)$ is a square-integrable martingale.
Its square minus its predictable quadratic variation is a martingale, so
\[
 \E[Q^N_{t\wedge\tau_m}(\phi)^2]
 =\E[\langle Q^N(\phi)\rangle_{t\wedge\tau_m}]
 \le\E[\langle Q^N(\phi)\rangle_t]<\infty.
\]
This bound is uniform in $m$, so the stopped martingale identities pass
to the limit by uniform integrability. Fatou's lemma gives square
integrability of $Q^N(\phi)$.

Finally, by \eqref{pl:fields}, at each jump time $t$,
\[
\begin{aligned}
 {\bigl|X_t^N(\phi)-X_{t-}^N(\phi)\bigr|}
 &=\frac1N\left|\sum_i\phi(x_i)
             \bigl(Z_i^N(t)-Z_i^N(t-)\bigr)\right|\\
 &\le\frac{\norm{\phi}_\infty}{N}
          \sum_i\left|Z_i^N(t)-Z_i^N(t-)\right|
   \le\frac{2\norm{\phi}_\infty}{N}.
\end{aligned}
\]
The last inequality follows from \eqref{plp:configuration-generator}:
each jump changes at most two coordinates, each by one in absolute value.
Taking the supremum over $0<t\le T$ proves \eqref{plp:coordinate-jumps}.
\end{proof}

\begin{lemma}
\label{plp:mass}\label{plp:increments}
Assume \condHone{}. Then the following estimates hold.
\begin{enumerate}[label=\textup{(\roman*)}]
\item The total mass satisfies
\begin{equation}\label{plp:mass-first}
 \E[X_t^N(1)]=X_0^N(1),\qquad t\ge0.
\end{equation}
For each integer $p\ge1$ and $T<\infty$,
\begin{equation}\label{plp:mass-sup}
 \sup_N\E\left[\sup_{t\le T}X_t^N(1)^p\right]<\infty.
\end{equation}
\item For $\phi\in C_b^2(\R)$ and $T<\infty$, there is
$C_{\phi,T,\overline{G},u_0}<\infty$ such that, for any $\delta\ge0$ and
stopping times $0\le\tau\le\sigma\le(\tau+\delta)\wedge T$,
\begin{equation}\label{plp:aldous-L2}
 \E\left[\left|X_\sigma^N(\phi)-X_\tau^N(\phi)\right|^2\right]
 \le C_{\phi,T,\overline{G},u_0}(\delta+\delta^2).
\end{equation}
\end{enumerate}
\end{lemma}

\begin{proof}
\textup{(i)} Taking $\phi=1$ in Lemma~\ref{plp:martingales} shows that
$X^N(1)$ is a nonnegative martingale, proving \eqref{plp:mass-first}.
To prove \eqref{plp:mass-sup}, put $F_1(z):=N^{-1}\sum_i z_i$, so that
$X_t^N(1)=F_1(Z^N(t))$.
Spatial motion leaves $F_1$ unchanged.
Writing $r=F_1(z)>0$, \eqref{plp:configuration-generator} gives,
for each integer $p\ge1$,
\begin{equation}\label{plp:mass-power-generator}
 (\mathcal A_N(F_1^p))(z)
 =\frac N2\sum_i z_iG\!\left(x_i,\frac{z_i}{Nh_N}\right)
       \big[(r+N^{-1})^p+(r-N^{-1})^p-2r^p\big].
\end{equation}
At $r=0$ the generator is zero.
For $r>0$, the binomial expansion gives, for every integer $p\ge1$,
\begin{align}\label{plp:mass-generator}
 0\le (\mathcal A_N(F_1^p))(z)
 &\le\overline{G}\sum_{\substack{2\le j\le p\\j\ \mathrm{even}}}
       \binom pj N^{2-j}r^{p-j+1}\nonumber\\
 &\le\overline{G}(2^{p-1}-1)r^{p-1}.
\end{align}
Here $\sum_i z_i=Nr$ and $Nr\ge1$, so
$N^{2-j}r^{p-j+1}\le r^{p-1}$ for $j\ge2$.
For $p=1$, the sum is empty and both bounds are zero.

Let $\tau_L:=\inf\{t:X_t^N(1)\ge L\}$, with $L>X_0^N(1)$.
Nonexplosion gives $\tau_L\uparrow\infty$ as $L\to\infty$.
The stopped mass and the generator before $\tau_L$ are bounded.
Thus, for $p\ge2$, stopping \eqref{plp:configuration-martingale}
at $\tau_L$, taking expectations and using
\eqref{plp:mass-generator} gives
\begin{align}\label{plp:stopped-mass-moments}
 \E[X_{t\wedge\tau_L}^N(1)^p]
 &\le X_0^N(1)^p+\overline G(2^{p-1}-1)
       \E\int_0^{t\wedge\tau_L}X_s^N(1)^{p-1}\,\d s\nonumber\\
 &\le X_0^N(1)^p+\overline G(2^{p-1}-1)
       \int_0^t\E[X_s^N(1)^{p-1}]\,\d s.
\end{align}
By Fatou's lemma as $L\to\infty$, the same bound holds for
$\E[X_t^N(1)^p]$. Starting from \eqref{plp:mass-first}, induction
on $p$ gives
\[
 \E[X_T^N(1)^p]
 \le C_{p,T,\overline G}\big(1+X_0^N(1)^p\big).
\]
Since $X^N(1)$ is a nonnegative martingale, Doob's inequality
\cite[Proposition 2.2.16(b)]{EthierKurtz1986} now gives
\[
 \E\left[\sup_{t\le T}X_t^N(1)^p\right]
 \le\left(\frac p{p-1}\right)^p\E[X_T^N(1)^p]
 \le C_{p,T,\overline{G}}\big(1+X_0^N(1)^p\big).
\]
Together with \eqref{plp:initial-bounds}, this proves
\eqref{plp:mass-sup} for $p\ge2$; the case $p=1$ follows by
Cauchy--Schwarz.

\textup{(ii)} By \eqref{plp:semimartingale},
\[
 X_\sigma^N(\phi)-X_\tau^N(\phi)
 =Q_\sigma^N(\phi)-Q_\tau^N(\phi)
   +\int_\tau^\sigma X_s^N(A_{h_N}\phi)\,\d s.
\]
Expanding the square and using \eqref{plp:bracket}, we obtain
\[
\begin{aligned}
 \E\big[|Q_\sigma^N(\phi)-Q_\tau^N(\phi)|^2\big]
 &=\E[Q_\sigma^N(\phi)^2]+\E[Q_\tau^N(\phi)^2]
       -2\E[Q_\sigma^N(\phi)Q_\tau^N(\phi)]\\
 &=\E\big[Q_\sigma^N(\phi)^2-Q_\tau^N(\phi)^2\big]\\
 &=\E\big[\langle Q^N(\phi)\rangle_\sigma
          -\langle Q^N(\phi)\rangle_\tau\big]\\
 &\le\left(\overline{G}\norm{\phi}_\infty^2+
             \frac{\norm{\phi'}_\infty^2}{N}\right)
       \E\left[\int_\tau^\sigma X_s^N(1)\,\d s\right]\\
 &\le\left(\overline{G}\norm{\phi}_\infty^2+
             \norm{\phi'}_\infty^2\right)
       \delta\,\E\left[\sup_{t\le T}X_t^N(1)\right],
\end{aligned}
\]
Here the second equality uses
$\E[Q_\sigma^N(\phi)Q_\tau^N(\phi)]=\E[Q_\tau^N(\phi)^2]$,
by optional stopping for the square-integrable martingale $Q^N(\phi)$.
The third equality follows by applying optional stopping to the martingale
$Q_t^N(\phi)^2-\langle Q^N(\phi)\rangle_t$.
Also, Taylor's formula gives
$\norm{A_{h_N}\phi}_\infty\le\tfrac12\norm{\phi''}_\infty$, so
\[
 \E\left[\left|\int_\tau^\sigma
          X_s^N(A_{h_N}\phi)\,\d s\right|^2\right]
 \le\tfrac14\norm{\phi''}_\infty^2\delta^2
      \E\left[\sup_{t\le T}X_t^N(1)^2\right].
\]
Combining these two bounds with part~\textup{(i)} proves
\eqref{plp:aldous-L2}.
\end{proof}

\begin{lemma}
\label{plp:tails}
Assume \condHone{}. Put $\Lambda:=\cosh(1)/2$. Then, for every $T\ge0$ and $L>0$,
\begin{equation}\label{plp:weight-max}
 \Pp\left(\sup_{t\le T}X_t^N(\cosh)>L\right)
 \le \frac{\e^{\Lambda T}X_0^N(\cosh)}{L}.
\end{equation}
\end{lemma}

\begin{proof}
Fix $N$ and let
\[
 F(z):=\frac1N\sum_i z_i\cosh(x_i).
\]
Direct computation gives
\[
 A_{h_N}\cosh=\lambda_{h_N}\cosh,
 \qquad \lambda_{h_N}:=\frac{\cosh h_N-1}{h_N^2}
 \le\Lambda.
\]
Hence \eqref{plp:configuration-generator} yields
$\mathcal A_NF=\lambda_{h_N}F$. To cancel this drift, define
\[
 Y^N_t:=\e^{-\lambda_{h_N}t}X_t^N(\cosh).
\]
Integration by parts gives
\[
 Y^N_t=Y^N_0+\int_0^t\e^{-\lambda_{h_N}s}\,\d M_s^{N,F}.
\]
Here $M^{N,F}$ is the local martingale defined in
\eqref{plp:configuration-martingale}.
Thus $Y^N$ is a nonnegative local martingale and hence a supermartingale.
Since $\lambda_{h_N}\le\Lambda$, the maximal inequality for nonnegative
supermartingales~\cite[Proposition~2.2.16(a)]{EthierKurtz1986} gives
\[
\begin{aligned}
 \Pp\left(\sup_{t\le T}X_t^N(\cosh)>L\right)
 &=\Pp\left(\sup_{t\le T}\e^{\lambda_{h_N}t}Y^N_t>L\right)\\
 &\le\Pp\left(\sup_{t\le T}Y^N_t>L\e^{-\Lambda T}\right)\\
 &\le\frac{\e^{\Lambda T}Y^N_0}{L}
 =\frac{\e^{\Lambda T}X_0^N(\cosh)}{L}.
\end{aligned}
\]
This proves \eqref{plp:weight-max}.
\end{proof}

\begin{proof}[Proof of Proposition~\ref{plp:C-tightness}]
Fix $T>0$. We use the finite-interval versions of the path-space
criteria cited below.

\medskip
\noindent\emph{Step 1.} We first verify the compact containment condition:
for every $\varepsilon>0$, there is a compact set $K\subset\MF$ such that
\begin{equation}\label{plp:compact-containment}
 \inf_N\Pp\big(X^N_t\in K\text{ for all }0\le t\le T\big)
 \ge1-\varepsilon.
\end{equation}
To this end, for $L>0$, let
\[
 \mathcal K_L:=\{\mu\in\MF:\mu(\cosh)\le L\}.
\]
Since $\cosh x\ge1$, the measures in $\mathcal K_L$ have total masses
bounded by $L$. Moreover,
\[
 \sup_{\mu\in\mathcal K_L}\mu(\{|x|>R\})
 \le\frac{L}{\cosh R}\longrightarrow0\quad\text{as }R\to\infty.
\]
Thus the finite-measure form of Prokhorov's theorem gives relative
compactness of $\mathcal K_L$; see
\cite[Theorem~3.2.2]{EthierKurtz1986}. By Portmanteau's
theorem~\cite[Theorem~3.3.1]{EthierKurtz1986}, $\mathcal K_L$
is closed and hence compact.
By \eqref{plp:initial-bounds} and \eqref{plp:weight-max},
\[
\begin{aligned}
 \sup_N\Pp\big(X^N_t\notin\mathcal K_L
                  \text{ for some }t\le T\big)
 &=\sup_N\Pp\Big(\sup_{t\le T}X_t^N(\cosh)>L\Big)\\
 &\le\frac{\e^{\Lambda T}}{L}\sup_N X_0^N(\cosh)
 \longrightarrow0\quad\text{as }L\to\infty.
\end{aligned}
\]
Taking $K=\mathcal K_L$ with $L$ sufficiently large proves
\eqref{plp:compact-containment}.

\medskip
\noindent\emph{Step 2.} We next prove that the laws of $X^N$
are relatively compact for weak convergence on $D([0,T],\MF)$.
We first note that $\MF$ is Polish; see
Perkins~\cite[Section~II.4, p.~148]{Perkins2002}.
Since Step~1 gives compact containment on $[0,T]$,
the criterion of Ethier and Kurtz~\cite[Theorem~3.9.1]{EthierKurtz1986}
shows that it suffices to prove that the laws of $f(X^N)$ are relatively
compact for weak convergence on $D([0,T],\R)$ for every $f$ in a family dense in
$C_b(\MF)$ for uniform convergence on compact sets.

To obtain such a family, for $\phi\in C_c^\infty(\R)_+$, define
\[
 f_\phi(\mu):=\exp\{-\mu(\phi)\},\qquad \mu\in\MF,
\]
and let $\mathcal V$ be their real linear span:
\[
 \mathcal V:=\operatorname{span}
 \{f_\phi:\phi\in C_c^\infty(\R)_+\}.
\]
Each $f_\phi$ is bounded and continuous. Since
$f_0=1$ and $f_\phi f_\psi=f_{\phi+\psi}$,
$\mathcal V$ is a subalgebra of $C_b(\MF)$ containing the constants.
Moreover, any two distinct measures $\mu,\nu\in\MF$ satisfy
$\mu(\phi)\ne\nu(\phi)$ for some
$\phi\in C_c^\infty(\R)_+$, and hence
$f_\phi(\mu)\ne f_\phi(\nu)$.
Thus $\mathcal V$ separates points of $\MF$.
Applying the Stone--Weierstrass theorem~\cite[Theorem~6.5.3]{Bobrowski2005}
to the restrictions of the functions in $\mathcal V$ on each compact
subset of $\MF$, we conclude that $\mathcal V$ is dense in
$C_b(\MF)$ for uniform convergence on compact sets.

Fix $f=\sum_{\ell=1}^m a_\ell f_{\phi_\ell}\in\mathcal V$, with
$a_\ell\in\R$ and $\phi_\ell\in C_c^\infty(\R)_+$.
Let $0<\delta\le1$, and let $\tau,\sigma$ be stopping times such that
$0\le\tau\le\sigma\le(\tau+\delta)\wedge T$.
The inequality $|\e^{-a}-\e^{-b}|\le|a-b|$ for $a,b\ge0$ and
\eqref{plp:aldous-L2} give
\[
\begin{aligned}
 \E\big[|f(X^N_\sigma)-f(X^N_\tau)|^2\big]
 &\le\left(\sum_{\ell=1}^m|a_\ell|\right)
       \sum_{\ell=1}^m|a_\ell|
       \E\big[|X_\sigma^N(\phi_\ell)-X_\tau^N(\phi_\ell)|^2\big]\\
 &\le C(\delta+\delta^2),
\end{aligned}
\]
where $C$ is independent of $N,\delta,\tau$ and $\sigma$.
Since $f$ is bounded, this estimate with $\sigma=(\tau+\delta)\wedge T$ and
Aldous' tightness criterion~\cite[Theorem~16.10]{Billingsley1999}
show that the laws of $f(X^N)$ are relatively compact for weak convergence
on $D([0,T],\R)$.
The criterion of Ethier and Kurtz~\cite[Theorem~3.9.1]{EthierKurtz1986}
therefore shows that the laws of $X^N$ are relatively compact for weak
convergence on $D([0,T],\MF)$.
Thus every subsequence of $(X^N)$ has a further subsequence converging
in distribution to an $\MF$-valued c\`adl\`ag process.

\medskip
\noindent\emph{Step 3.} We finally prove continuity of the limiting paths.
Each event adds, removes or moves one particle of mass $1/N$. Hence the
mass of any Borel set changes by at most $1/N$, so every jump of $X^N$
has size at most $1/N$ in the Prokhorov metric on $\MF$.
By Step~2 and Theorem~3.10.2(a) of \cite{EthierKurtz1986},
every subsequential limit has continuous paths almost surely.

For the last assertion, the continuity of $\mu\mapsto\mu(\phi)$ gives
$X^{N_k}(\phi)\to\bar X(\phi)$ almost surely in $D([0,T],\R)$.
Since the limit is continuous, Lemma~3.10.1 of
\cite{EthierKurtz1986} gives uniform convergence on $[0,T]$.
\end{proof}

\subsection{Densities of the measure limits}\label{plk:sec}
{Given a subsequential measure limit $\bar X$ in
Proposition~\ref{plp:C-tightness}, we recover its density $\bar u$ as the
limit of the cell densities along the same subsequence. We will use $\bar u$
to verify the martingale problem in the next subsection.}

To this end, set
\[
 \rho(x):=
 \begin{cases}
  c\exp\!\left(-\dfrac{1}{1-x^2}\right),& |x|<1,\\[4pt]
  0,& |x|\ge1,
 \end{cases}
\]
where $c>0$ is chosen so that $\int_\R\rho(x)\,\d x=1$.
For $\varepsilon>0$, set $\rho_\varepsilon(x):=\varepsilon^{-1}\rho(x/\varepsilon)$.

\begin{lemma}\label{plk:averaging-continuity}
For $T,\varepsilon>0$ and $\xi\in D([0,T],\MF)$, set
\begin{equation}\label{plk:averaging-map}
 (\mathcal J_\varepsilon\xi)(t,x)
       :=\int_\R\rho_\varepsilon(x-y)\xi_t(\d y).
\end{equation}
Then the following assertions hold.
\begin{enumerate}[label=\textup{(\roman*)},leftmargin=*]
\item The map
\[
 \mathcal J_\varepsilon:D([0,T],\MF)
       \longrightarrow {L^2([0,T]\times\R)}
\]
is continuous.
\item If $\xi_t(\d x)=f(t,x)\,\d x$ for almost every $t\in[0,T]$, with
{$f$ measurable, then $(\mathcal J_\varepsilon\xi)(t,x)\to f(t,x)$
as $\varepsilon\downarrow0$ for $\d t\,\d x$-almost every $(t,x)$.}
\end{enumerate}
\end{lemma}
\begin{proof}
{\textup{(i)} Write $g=\mathcal J_\varepsilon\xi$. Since $\int_\R\rho_\varepsilon=1$ and
$t\mapsto\xi_t(1)$ is c\`adl\`ag,
\[
 \norm{g}_{L^1([0,T]\times\R)}=\int_0^T\xi_t(1)\,\d t,\qquad
 \norm{g}_{L^\infty([0,T]\times\R)}\le\norm{\rho_\varepsilon}_{L^\infty(\R)}\sup_{t\le T}\xi_t(1)<\infty.
\]
Thus $g\in L^2([0,T]\times\R)$.

Suppose $\xi^n\to\xi$ in $D([0,T],\MF)$ and set
$g_n=\mathcal J_\varepsilon\xi^n$. Then $\xi_t^n\to\xi_t$ weakly for
almost every $t$, and $\sup_{n,t}\xi_t^n(1)<\infty$.
Testing against $\rho_\varepsilon(x-\cdot)$ gives $g_n\to g$ almost everywhere.
Testing against $1$ and integrating in time gives
$\norm{g_n}_{L^1([0,T]\times\R)}\to\norm{g}_{L^1([0,T]\times\R)}$.
Since $0\le\min\{g_n,g\}\le g$, dominated convergence gives
\[
 \norm{g_n-g}_{L^1([0,T]\times\R)}
 =\int_0^T\int_\R\bigl(g_n+g-2\min\{g_n,g\}\bigr)\,\d x\,\d t
 \longrightarrow0.
\]
The uniform bound on $g_n$ and $g$ now gives
\[
 \norm{g_n-g}_{L^2([0,T]\times\R)}^2
 \le \norm{g_n-g}_{L^\infty([0,T]\times\R)}\norm{g_n-g}_{L^1([0,T]\times\R)}\longrightarrow0 .
\]}

\medskip
\noindent\textup{(ii)} {For almost every $t$, the density identity and the
support and normalization of $\rho_\varepsilon$ give}
\[
\begin{aligned}
 |(\mathcal J_\varepsilon\xi)(t,x)-f(t,x)|
 &=\left|\int_{x-\varepsilon}^{x+\varepsilon}
       \rho_\varepsilon(x-y)\bigl(f(t,y)-f(t,x)\bigr)\,\d y\right|\\
 &\le 2\norm{\rho}_\infty\frac{1}{2\varepsilon}
       \int_{x-\varepsilon}^{x+\varepsilon}|f(t,y)-f(t,x)|\,\d y.
\end{aligned}
\]
The right-hand side tends to zero for almost every $x$ by the Lebesgue
differentiation theorem, since $f(t,\cdot)$ is locally integrable.
Fubini's theorem then gives convergence for $\d t\,\d x$-almost every $(t,x)$.
\end{proof}
For $\xi=X^N$, this replaces each particle mass $N^{-1}\delta_y$
by the smooth density $N^{-1}\rho_\varepsilon(x-y)$, supported on
$[y-\varepsilon,y+\varepsilon]$.

{The next lemma estimates the error in approximating
$U^N$ by the spatial average $\mathcal J_\varepsilon X^N$.}

\begin{lemma}\label{plk:smoothing}
Assume \condHone{}. Then, for every $T,\delta>0$,
\begin{equation}\label{plk:smoothing-error}
 \lim_{\varepsilon\downarrow0}\limsup_{N\to\infty}
 \Pp\left(
 \norm{U^N-\mathcal J_\varepsilon X^N}_{L^2([0,T]\times\R)}
       >\delta\right)=0.
\end{equation}
\end{lemma}

The proof is given in Appendix~\ref{plk:heat}, using spatial
translation estimates for the discrete mild decomposition.

\begin{proposition}\label{plk:compactness}
{Assume \condHone{} and fix $T>0$.
Suppose $X^{N_k}\to\bar X$ almost surely in $D([0,T],\MF)$ on a common
probability space, and let $U^{N_k}$ be the cell density of $X^{N_k}$ given
by \eqref{pl:fields}.
Then there is a nonnegative random field $\bar u$, predictable with respect to
the natural filtration of $\bar X$, such that
\begin{equation}\label{plk:limit-density}
 \bar X_t(\d x)=\bar u(t,x)\,\d x
       \quad\text{almost surely for almost every }t\in[0,T],
\end{equation}
and
\[
 U^{N_k}\longrightarrow\bar u
 \quad\text{in probability in }L^2([0,T]\times\R).
\]
The law of $\bar X$ determines the joint law of $(\bar X,\bar u)$.}
\end{proposition}

\begin{proof}
{\emph{Step 1.} We show that $(U^{N_k})$ is a
Cauchy sequence in probability in $L^2([0,T]\times\R)$, whose norm we
denote by $\norm{\cdot}_2$.}
{For each $N$, \eqref{pl:fields} gives
$\int_\R U^N(t,x)^2\,\d x
=h_N^{-1}\sum_i X_t^N(\{x_i\})^2\le h_N^{-1}X_t^N(1)^2$,
so $U^N$ belongs to this space almost surely.}
For fixed $\varepsilon>0$, Lemma~\ref{plk:averaging-continuity}\textup{(i)}
gives, as $k\to\infty$,
\begin{equation}\label{plk:averages-convergence}
 \mathcal J_\varepsilon X^{N_k}\longrightarrow\mathcal J_\varepsilon\bar X
 \quad\text{in }{L^2([0,T]\times\R)}\quad\text{almost surely}.
\end{equation}
For $\delta>0$, the triangle inequality gives
\begin{equation}\label{plk:density-cauchy-split}
\begin{aligned}
 &\Pp\left(\norm{U^{N_k}-U^{N_\ell}}_{{2}}>3\delta\right)\\
 &\quad\le\Pp\left(\norm{U^{N_k}-\mathcal J_\varepsilon X^{N_k}}_{{2}}>\delta\right)
       +\Pp\left(\norm{U^{N_\ell}-\mathcal J_\varepsilon X^{N_\ell}}_{{2}}>\delta\right)\\
 &\qquad+\Pp\left(\norm{\mathcal J_\varepsilon X^{N_k}
                    -\mathcal J_\varepsilon X^{N_\ell}}_{{2}}>\delta\right).
\end{aligned}
\end{equation}
By Lemma~\ref{plk:smoothing} and \eqref{plk:averages-convergence}, taking
$\limsup_{k,\ell\to\infty}$ in \eqref{plk:density-cauchy-split} and then
letting $\varepsilon\downarrow0$ shows that $(U^{N_k})$ is a Cauchy sequence
in probability in {$L^2([0,T]\times\R)$}.
{By completeness, there is an $L^2([0,T]\times\R)$-valued random variable
$\bar U$ such that}
\begin{equation}\label{plk:density-convergence}
 U^{N_k}\longrightarrow \bar U
       \quad\text{in probability in }{L^2([0,T]\times\R)}.
\end{equation}

\medskip
{\noindent\emph{Step 2.} We identify $\bar U$ with a
predictable density of $\bar X$. In this step $N$ runs through the indices
$(N_k)$ of Step~1. By \eqref{plp:uniform-test} with $\phi=1$,}
$\sup_N\sup_{t\le T}X_t^N(1)<\infty$ almost surely.
For $\phi\in C_c^1(\R)$, \eqref{pl:fields} and the mean value theorem give
\begin{equation}\label{plk:cell-density-time-error}
\begin{aligned}
 &\int_0^T\left|\int_\R\phi(x)U^N(t,x)\,\d x-X_t^N(\phi)\right|^2\,\d t\\
 &\quad=\int_0^T\left|\sum_i\frac{Z_i^N(t)}{Nh_N}
       \int_{C_i^{h_N}}\bigl(\phi(x)-\phi(x_i)\bigr)\,\d x\right|^2\,\d t\\
 &\quad\le\frac{\norm{\phi'}_\infty^2}{N^2h_N^2}
       \int_0^T\left(\sum_i Z_i^N(t)
       \int_{C_i^{h_N}}|x-x_i|\,\d x\right)^2\,\d t\\
 &\quad\le\frac{h_N^2}{4}\norm{\phi'}_\infty^2
       \int_0^T X_t^N(1)^2\,\d t\\
 &\quad\le\frac{Th_N^2}{4}\norm{\phi'}_\infty^2
       \sup_{t\le T}X_t^N(1)^2
       \longrightarrow0\quad\text{almost surely}.
\end{aligned}
\end{equation}
Here we used $|x-x_i|\le h_N/2$ on cells of length $h_N$.
Applying the Cauchy--Schwarz inequality in space and integrating in time,
we obtain from \eqref{plk:density-convergence}
\[
\begin{aligned}
 &\int_0^T\left|\int_\R\phi(x)U^N(t,x)\,\d x
       -\int_\R\phi(x)\bar U(t,x)\,\d x\right|^2\,\d t\\
 &\quad=\int_0^T\left|\int_{{\R}}\phi(x)
       \bigl(U^N(t,x)-\bar U(t,x)\bigr)\,\d x\right|^2\,\d t\\
 &\quad\le\int_0^T\left(\int_{{\R}}|\phi(x)|^2\,\d x\right)
       \left(\int_{{\R}}|U^N(t,x)-\bar U(t,x)|^2\,\d x\right)\d t\\
 &\quad=\norm{\phi}_{L^2(\R)}^2
       \norm{U^N-\bar U}_{{L^2([0,T]\times\R)}}^2
       \longrightarrow0\quad\text{in probability}.
\end{aligned}
\]
Together with \eqref{plk:cell-density-time-error}, this yields
\[
 X^N(\phi)\longrightarrow\int_\R\phi(x)\bar U(\,\cdot\,,x)\,\d x
       \quad\text{in probability in }L^2([0,T]).
\]
{By \eqref{plp:uniform-test},} $X^N(\phi)\to\bar X(\phi)$
almost surely uniformly on $[0,T]$, and hence in $L^2([0,T])$.
Uniqueness of limits in probability therefore gives, almost surely,
\[
 \int_0^T\left|\bar X_t(\phi)
       -\int_\R\phi(x)\bar U(t,x)\,\d x\right|^2\,\d t=0,
\]
and hence
\[
 \bar X_t(\phi)=\int_\R\phi(x)\bar U(t,x)\,\d x
       \quad\text{for almost every }t\in[0,T].
\]
Since $\bar U\ge0$ almost everywhere, a countable separating family of tests
shows that $\bar X_t(\d x)=\bar U(t,x)\,\d x$ for almost every $t$, almost surely.

Lemma~\ref{plk:averaging-continuity}\textup{(ii)} gives
$(\mathcal J_{1/n}\bar X)(t,x)\to \bar U(t,x)$ for almost every $(t,x)$,
almost surely. Set
\[
 \bar u(t,x):=
 \begin{cases}
  \displaystyle\lim_{n\to\infty}(\mathcal J_{1/n}\bar X)(t,x),
       &\text{if the limit exists and is finite},\\
  0,&\text{otherwise}.
 \end{cases}
\]
The field $\bar u$ is predictable with respect to the natural filtration of
$\bar X$, and the convergence above gives $\bar u=\bar U$ almost everywhere with
respect to $\Pp\otimes\d t\otimes\d x$, proving \eqref{plk:limit-density}.
{The asserted convergence now follows from
\eqref{plk:density-convergence}. By \eqref{plk:limit-density}, the
spatial averages above are mollifications of $\bar u$, so they also
converge to $\bar u$ in $L^2([0,T]\times\R)$ almost surely.
Each average depends continuously on $\bar X$ by
Lemma~\ref{plk:averaging-continuity}\textup{(i)}, which proves the
assertion about the joint law.}
\end{proof}

\subsection{Identification of limits and convergence}\label{pli:sec}
In this subsection we complete the proofs of Proposition~\ref{red:particle}
and Theorem~\ref{pl:main}.

\begin{proof}[Proof of Proposition~\ref{red:particle}]
{Fix $T>0$. By Proposition~\ref{plp:C-tightness},
every subsequence has a further subsequence along which $X^{N_k}$ converges
in law to some $\bar X$. By the Skorokhod representation
theorem~\cite[Theorem~3.1.8]{EthierKurtz1986}, we may realize these
processes on a common probability space so that
\begin{equation}\label{pli:measure-as}
 X^{N_k}\longrightarrow\bar X
      \qquad\text{almost surely in }D([0,T],\MF).
\end{equation}
Define $U^{N_k}$ from these copies by \eqref{pl:fields}, and let $\bar u$
be the density in \eqref{plk:limit-density}. Combining \eqref{pli:measure-as}
with the density convergence in Proposition~\ref{plk:compactness}, we obtain
on this common probability space
\begin{equation}\label{pli:joint-prob}
 (X^{N_k},U^{N_k})\longrightarrow(\bar X,\bar u)
 \quad\text{in probability in }D([0,T],\MF)\times L^2([0,T]\times\R).
\end{equation}
The original pairs therefore converge in law to $(\bar X,\bar u)$.
By the convergence of the second coordinate in \eqref{pli:joint-prob},
we may choose a further subsequence, still denoted by $(N_k)$, such that almost surely
\begin{equation}\label{pli:density-as}
 U^{N_k}\longrightarrow\bar u
      \qquad\text{in }L^2([0,T]\times\R)
\end{equation}}
{and $U^{N_k}(s,x)\to\bar u(s,x)$ for $\d s\,\d x$-almost every $(s,x)$.
By \eqref{plk:limit-density},
\begin{equation}\label{pli:density-l1}
 \begin{aligned}
 \norm{U^{N_k}-\bar u}_{L^1([0,T]\times\R)}
 &=\int_0^T\bigl(X_s^{N_k}(1)-\bar X_s(1)\bigr)\,\d s\\
 &\quad+2\int_0^T\!\int_\R(\bar u(s,x)-U^{N_k}(s,x))^+\,\d x\,\d s
 \longrightarrow0\quad\text{almost surely},
 \end{aligned}
\end{equation}
where the first integral tends to zero by \eqref{plp:uniform-test} with $\phi=1$
and the second by dominated convergence, since
$(\bar u-U^{N_k})^+\le\bar u\in L^1([0,T]\times\R)$.

It remains to show that $\bar X$ solves the martingale problem in
Definition~\ref{def:martingale-problem}. Lemma~\ref{plr:regularization}
then gives a continuous density of $\bar X$ that solves \eqref{eq:spde}.}

\medskip
{
\noindent\emph{Step 1.} Fix $\phi\in C_b^2(\R)$. We prove that the particle
martingales and their predictable quadratic variations converge almost surely,
uniformly on $[0,T]$ along $(N_k)$. We first show that
\begin{equation}\label{pli:martingale-convergence}
 \sup_{0\le t\le T}\bigl|Q_t^{N_k}(\phi)-M_t(\phi)\bigr|
 \longrightarrow0\qquad\text{almost surely},
\end{equation}
where
{\begin{equation}\label{pli:limit-martingale}
 M_t(\phi):=\bar X_t(\phi)-\ip{u_0}{\phi}
 -\frac12\int_0^t\bar X_s(\phi'')\,\d s,
 \qquad 0\le t\le T.
\end{equation}}
By \eqref{plp:semimartingale},
\begin{equation}\label{pli:particle-martingale-decomposition}
 Q_t^{N_k}(\phi)=X_t^{N_k}(\phi)-X_0^{N_k}(\phi)
 -\int_0^t X_s^{N_k}(A_{h_{N_k}}\phi)\,\d s .
\end{equation}
For the first two terms, \eqref{plp:uniform-test} and
Lemma~\ref{plp:construction}\textup{(ii)} give
\begin{equation}\label{pli:test-and-initial-limits}
 \sup_{t\le T}\bigl|X_t^{N_k}(\phi)-\bar X_t(\phi)\bigr|\longrightarrow0
 \qquad\text{and}\qquad
 X_0^{N_k}(\phi)\longrightarrow\ip{u_0}{\phi}.
\end{equation}
To prove convergence of the integral term in \eqref{pli:particle-martingale-decomposition},
recall that $x_i=ih_{N_k}$ and
$C_i^{h_{N_k}}=[x_i-h_{N_k}/2,x_i+h_{N_k}/2)$. For every bounded Borel
function $f$, \eqref{pl:fields} gives
\[
 X_s^{N_k}(f)=\sum_i\int_{C_i^{h_{N_k}}} U^{N_k}(s,x)f(x_i)\,\d x .
\]
For fixed $x$, choose $i$ on each lattice so that $x\in C_i^{h_{N_k}}$.
Since $|x_i-x|\le h_{N_k}/2\to0$, Taylor's formula applied to
\eqref{plp:Ah} gives
$A_{h_{N_k}}\phi(x_i)\to\phi''(x)/2$ and
$|A_{h_{N_k}}\phi(x_i)|\le\norm{\phi''}_\infty/2$.
Taking $f=A_{h_{N_k}}\phi$ and using \eqref{plk:limit-density}, we add and subtract
$\bar u(s,x)A_{h_{N_k}}\phi(x_i)$ in the integrand to obtain
\begin{align}
 &\sup_{t\le T}\left|
   \int_0^t X_s^{N_k}(A_{h_{N_k}}\phi)\,\d s
   -\frac12\int_0^t\bar X_s(\phi'')\,\d s\right| \label{pli:drift-limit}\\
 &\quad=\sup_{t\le T}\left|\int_0^t\sum_i\int_{C_i^{h_{N_k}}}
       \Bigl[(U^{N_k}-\bar u)(s,x)A_{h_{N_k}}\phi(x_i)
          +\bar u(s,x)\bigl(A_{h_{N_k}}\phi(x_i)-\tfrac12\phi''(x)\bigr)\Bigr]
       \,\d x\,\d s\right| \notag\\
 &\quad\le \frac{\norm{\phi''}_\infty}{2}
                \norm{U^{N_k}-\bar u}_{L^1([0,T]\times\R)}
    +\int_0^T\sum_i\int_{C_i^{h_{N_k}}}\bar u(s,x)
        \left|A_{h_{N_k}}\phi(x_i)-\tfrac12\phi''(x)\right|\,\d x\,\d s
    \longrightarrow0, \notag
\end{align}
where the last limit follows from \eqref{pli:density-l1} and dominated convergence.
Combining \eqref{pli:test-and-initial-limits} and \eqref{pli:drift-limit}
gives \eqref{pli:martingale-convergence}.

We next show that the predictable quadratic variations satisfy
\begin{equation}\label{pli:bracket-convergence}
 \sup_{0\le t\le T}\left|\langle Q^{N_k}(\phi)\rangle_t
 -\int_0^t\!\int_\R \bar u(s,x)G(x,\bar u(s,x))\phi(x)^2\,\d x\,\d s\right|
 \longrightarrow0\quad\text{almost surely}.
\end{equation}
For $0\le t\le T$, \eqref{plp:bracket} gives
\begin{equation}\label{pli:jump-bracket-error}
 \begin{aligned}
 &\langle Q^{N_k}(\phi)\rangle_t
  -\int_0^t X_s^{N_k}\bigl(G(\cdot,U^{N_k}(s,\cdot))\phi^2\bigr)\,\d s\\
 &\quad=\frac{1}{2N_k h_{N_k}^2}\int_0^t
  X_s^{N_k}\bigl((\phi(\cdot+h_{N_k})-\phi)^2
                 +(\phi(\cdot-h_{N_k})-\phi)^2\bigr)\,\d s\\
 &\quad\le\frac{\norm{\phi'}_\infty^2}{N_k}\int_0^t X_s^{N_k}(1)\,\d s
  \le\frac{T\norm{\phi'}_\infty^2}{N_k}\sup_{s\le T}X_s^{N_k}(1)\\
 &\quad\le\frac{T\norm{\phi'}_\infty^2}{N_k}
  \left(\sup_{s\le T}\bigl|X_s^{N_k}(1)-\bar X_s(1)\bigr|
        +\sup_{s\le T}\bar X_s(1)\right)\longrightarrow0,
 \end{aligned}
\end{equation}
where the limit follows from \eqref{plp:uniform-test} with $\phi=1$ and the
continuity of $s\mapsto\bar X_s(1)$.
For the branching term, \eqref{pl:fields} gives
\begin{equation}\label{pli:branching-cell-identity}
 X_s^{N_k}\bigl(G(\cdot,U^{N_k}(s,\cdot))\phi^2\bigr)
 =\sum_i\int_{C_i^{h_{N_k}}}
 U^{N_k}(s,x)G(x_i,U^{N_k}(s,x))\phi(x_i)^2\,\d x .
\end{equation}
Along the subsequence chosen in \eqref{pli:density-as},
$(x_i,U^{N_k}(s,x))\to(x,\bar u(s,x))$ for almost every $(s,x)$.
Since $G$ and $\phi$ are continuous,
\[
 \bigl|G(x_i,U^{N_k}(s,x))\phi(x_i)^2-G(x,\bar u(s,x))\phi(x)^2\bigr|
 \longrightarrow0 \qquad\text{as }k\to\infty.
\]
By \condHone{}, this absolute value is at most $2\overline G\norm{\phi}_\infty^2$.
The triangle inequality gives
\begin{equation}\label{pli:nonlinear-convergence}
 \begin{aligned}
 &\int_0^T\sum_i\int_{C_i^{h_{N_k}}}
   \bigl|U^{N_k}(s,x)G(x_i,U^{N_k}(s,x))\phi(x_i)^2
         -\bar u(s,x)G(x,\bar u(s,x))\phi(x)^2\bigr|\,\d x\,\d s\\
 &\quad\le \overline G\norm{\phi}_\infty^2\int_0^T\int_\R
       \bigl|U^{N_k}(s,x)-\bar u(s,x)\bigr|\,\d x\,\d s\\
 &\qquad +\int_0^T\sum_i\int_{C_i^{h_{N_k}}}\bar u(s,x)
       \bigl|G(x_i,U^{N_k}(s,x))\phi(x_i)^2-G(x,\bar u(s,x))\phi(x)^2\bigr|
       \,\d x\,\d s\longrightarrow0,
 \end{aligned}
\end{equation}
where the limit follows from \eqref{pli:density-l1} and dominated convergence,
since $\bar u\in L^1([0,T]\times\R)$. Combining \eqref{pli:jump-bracket-error},
\eqref{pli:branching-cell-identity} and \eqref{pli:nonlinear-convergence}
gives \eqref{pli:bracket-convergence}.\par}

\medskip
\noindent\emph{Step 2.} {We next show that the process $M(\phi)$ defined in
\eqref{pli:limit-martingale} is a square-integrable martingale and
identify its quadratic variation, as required by Definition~\ref{def:martingale-problem}.

Both arguments require uniform integrability at each fixed $t\le T$ for the
particle martingales $Q^N(\phi)$ and $(Q^N(\phi))^2-\langle Q^N(\phi)\rangle$
of Lemma~\ref{plp:martingales}.
For every integer $p\ge2$, \eqref{plp:mass-sup} and Fatou's lemma applied
to \eqref{plp:uniform-test} with test function $1$ give
\begin{equation}\label{pli:mass-bound}
 \sup_N\E\!\left[\sup_{t\le T}X_t^N(1)^p\right]
       +\E\!\left[\sup_{t\le T}\bar X_t(1)^p\right]<\infty.
\end{equation}
The martingale $Q^N(\phi)$ defined in \eqref{plp:semimartingale} satisfies
\[
 \sup_N\E\!\left[\sup_{t\le T}|Q_t^N(\phi)|^4\right]
 \le \bigl(2\norm{\phi}_\infty+\tfrac T2\norm{\phi''}_\infty\bigr)^4
        \sup_N\E\!\left[\sup_{t\le T}X_t^N(1)^4\right]<\infty,
\]
where we used $\norm{A_{h_N}\phi}_\infty\le\tfrac12\norm{\phi''}_\infty$
and \eqref{pli:mass-bound} with $p=4$. For $\langle Q^N(\phi)\rangle$,
\eqref{plp:coeff-bounds} with
$N^{-1}\le1$ and \eqref{pli:mass-bound} with $p=2$ give
\[
 \sup_N\E\!\left[\langle Q^N(\phi)\rangle_T^2\right]
 \le T^2\bigl(\overline G\norm{\phi}_\infty^2+\norm{\phi'}_\infty^2\bigr)^2
        \sup_N\E\!\left[\sup_{t\le T}X_t^N(1)^2\right]<\infty .
\]
For each $t\in[0,T]$, the two families
\[
 \bigl\{Q_t^N(\phi):N\ge1\bigr\}
 \qquad\text{and}\qquad
 \bigl\{(Q_t^N(\phi))^2-\langle Q^N(\phi)\rangle_t:N\ge1\bigr\}
\]
have second moments bounded uniformly in $N$ by these estimates and are
therefore uniformly integrable.}

{To show that $M(\phi)$ is a martingale, we apply
Lemma~\ref{plr:martingale-limits}. By \eqref{pli:measure-as} and
\eqref{pli:martingale-convergence},
\[
 \bigl(X^{N_k},Q^{N_k}(\phi)\bigr)\to\bigl(\bar X,M(\phi)\bigr)
 \quad\text{almost surely in }D([0,T],\MF)\times D([0,T],\R).
\]
By Proposition~\ref{plp:C-tightness}, $\bar X$ has continuous paths, so
\eqref{pli:limit-martingale} shows that $M(\phi)$ is continuous and
adapted to the natural filtration of $\bar X$.
As $\{Q_t^{N_k}(\phi):k\ge1\}$ is uniformly integrable for each $t$,
the lemma shows that $M(\phi)$ is a martingale in the usual augmentation
of this filtration. Fatou's lemma gives
$\E|M_t(\phi)|^2\le\liminf_k\E|Q_t^{N_k}(\phi)|^2<\infty$.

To identify the quadratic variation of $M(\phi)$, we will show that $Y$ is a
martingale, where
\[
 Y_t:=M_t(\phi)^2-
 \int_0^t\!\int_\R \bar u(s,x)G(x,\bar u(s,x))\phi(x)^2\,\d x\,\d s,
 \qquad 0\le t\le T.
\]
By \eqref{pli:measure-as}, \eqref{pli:martingale-convergence} and
\eqref{pli:bracket-convergence},
\[
 \bigl(X^{N_k},(Q^{N_k}(\phi))^2-\langle Q^{N_k}(\phi)\rangle\bigr)
 \to(\bar X,Y)
 \quad\text{almost surely in }D([0,T],\MF)\times D([0,T],\R).
\]
The integral defining $Y_t$ is continuous in $t$ since $G$ is bounded and
$\bar u\in L^1([0,T]\times\R)$. By Proposition~\ref{plk:compactness},
$\bar u$ is predictable in the natural filtration of $\bar X$, so $Y$ is
continuous and adapted to that filtration. Since
$\{Q_t^{N_k}(\phi)^2-\langle Q^{N_k}(\phi)\rangle_t:k\ge1\}$
is uniformly integrable for each $t$, a second application of
Lemma~\ref{plr:martingale-limits} shows that $Y$ is a martingale in the
usual augmentation of this filtration. The integral is increasing and starts at zero, so}
\begin{equation}\label{pli:bracket}
 \langle M(\phi)\rangle_t
 =\int_0^t\int_\R
       \bar u(s,x)G(x,\bar u(s,x))\phi(x)^2\,\d x\,\d s.
\end{equation}

{This verifies \eqref{eq:bracket} for every $\phi\in C_b^2(\R)$,
so $\bar X$ solves the martingale problem in Definition~\ref{def:martingale-problem}
on $[0,T]$.}
{Lemma~\ref{plr:regularization} with $q(x,r)=rG(x,r)$
gives a continuous predictable density of $\bar X$ at all $t\in[0,T]$.
On an extension if necessary, this density solves \eqref{eq:spde} with
initial value $u_0$. By \eqref{plk:limit-density}, it agrees with
$\bar u$ in {$L^2([0,T]\times\R)$} almost surely.}
\end{proof}

\begin{proof}[Proof of Theorem~\ref{pl:main}]
Fix $T>0$ and take any two subsequences of $(X^N,U^N)$ that converge in
distribution. Denote their limiting laws by $\operatorname{Law}(X,u)$
and $\operatorname{Law}(\widetilde X,\widetilde u)$, respectively.
By Proposition~\ref{red:particle}, we may choose the pairs so that $u$ and
$\widetilde u$ are weak solutions on $[0,T]$ with initial value $u_0$ and
$X$ and $\widetilde X$ are their associated measure-valued processes.
With uniqueness understood as in Definition~\ref{def:solution},
Theorem~\ref{thm:main} implies that $X$ and $\widetilde X$ have the
same law on $C([0,T],\MF)$.

{By Proposition~\ref{plk:compactness}, this common law
determines the joint law with the density, so the two limiting laws
coincide. Relative compactness in Proposition~\ref{red:particle} now
gives convergence in distribution of the whole sequence.}
\end{proof}

\section{Proofs of Theorems~\ref{fd:smoothref} and~\ref{fd:comparison}}\label{sec:comparison-proof}
We compare arbitrary weak solutions with a common lattice diffusion.
Subsection~\ref{sec:reference-comparison} constructs this diffusion and
its backward Laplace functions. Subsection~\ref{fd:consistency} proves
the comparison estimate. Subsection~\ref{fd:continuum} proves existence
and completes the uniqueness and comparison arguments.
The derivative estimates used below are proved in
Appendix~\ref{fd:jets-proof}.

\subsection{The lattice diffusion and its backward equation}\label{sec:reference-comparison}
We first construct a lattice diffusion. Its joint Laplace transforms will
approximate those of every weak solution with the same coefficient and a
fixed initial density.

Fix a spatial cutoff $K>0$. For $N\ge3$, let $\eta:=2K/N\le1$ and
$x_i:=-K+i\eta$, $i=0,\ldots,N$.

At the interior sites $x_1,\ldots,x_{N-1}$, assume that the
reference coefficient $q_0:\R\times[0,\infty)\to[0,\infty)$ satisfies
\begin{equation}\label{fd:reference}
 q_0(x_i,\cdot)\in C^3([0,\infty)),\qquad
 q_0(x_i,0)=0,\qquad q_0(x_i,r)>0\quad(r>0)
\end{equation}
and
\begin{equation}\label{fd:reference-derivatives}
 M_j:=\max_{1\le i\le N-1}\sup_{r\ge0}
       |\partial_r^j q_0(x_i,r)|<\infty\quad(j=1,2,3).
\end{equation}
In particular, $q_0(x_i,r)\le M_1r$.
Condition~\textup{(\ref{fd:reference-density})} of
Theorem~\ref{fd:smoothref} implies \eqref{fd:reference} and
\eqref{fd:reference-derivatives} at the lattice sites.
Let $\mathbf{Q}_\eta$ be the $(N-1)\times(N-1)$ transition rate matrix of the
random walk that jumps from $i$ to each of $i-1$ and $i+1$ at rate
$1/(2\eta^2)$ and is killed upon reaching $0$ or $N$.
Thus, for $\boldsymbol{w}=(w_1,\ldots,w_{N-1})\in\R^{N-1}$, with $w_0=w_N=0$,
\begingroup
\begin{equation}\label{fd:rate-matrix}
 (\mathbf{Q}_\eta\boldsymbol{w})_i=\frac{w_{i-1}-2w_i+w_{i+1}}{2\eta^2},
 \qquad 1\le i\le N-1.
\end{equation}
\endgroup
We construct a diffusion $\boldsymbol Y^\eta=(Y_1^\eta,\ldots,Y_{N-1}^\eta)$
with state space $\R_+^{N-1}=[0,\infty)^{N-1}$.
Let $W^\eta$ be a space--time white noise with intensity $\d s\,\d x$.
For an initial state $\boldsymbol z=(z_1,\ldots,z_{N-1})$, its coordinates satisfy
\begin{equation}\label{fd:lattice-sde}
\begin{aligned}
 Y_i^\eta(t)={}&z_i+\int_0^t
              (\mathbf Q_\eta\boldsymbol Y^\eta(s))_i\,\d s\\
 &+\frac1\eta\int_0^t\int_{x_i-\eta/2}^{x_i+\eta/2}
       \sqrt{q_0(x_i,Y_i^\eta(s))}\,W^\eta(\d s,\d x),
 \qquad 1\le i\le N-1.
\end{aligned}
\end{equation}
The integration intervals are disjoint and have length $\eta$.
We impose the zero boundary values $Y_0^\eta(t)=Y_N^\eta(t)=0$.
The coordinate $Y_i^\eta(t)$ represents the density at $x_i$, so the
total mass is $\eta\sum_iY_i^\eta(t)$.
The following proposition, proved in
Appendix~\ref{fd:lattice-wellposed-proof}, establishes strong existence
and uniqueness for this system.
\begin{proposition}\label{fd:lattice-wellposed}
Suppose that \eqref{fd:reference} and \eqref{fd:reference-derivatives} hold.
Then, for every $\boldsymbol{z}\in\R_+^{N-1}$,
\eqref{fd:lattice-sde} has a unique nonexplosive strong solution
with values in $\R_+^{N-1}$.
\end{proposition}

Derivatives at the boundary of $\R_+^{N-1}$ are understood by continuous
extension from the interior.
For $F\in C_b^2(\R_+^{N-1})$ and $0\le i,j\le N$, define the derivative arrays by
\[
 D_iF:=\begin{cases}
       \partial_{z_i}F,&1\le i\le N-1,\\
       0,&i\in\{0,N\},
      \end{cases}
 \qquad
 D_{ij}F:=\begin{cases}
       \partial_{z_i}\partial_{z_j}F,&1\le i,j\le N-1,\\
       0,&i\in\{0,N\}\text{ or }j\in\{0,N\}.
      \end{cases}
\]
The interior entries are state derivatives; the boundary entries are
prescribed zeros for index differences.
The generator of the lattice diffusion $\boldsymbol Y^\eta$ in
\eqref{fd:lattice-sde} has the differential expression
$\mathcal{L}_\eta:C_b^2(\R_+^{N-1})\to C(\R_+^{N-1})$ given by
\begin{equation}\label{fd:generator}
 \mathcal{L}_\eta F(\boldsymbol{z}):=\sum_{i=1}^{N-1}(\mathbf{Q}_\eta \boldsymbol{z})_iD_iF(\boldsymbol{z})
          +\frac1{2\eta}\sum_{i=1}^{N-1}q_0(x_i,z_i)D_{ii}F(\boldsymbol{z}).
\end{equation}
Thus $\mathbf{Q}_\eta$ acts on vectors indexed by the spatial sites,
whereas $\mathcal{L}_\eta$ acts on functions of the entire density vector.
To apply It\^o's formula at the state boundary, extend
$F\in C_b^2(\R_+^{N-1})$ successively across each coordinate face.
For $z_i<0$, set
\[
 6F(\ldots,-z_i,\ldots)-8F(\ldots,-2z_i,\ldots)
       +3F(\ldots,-3z_i,\ldots).
\]
Since $6(-1)^j-8(-2)^j+3(-3)^j=1$ for $j=0,1,2$, the derivatives
through order two agree at zero, giving a $C^2$ extension.
The same construction, after translation and reflection, applies locally at the faces of a cube.

To compare the lattice approximation with an arbitrary weak solution $u$
as $\eta\downarrow0$, we use their joint Laplace transforms.
Fix observation times $\boldsymbol{t}=(t_1,\ldots,t_k)$ with
$0=t_0<t_1<\cdots<t_k$ and test functions
$\boldsymbol{\phi}=(\phi_1,\ldots,\phi_k)$ with
$\phi_j\in C_c^\infty(\R)_+$.
Define the corresponding lattice functional by
\begin{equation}\label{fd:lattice-laplace}
 H^\eta_{\boldsymbol{t},\boldsymbol{\phi}}(\boldsymbol{Y}^\eta):=\exp\left\{-\sum_{j=1}^k
                 \eta\sum_{i=1}^{N-1}Y_i^\eta(t_j)\phi_j(x_i)\right\}.
\end{equation}
Write $\E_{\boldsymbol z}$ for expectation under the law of
$\boldsymbol Y^\eta$ started from $\boldsymbol z$.
Define the backward functions
\begin{equation}\label{fd:laplace-backward}
 h_s(\boldsymbol{z}):=\E_{\boldsymbol{z}}\left[
 \exp\left\{-\eta\sum_{j:t_j\ge s}\sum_{i=1}^{N-1}
       Y_i^\eta(t_j-s)\phi_j(x_i)\right\}\right],\qquad s\ge0,
\end{equation}
where an empty sum is zero. For the natural filtration
$(\mathcal F_s^\eta)$ of $\boldsymbol Y^\eta$, the Markov property gives
\begin{equation}\label{fd:conditional-laplace}
\begin{aligned}
 &\E\!\left[H^\eta_{\boldsymbol t,\boldsymbol\phi}(\boldsymbol Y^\eta)
                 \mid\mathcal F_s^\eta\right]\\
 &\qquad=\exp\left\{-\eta\sum_{j:t_j<s}\sum_i
                    Y_i^\eta(t_j)\phi_j(x_i)\right\}
               h_s(\boldsymbol Y^\eta(s)).
\end{aligned}
\end{equation}
In particular,
\begin{equation}\label{fd:lattice-expectation}
 h_0(\boldsymbol z)=
 \E_{\boldsymbol z}[H^\eta_{\boldsymbol t,\boldsymbol\phi}(\boldsymbol Y^\eta)].
\end{equation}

Let $(P_t^\eta)_{t\ge0}$ denote the transition semigroup of
$\boldsymbol Y^\eta$. We record its backward equation, both for a general
terminal function and for the joint Laplace functions $h_s$. The proof is in
Appendix~\ref{fd:lattice-backward-proof}.

\begin{proposition}\label{fd:lattice-backward}
Assume the lattice conditions \eqref{fd:reference}--\eqref{fd:reference-derivatives}.
Then the following assertions hold.
\begin{enumerate}[label=\textup{(\roman*)},ref=\roman*,leftmargin=*]
\item\label{fd:semigroup-regularity}
Let $\Phi\in C_b^3(\R_+^{N-1})$. Then $P_r^\eta\Phi\in C_b^3(\R_+^{N-1})$
for every $r\ge0$. For $t>0$, the map
$(s,\boldsymbol z)\mapsto(P_{t-s}^\eta\Phi)(\boldsymbol z)$ is $C^{1,2}$
on $[0,t)\times\R_+^{N-1}$ and satisfies
\begin{equation}\label{fd:semigroup-backward}
 \partial_s(P_{t-s}^\eta\Phi)+\mathcal L_\eta(P_{t-s}^\eta\Phi)=0,
 \qquad 0\le s<t.
\end{equation}
\item\label{fd:laplace-regularity}
Let $h_s$ be defined by \eqref{fd:laplace-backward}.
Then, for each $s\ge0$, $h_s\in C_b^3(\R_+^{N-1})$ and $0\le h_s\le1$.
On each $(t_{j-1},t_j)\times\R_+^{N-1}$, the map
$(s,\boldsymbol z)\mapsto h_s(\boldsymbol z)$ is $C^{1,2}$ and satisfies
\begingroup
\begin{equation}\label{fd:laplace-backward-equation}
 \partial_s h_s+\mathcal L_\eta h_s=0.
\end{equation}
\endgroup
At each observation time $t_j$, the right limit
$h_{t_j+}(\boldsymbol z):=\lim_{s\downarrow t_j}h_s(\boldsymbol z)$ satisfies
\begingroup
\begin{equation}\label{fd:observation-time-identity}
 h_{t_j}(\boldsymbol z)=\exp\!\left\{-\eta\sum_i z_i\phi_j(x_i)\right\}
                         h_{t_j+}(\boldsymbol z),\qquad 1\le j\le k,
\end{equation}
\endgroup
and $h_s=1$ for $s>t_k$.
\end{enumerate}
\end{proposition}

\subsection{Comparison with weak solutions}\label{fd:consistency}
Fix a finite time horizon $T$ with $0<t_1<\cdots<t_k\le T$.
Throughout this subsection, weak solutions are only required to be
defined on $[0,T]$.
Fix $u_0\in C_b(\R)_+\cap L^1(\R)$ and let $u$ be any weak solution
of \eqref{eq:spde-q} with initial value $u_0$, where
$q:\R\times[0,\infty)\to[0,\infty)$ is continuous and $q(x,r)\le Cr$.
Let $W$ be the driving space--time white noise.

For $1\le i\le N-1$, define
\[
 \chi_i(x):=
 \begin{cases}
  \dfrac{x-x_{i-1}}{\eta},&x_{i-1}\le x\le x_i,\\[2pt]
  \dfrac{x_{i+1}-x}{\eta},&x_i<x\le x_{i+1},\\[2pt]
  0,&\text{otherwise},
 \end{cases}
 \qquad x\in\R.
\]
Let $\boldsymbol Y^\eta$ be the lattice diffusion
\eqref{fd:lattice-sde} with coefficient $q_0$ and initial vector
$\boldsymbol v^\eta=(v_i^\eta)_{i=1}^{N-1}$, where
\begin{equation}\label{fd:initial-vector}
 v_i^\eta:=\frac1\eta\int_\R u_0(x)\chi_i(x)\,\d x,
 \qquad 1\le i\le N-1.
\end{equation}
Write $H=H_{\boldsymbol t,\boldsymbol\phi}$ and
$H^\eta=H^\eta_{\boldsymbol t,\boldsymbol\phi}$ for the joint Laplace
functionals fixed in Subsection~\ref{sec:reference-comparison}.

We next establish bounds on
$\E[H(u)]-\E[H^\eta(\boldsymbol Y^\eta)]$.
When $q=q_0$, these bounds will show that the difference tends to zero
as $\eta\downarrow0$ and then $K\to\infty$, giving uniqueness for the
smooth equation in Theorem~\ref{fd:smoothref}.
When $q$ and $q_0$ are locally ordered, applying the bounds also to a
solution with coefficient $q_0$ will eliminate the common lattice
expectation and yield Theorem~\ref{fd:comparison}.

To state these bounds, we first specify the spatial cutoff and stopping
level. Choose $R_H$ so that the tests are supported in $[-R_H,R_H]$,
and take $K>R_H$ and $R>\norm{u_0}_\infty$.
We stop the comparison when $\norm{u_t}_\infty$ first reaches $R$. Set
\begin{equation}\label{fd:local-errors}
 \tau_R:=\inf\{t\in[0,T]:\norm{u_t}_\infty\ge R\},\qquad
 \delta_R(u_0):=1\wedge
 \frac{C_{T,C,\|u_0\|_\infty}\norm{u_0}_1}{(R-\norm{u_0}_\infty)^{16}}.
\end{equation}

The following proposition gives the desired comparison bounds.
\begin{proposition}\label{fd:finite}
Let $q$ be continuous with $0\le q(x,r)\le Cr$, and let the
reference coefficient $q_0$ satisfy conditions~\textup{(\ref{fd:reference-density})}
and~\textup{(\ref{fd:reference-space})} of Theorem~\ref{fd:smoothref}.
Let $u$ be any weak solution of \eqref{eq:spde-q} with initial value
$u_0\in C_b(\R)_+\cap L^1(\R)$.
Then the following estimates hold
with a common nonnegative error $e_\eta\to0$ as $\eta\downarrow0$,
chosen independently of $R$.
\begin{enumerate}[label=\textup{(\roman*)},ref=\roman*,leftmargin=*]
\item\label{fd:finite-lower-part}
If $q_0\le q$ on $[-K,K]\times[0,R]$, then
\begin{equation}\label{fd:finite-lower}
 \E[H(u)]-\E[H^\eta(\boldsymbol Y^\eta)]
 \ge-\delta_R(u_0)
    -\frac{T\norm{u_0}_\infty}{K-R_H}\sum_{j=1}^k\norm{\phi_j}_\infty-e_\eta.
\end{equation}
\item\label{fd:finite-upper-part}
If $q\le q_0$ on $[-K,K]\times[0,R]$, then
\begin{equation}\label{fd:finite-upper}
 \E[H(u)]-\E[H^\eta(\boldsymbol Y^\eta)]
 \le \delta_R(u_0)+e_\eta.
\end{equation}
\item\label{fd:finite-reference-part}
If $q=q_0$, then
\begin{equation}\label{fd:reference-sign}
 -\frac{T\norm{u_0}_\infty}{K-R_H}\sum_{j=1}^k\norm{\phi_j}_\infty-e_\eta
 \le \E[H(u)]-\E[H^\eta(\boldsymbol Y^\eta)]
 \le e_\eta.
\end{equation}
\end{enumerate}
All constants involving density derivatives of $q_0$ occur only in $e_\eta$.
\end{proposition}

We introduce an auxiliary process $\boldsymbol Z$ for the proof of
Proposition~\ref{fd:finite}. The proof has two steps, one for each difference
on the right-hand side of
\begin{equation}\label{fd:comparison-decomposition}
 \E[H(u)]-\E[H^\eta(\boldsymbol Y^\eta)]
 =\bigl(\E[H(u)]-\E[H^\eta(\boldsymbol Z)]\bigr)
  +\bigl(\E[H^\eta(\boldsymbol Z)]-\E[H^\eta(\boldsymbol Y^\eta)]\bigr),
\end{equation}
where $\boldsymbol Z(s)=(Z_1(s),\ldots,Z_{N-1}(s))$ consists of the local averages
\begin{equation}\label{fd:local-averages}
 Z_i(s):=\frac1\eta\int_\R u_s(x)\chi_i(x)\,\d x,\qquad
 Z_i(0)=v_i^\eta,\qquad 1\le i\le N-1.
\end{equation}
As in \eqref{fd:lattice-laplace}, set
\begin{equation}\label{fd:local-laplace}
 H^\eta(\boldsymbol Z):=\exp\left\{-\eta\sum_{j=1}^k
                  \sum_{i=1}^{N-1}Z_i(t_j)\phi_j(x_i)\right\}.
\end{equation}

Put $r_i(s):=u_s(x_i)-Z_i(s)$ for $1\le i\le N-1$,
set $r_0=r_N=0$, and write $\boldsymbol r=(r_1,\ldots,r_{N-1})$.
The proof in Appendix~\ref{cr:sec:regularity} tests the weak
equation against smooth approximations of the hat functions.
\begin{lemma}\label{fd:hats}
\begingroup
For $1\le i\le N-1$ and $0\le t\le T$, the local averages satisfy
\begin{equation}\label{fd:local-martingale}
\begin{aligned}
 Z_i(t)={}&v_i^\eta+\int_0^t
       \bigl((\mathbf Q_\eta\boldsymbol Z(s))_i
            +(\mathbf Q_\eta\boldsymbol r(s))_i\bigr)\,\d s\\
 &+\frac1{2\eta^2}\int_0^t
       \bigl(\1_{\{i=1\}}u_s(-K)+\1_{\{i=N-1\}}u_s(K)\bigr)\,\d s\\
 &+\frac1\eta\int_0^t\int_\R
       \chi_i(x)\sqrt{q(x,u_s(x))}\,W(\d s,\d x).
\end{aligned}
\end{equation}
Let $N_i(t)$ denote the last term in \eqref{fd:local-martingale}, where $W$
is the white noise driving $u$. Then the processes $N_i$ are continuous
square-integrable martingales with
\endgroup
\begin{equation}\label{fd:hatbracket}
 \d[N_i,N_j]_s=\eta^{-2}\int_\R q(x,u_s(x))
                              \chi_i(x)\chi_j(x)\,\d x\,\d s.
\end{equation}
Moreover,
\begin{equation}\label{fd:haterror}
 \int_0^T\left(\E|r_i(s)|+
       \sup_{|x-x_i|\le\eta}\E|u_s(x)-Z_i(s)|\right)\d s
       \le C_{T,C,\|u_0\|_\infty}\sqrt\eta.
\end{equation}
\end{lemma}

The following mean and exit estimates are proved in
Appendix~\ref{cr:sec:regularity}.
\begin{lemma}\label{fd:mean-exit}
Let $u$ be any weak solution of \eqref{eq:spde-q} on $[0,T]$
with initial value $u_0\in C_b(\R)_+\cap L^1(\R)$.
Then, for $0\le s\le T$, $x\in\R$ and $R>\norm{u_0}_\infty$,
\begin{equation}\label{fd:solution-estimates}
 \E[u_s(x)]\le\norm{u_0}_\infty,\qquad
 \E[\norm{u_s}_1]=\norm{u_0}_1,\qquad
 \Pp(\tau_R\le T)\le \delta_R(u_0),
\end{equation}
where $\tau_R$ and $\delta_R(u_0)$ are defined in \eqref{fd:local-errors}.
\end{lemma}

Recall from \eqref{fd:laplace-backward} that $h_s(\boldsymbol z)$
is the joint Laplace transform of the observations at times $t_j\ge s$ when
the reference lattice diffusion for $q_0$ starts from $\boldsymbol z$ at time $s$.
The derivative signs
determine the direction of comparison; the differences and endpoint
bounds control the errors. Their proof is in
Appendix~\ref{fd:backward-bounds-proof}.
\begin{lemma}\label{fd:cone}
Assume the lattice conditions \eqref{fd:reference}--\eqref{fd:reference-derivatives} and let
$h_s$ be defined by \eqref{fd:laplace-backward}.
Then the following bounds hold uniformly in
$0\le s\le T$ and $\boldsymbol z\in\R_+^{N-1}$.
\begin{enumerate}[label=\textup{(\roman*)},leftmargin=*]
\item For $1\le i,j\le N-1$,
\begin{equation}\label{fd:comparison-signs}
 D_i h_s\le0,\qquad D_{ij}h_s\ge0,\qquad |D_i h_s|\le\eta\sum_{\ell=1}^k\norm{\phi_\ell}_\infty.
\end{equation}
\item For $1\le i,j\le N-1$,
\begin{equation}\label{fd:comparison-derivatives}
 |D_{ij}h_s|\le C_*\eta^2,\qquad
 |D_{i-1}h_s-2D_i h_s+D_{i+1}h_s|
 \le C_*\eta^3\bigl(1+\log(1+\eta^{-2})\bigr).
\end{equation}
\item For $0\le i\le N-1$ and $1\le j\le N-1$,
\begin{equation}\label{fd:comparison-mixed-difference}
 |D_{i+1,j}h_s-D_{ij}h_s|\le C_*\eta^{5/2}.
\end{equation}
\item For the first and last state coordinates,
\begin{equation}\label{fd:comparison-edge}
 |D_1h_s|,\ |D_{N-1}h_s|
       \le\frac{\eta^2}{K-R_H}\sum_{\ell=1}^k\norm{\phi_\ell}_\infty.
\end{equation}
\end{enumerate}
For fixed $K,T,\boldsymbol t,\boldsymbol\phi$ and fixed upper
bounds on $M_1,M_2,M_3$, the constant $C_*$ is uniform in $\eta$.
\end{lemma}

\begin{proof}[Proof of Proposition~\ref{fd:finite}]
\emph{Step 1.}
{We first bound $\big|\E[H(u)]-\E[H^\eta(\boldsymbol Z)]\big|$.}
By \eqref{fd:local-laplace} and \eqref{fd:local-averages},
\[
 H^\eta(\boldsymbol Z)
 =\exp\!\left\{-\sum_{j=1}^k\int_\R u_{t_j}(x)
       \sum_{i=1}^{N-1}\phi_j(x_i)\chi_i(x)\,\d x\right\}.
\]
\begingroup
Since $K>R_H$, we have $\phi_j(\pm K)=0$. For $x$ in any cell
$[x_i,x_{i+1}]$, including the two boundary cells,
\[
\begin{aligned}
 \left|\sum_{\ell=1}^{N-1}\phi_j(x_\ell)\chi_\ell(x)-\phi_j(x)\right|
 &=\left|\frac{x_{i+1}-x}{\eta}\bigl(\phi_j(x_i)-\phi_j(x)\bigr)
       +\frac{x-x_i}{\eta}\bigl(\phi_j(x_{i+1})-\phi_j(x)\bigr)\right|\\
 &\le\eta\norm{\phi_j'}_\infty .
\end{aligned}
\]
Both functions vanish outside $[-K,K]$. Using \eqref{red:laplace}, the
inequality $|\e^{-a}-\e^{-b}|\le|a-b|$ for $a,b\ge0$, and
\eqref{fd:solution-estimates}, we obtain
\[
 \big|\E[H(u)]-\E[H^\eta(\boldsymbol Z)]\big|
 \le\eta\sum_{j=1}^k\norm{\phi_j'}_\infty\,\E\big[\norm{u_{t_j}}_1\big]
 =\eta\norm{u_0}_1\sum_{j=1}^k\norm{\phi_j'}_\infty .
\]
\endgroup

\smallskip\noindent
\emph{Step 2.}
\begingroup
We next compare $\E[H^\eta(\boldsymbol Z)]$ with $\E[H^\eta(\boldsymbol Y^\eta)]$.
For $0\le s\le T$, let $\Pi_s$ be the Laplace functional of $\boldsymbol Z$
over the observation times before $s$:
\[
 \Pi_s:=\exp\left\{-\eta\sum_{j:t_j<s}\sum_{i=1}^{N-1}
                     Z_i(t_j)\phi_j(x_i)\right\}.
\]
Recall the backward function $h_s$ from \eqref{fd:laplace-backward}. The
product $\Pi_s\,h_s(\boldsymbol Z(s))\in[0,1]$ takes the form
\[
 \begin{aligned}
  \Pi_s\,h_s(\boldsymbol Z(s))
  ={}&\exp\left\{-\eta\sum_{j:t_j<s}\sum_{i=1}^{N-1}
                      Z_i(t_j)\phi_j(x_i)\right\}\\
     &\times\E_{\boldsymbol Z(s)}\!\left[
       \exp\left\{-\eta\sum_{j:t_j\ge s}\sum_{i=1}^{N-1}
                   Y_i^\eta(t_j-s)\phi_j(x_i)\right\}\right].
 \end{aligned}
\]
Since $t_k\le T$, evaluating the product at $s=0$ and $s=T$ gives
\[
 \Pi_0\,h_0(\boldsymbol Z(0))=\E[H^\eta(\boldsymbol Y^\eta)],
 \qquad
 \Pi_T\,h_T(\boldsymbol Z(T))=H^\eta(\boldsymbol Z).
\]
\endgroup

\begingroup
For fixed $\boldsymbol z$, $s\mapsto h_s(\boldsymbol z)$ may jump at an
observation time. On each open interval $(t_{\ell-1},t_\ell)$, the map
$(s,\boldsymbol z)\mapsto h_s(\boldsymbol z)$ is $C^{1,2}$ by
Proposition~\ref{fd:lattice-backward}\textup{(\ref{fd:laplace-regularity})}.
The backward equation \eqref{fd:laplace-backward-equation} and the generator
formula \eqref{fd:generator} for $\boldsymbol Y^\eta$ give, with all
derivatives below evaluated at $\boldsymbol Z(s)$,
\[
 \begin{aligned}
  (\partial_s h_s)(\boldsymbol Z(s))
  &=-(\mathcal L_\eta h_s)(\boldsymbol Z(s))\\
  &=-\sum_i(\mathbf Q_\eta\boldsymbol Z(s))_iD_i h_s
    -\frac1{2\eta}\sum_i q_0(x_i,Z_i(s))D_{ii}h_s.
 \end{aligned}
\]
For $\ell=1,\ldots,k$ and $t_{\ell-1}<s<t_\ell$, $\Pi_s$ is constant and
$[Z_i,Z_j]=[N_i,N_j]$ by \eqref{fd:local-martingale}. It\^o's formula gives
\begin{equation}\label{fd:backward-ito}
\begin{aligned}
 \d\bigl(\Pi_s\,h_s(\boldsymbol Z(s))\bigr)
 &=\Pi_s\,\biggl[(\partial_s h_s)\,\d s
       +\sum_i D_i h_s\,\d Z_i(s)
       +\frac{1}{2}\sum_{i,j} D_{ij}h_s\,\d[Z_i,Z_j]_s\biggr]\\[2pt]
 &=\Pi_s\sum_i D_i h_s\,
       \bigl(\d Z_i(s)-(\mathbf Q_\eta\boldsymbol Z(s))_i\,\d s\bigr)\\
 &\quad{}+\frac{1}{2}\,\Pi_s\sum_{i,j} D_{ij}h_s\,\d[N_i,N_j]_s
       -\frac{1}{2\eta}\,\Pi_s\sum_i q_0(x_i,Z_i(s))\,D_{ii}h_s\,\d s.
\end{aligned}
\end{equation}
At each $t_\ell<T\wedge\tau_R$, the definition of $\Pi_s$ and
\eqref{fd:observation-time-identity} give
\[
 \begin{aligned}
 &\Pi_{t_\ell}h_{t_\ell}(\boldsymbol Z(t_\ell))
  -\Pi_{t_\ell+}h_{t_\ell+}(\boldsymbol Z(t_\ell))\\
 &\quad=\Pi_{t_\ell}\biggl[h_{t_\ell}(\boldsymbol Z(t_\ell))
  -\exp\!\biggl\{-\eta\sum_i Z_i(t_\ell)\phi_\ell(x_i)\biggr\}
       h_{t_\ell+}(\boldsymbol Z(t_\ell))\biggr]=0.
 \end{aligned}
\]
The product is constant after $t_k$. Integrating \eqref{fd:backward-ito} up to
$T\wedge\tau_R$ and taking expectations gives the first equality below.
The second uses \eqref{fd:local-martingale} and \eqref{fd:hatbracket}.
\begin{align}
 &\E\left[\Pi_{T\wedge\tau_R}\,h_{T\wedge\tau_R}(\boldsymbol Z(T\wedge\tau_R))
       -\Pi_0\,h_0(\boldsymbol Z(0))\right]\notag\\
 &=\E\int_0^{T\wedge\tau_R}\Pi_s\sum_i D_i h_s\,
       \bigl(\d Z_i(s)-(\mathbf Q_\eta\boldsymbol Z(s))_i\,\d s\bigr)\notag\\
 &\quad{}+\frac{1}{2}\E\int_0^{T\wedge\tau_R}\Pi_s\sum_{i,j} D_{ij}h_s\,\d[N_i,N_j]_s
       -\frac{1}{2\eta}\E\int_0^{T\wedge\tau_R}\Pi_s\sum_i
          q_0(x_i,Z_i(s))\,D_{ii}h_s\,\d s\notag\\[2pt]
 &=\E\int_0^{T\wedge\tau_R}\Pi_s\sum_i
       D_i h_s\,(\mathbf Q_\eta\boldsymbol r(s))_i\,\d s\notag\\
 &\quad{}+\frac{1}{2\eta^2}\E\int_0^{T\wedge\tau_R}\Pi_s\,
       \bigl(u_s(-K)\,D_1h_s+u_s(K)\,D_{N-1}h_s\bigr)\,\d s\notag\\
 &\quad{}+\frac{1}{2\eta^2}\E\int_0^{T\wedge\tau_R}\Pi_s\,
       \biggl(\int_{-K}^K q(x,u_s(x))\sum_{i,j}
                D_{ij}h_s\,\chi_i(x)\chi_j(x)\,\d x
              -\eta\sum_i q_0(x_i,Z_i(s))\,D_{ii}h_s\biggr)\,\d s\notag\\
 &\eqqcolon I_1+I_2+I_3(q).\label{fd:stopped-comparison}
\end{align}
\endgroup

\smallskip\noindent
\begingroup
For $I_1$, the formula \eqref{fd:rate-matrix} for $\mathbf Q_\eta$ and the
conventions $r_0=r_N=0$ and $D_0h_s=D_Nh_s=0$ give
\[
 \begin{aligned}
 I_1
 &=\frac{1}{2\eta^2}\E\int_0^{T\wedge\tau_R}\Pi_s
       \sum_{i=1}^{N-1} D_i h_s\,
       \bigl(r_{i-1}(s)-2r_i(s)+r_{i+1}(s)\bigr)\,\d s\\
 &=\frac{1}{2\eta^2}\E\int_0^{T\wedge\tau_R}\Pi_s
       \sum_{i=1}^{N-1} r_i(s)\,
       \bigl(D_{i-1}h_s-2D_i h_s+D_{i+1}h_s\bigr)\,\d s.
 \end{aligned}
\]
\endgroup
Since $0\le\Pi_s\le1$ and $\eta(N-1)=2K-\eta\le2K$,
\eqref{fd:comparison-derivatives} and \eqref{fd:haterror} give
\[
\begin{aligned}
 |I_1|
 &\le\frac{C_*\eta}{2}\bigl(1+\log(1+\eta^{-2})\bigr)
       \sum_{i=1}^{N-1}\int_0^T\E[|r_i(s)|]\,\d s\\
 &\le C_0\sqrt\eta\,\bigl(1+\log(1+\eta^{-2})\bigr).
\end{aligned}
\]
Here and below, $C_0$ is a finite constant independent of $\eta$ and $R$.

\smallskip\noindent
\begingroup
For $I_2$, \eqref{fd:comparison-signs}, \eqref{fd:comparison-edge} and the mean bound
$\E[u_s(\pm K)]\le\norm{u_0}_\infty$ in \eqref{fd:solution-estimates} give
\begin{equation}\label{fd:spatial-error}
\begin{aligned}
 0\le-I_2
 &\le\frac{1}{2(K-R_H)}
       \biggl(\int_0^T\E[u_s(-K)+u_s(K)]\,\d s\biggr)
       \sum_{j=1}^k\norm{\phi_j}_\infty\\
 &\le\frac{T\norm{u_0}_\infty}{K-R_H}\sum_{j=1}^k\norm{\phi_j}_\infty.
\end{aligned}
\end{equation}
\endgroup

\smallskip\noindent
\begingroup
We need a lower bound on $I_3(q)$ for \eqref{fd:finite-lower}, an upper
bound for \eqref{fd:finite-upper}, and both bounds for \eqref{fd:reference-sign}.
Keeping the solution $u$ fixed, define
$I_3(q_0)$ by replacing $q(x,u_s(x))$ with $q_0(x,u_s(x))$ in the spatial
integral in \eqref{fd:stopped-comparison}. The lattice sum cancels in the
difference, giving
\[
 I_3(q)-I_3(q_0)
 =\frac{1}{2\eta^2}\E\int_0^{T\wedge\tau_R}\Pi_s
   \int_{-K}^K (q-q_0)(x,u_s(x))
   \sum_{i,j}D_{ij}h_s\,\chi_i(x)\chi_j(x)\,\d x\,\d s .
\]
For $|x|\le K$ and $s<\tau_R$, $(x,u_s(x))\in[-K,K]\times[0,R]$.
Since $\Pi_s,\chi_i(x)\ge0$ and $D_{ij}h_s\ge0$ by \eqref{fd:comparison-signs},
the coefficient order on this set gives
\[
\begin{aligned}
 q_0\le q &\quad\Longrightarrow\quad I_3(q)\ge I_3(q_0)\ge-|I_3(q_0)|,\\
 q\le q_0 &\quad\Longrightarrow\quad I_3(q)\le I_3(q_0)\le |I_3(q_0)|,\\
 q=q_0    &\quad\Longrightarrow\quad I_3(q)=I_3(q_0).
\end{aligned}
\]
Thus in all three cases it suffices to show that $|I_3(q_0)|\to0$ as
$\eta\downarrow0$, uniformly in $R$. Each hat has base $2\eta$ and height $1$,
so the lattice sum in $I_3(q_0)$ satisfies
\[
\begin{aligned}
 \eta\sum_i q_0(x_i,Z_i(s))D_{ii}h_s
 &=\sum_i q_0(x_i,Z_i(s))D_{ii}h_s\int_{-K}^K\chi_i(x)\,\d x\\
 &=\int_{-K}^K\sum_i q_0(x_i,Z_i(s))D_{ii}h_s\,\chi_i(x)\,\d x .
\end{aligned}
\]
Combining the two spatial integrals in $I_3(q_0)$, we decompose the integrand as
\begin{equation}\label{fd:coefficient-difference}
\begin{aligned}
 &q_0(x,u_s(x))\sum_{i,j}D_{ij}h_s\chi_i(x)\chi_j(x)
       -\sum_i q_0(x_i,Z_i(s))D_{ii}h_s\chi_i(x)\\
 &\quad=q_0(x,u_s(x))\left(\sum_{i,j}D_{ij}h_s\chi_i(x)\chi_j(x)
                        -\sum_iD_{ii}h_s\chi_i(x)\right)\\
 &\qquad+\sum_i D_{ii}h_s\chi_i(x)
       \bigl(q_0(x,u_s(x))-q_0(x_i,Z_i(s))\bigr)
 \eqqcolon J_1(s,x)+J_2(s,x).
\end{aligned}
\end{equation}
\endgroup
\begingroup
Set $M_{1,K}:=\sup_{|y|\le K,\,r\ge0}|\partial_r q_0(y,r)|$, which is
finite by condition~\textup{(\ref{fd:reference-density})} of
Theorem~\ref{fd:smoothref}. Since $q_0(y,0)=0$, we have
$q_0(y,r)\le M_{1,K}r$ and $|q_0(y,r)-q_0(y,r')|\le M_{1,K}|r-r'|$ for all
$y\in[-K,K]$ and $r,r'\ge0$.

To estimate $J_1$, fix a cell $[x_\ell,x_{\ell+1}]$ with $0\le\ell\le N-1$.
On this cell, the only nonzero hat functions among
$\chi_1,\ldots,\chi_{N-1}$ are $\chi_\ell(x)=(x_{\ell+1}-x)/\eta$ (when
$\ell\ge1$) and $\chi_{\ell+1}(x)=(x-x_\ell)/\eta$ (when $\ell\le N-2$).
Substituting these linear weights and using the zero-index convention
$D_{0j}h_s=D_{j0}h_s=D_{Nj}h_s=D_{jN}h_s=0$ on the two boundary cells gives
\[
\begin{aligned}
 &\sum_{i,j}D_{ij}h_s\,\chi_i(x)\chi_j(x)-\sum_i D_{ii}h_s\,\chi_i(x)\\
 &\quad=-\frac{(x-x_\ell)(x_{\ell+1}-x)}{\eta^2}
   \bigl(D_{\ell\ell}h_s-2D_{\ell,\ell+1}h_s+D_{\ell+1,\ell+1}h_s\bigr).
\end{aligned}
\]
By symmetry of the Hessian,
\[
 D_{\ell\ell}h_s-2D_{\ell,\ell+1}h_s+D_{\ell+1,\ell+1}h_s
 =(D_{\ell\ell}h_s-D_{\ell+1,\ell}h_s)
  +(D_{\ell+1,\ell+1}h_s-D_{\ell,\ell+1}h_s).
\]
By \eqref{fd:comparison-mixed-difference} and the zero-index convention
(at $\ell=0$ we have $D_{00}h_s-D_{10}h_s=0$, and at $\ell=N-1$ we have
$D_{NN}h_s-D_{N-1,N}h_s=0$), each difference on the right has absolute
value at most $C_*\eta^{5/2}$. Since $0\le(x-x_\ell)(x_{\ell+1}-x)/\eta^2\le1/4$ on
$[x_\ell,x_{\ell+1}]$ and $q_0(x,u_s(x))\le M_{1,K}u_s(x)$, we obtain
\begin{equation}\label{fd:J1-bound}
 |J_1(s,x)|
 \le \frac{1}{2}C_*\eta^{5/2}\,q_0(x,u_s(x))
 \le \frac{1}{2}C_*M_{1,K}\eta^{5/2}\,u_s(x).
\end{equation}

To estimate $J_2$, we separate the spatial and density increments in
$q_0(x,u_s(x))-q_0(x_i,Z_i(s))$. Set
\[
 \omega_{0,K}(a):=
 \sup_{\substack{x,y\in[-K,K]\\ |x-y|\le a,\ r>0}}
 \frac{|q_0(x,r)-q_0(y,r)|}{r},\qquad a>0,
\]
so that $\omega_{0,K}(a)\to0$ as $a\downarrow0$ by
condition~\textup{(\ref{fd:reference-space})} of Theorem~\ref{fd:smoothref}.
For $x\in\operatorname{supp}\chi_i$, we have $|x-x_i|\le\eta$, so the
definition of $\omega_{0,K}$ and the Lipschitz bound $M_{1,K}$ in $r$ give
\[
\begin{aligned}
 |q_0(x,u_s(x))-q_0(x_i,Z_i(s))|
 &\le |q_0(x,u_s(x))-q_0(x_i,u_s(x))|
      +|q_0(x_i,u_s(x))-q_0(x_i,Z_i(s))|\\
 &\le u_s(x)\,\omega_{0,K}(\eta)+M_{1,K}|u_s(x)-Z_i(s)|.
\end{aligned}
\]
Combining this estimate with $|D_{ii}h_s|\le C_*\eta^2$ from
\eqref{fd:comparison-derivatives} and $\sum_{i=1}^{N-1}\chi_i(x)\le1$ yields
\begin{equation}\label{fd:J2-bound}
\begin{aligned}
 |J_2(s,x)|
 &\le C_*\eta^2\sum_{i=1}^{N-1}\chi_i(x)
       \bigl(u_s(x)\,\omega_{0,K}(\eta)+M_{1,K}|u_s(x)-Z_i(s)|\bigr)\\
 &\le C_*\eta^2\biggl(u_s(x)\,\omega_{0,K}(\eta)
       +M_{1,K}\sum_{i=1}^{N-1}\chi_i(x)\,|u_s(x)-Z_i(s)|\biggr).
\end{aligned}
\end{equation}

We now combine \eqref{fd:J1-bound} and \eqref{fd:J2-bound} to bound
$|I_3(q_0)|$. Since $0\le\Pi_s\le1$ and $T\wedge\tau_R\le T$,
\eqref{fd:coefficient-difference} gives
\begin{equation}\label{fd:I3-bound}
\begin{aligned}
 |I_3(q_0)|
 &\le \frac{1}{2\eta^2}\E\int_0^T\!\int_{-K}^K
        \bigl(|J_1(s,x)|+|J_2(s,x)|\bigr)\,\d x\,\d s\\
 &\le \frac{C_*}{2}\bigl(M_{1,K}\sqrt\eta+\omega_{0,K}(\eta)\bigr)
        \int_0^T\E\big[\norm{u_s}_1\big]\,\d s\\
 &\quad{}+\frac{C_*M_{1,K}}{2}\sum_{i=1}^{N-1}\int_{-K}^K\chi_i(x)\!
        \int_0^T\E\big[|u_s(x)-Z_i(s)|\big]\,\d s\,\d x\\
 &\le C_0\bigl(\sqrt\eta+\omega_{0,K}(\eta)\bigr).
\end{aligned}
\end{equation}
Here the last inequality uses $\E[\norm{u_s}_1]=\norm{u_0}_1$ from
\eqref{fd:solution-estimates} for the first term, and \eqref{fd:haterror}
together with $\sum_{i=1}^{N-1}\int_{-K}^K\chi_i(x)\,\d x=(N-1)\eta\le2K$
for the second (since $|x-x_i|\le\eta$ on $\operatorname{supp}\chi_i$).

\smallskip\noindent
Combining the bound on $|I_1|$ with \eqref{fd:I3-bound} yields
$|I_1|+|I_3(q_0)|\le e_\eta$, where
\[
 e_\eta:=C_0\bigl[\sqrt\eta\bigl(1+\log(1+\eta^{-2})\bigr)
                   +\omega_{0,K}(\eta)\bigr]\longrightarrow0
 \qquad\text{as }\eta\downarrow0 .
\]
To pass from the stopped identity \eqref{fd:stopped-comparison} to
$\E[H^\eta(\boldsymbol Z)]-\E[H^\eta(\boldsymbol Y^\eta)]$, recall that
$\Pi_0 h_0(\boldsymbol Z(0))=\E[H^\eta(\boldsymbol Y^\eta)]$ and
$\Pi_T h_T(\boldsymbol Z(T))=H^\eta(\boldsymbol Z)$. Since both
$H^\eta(\boldsymbol Z)$ and
$\Pi_{T\wedge\tau_R}h_{T\wedge\tau_R}(\boldsymbol Z(T\wedge\tau_R))$ lie
in $[0,1]$ and agree on $\{\tau_R>T\}$, \eqref{fd:solution-estimates} gives
\[
 \left|\E[H^\eta(\boldsymbol Z)]
 -\E\!\left[\Pi_{T\wedge\tau_R}
 h_{T\wedge\tau_R}(\boldsymbol Z(T\wedge\tau_R))\right]\right|
 \le\Pp(\tau_R\le T)\le \delta_R(u_0).
\]
Substituting this bound, $|I_1|+|I_3(q_0)|\le e_\eta$, the sign
conditions on $I_3(q)$ above, and the bound \eqref{fd:spatial-error} on
$I_2$ (in particular $I_2\le0$) into \eqref{fd:stopped-comparison} yields
\begin{align}
 \E[H^\eta(\boldsymbol Z)]-\E[H^\eta(\boldsymbol Y^\eta)]
 &\ge-\delta_R(u_0)-\frac{T\norm{u_0}_\infty}{K-R_H}\sum_{j=1}^k\norm{\phi_j}_\infty
      -e_\eta &&\text{if }q_0\le q,
 \label{fd:hat-laplace-lower}\\
 \E[H^\eta(\boldsymbol Z)]-\E[H^\eta(\boldsymbol Y^\eta)]
 &\le \delta_R(u_0)+e_\eta &&\text{if }q\le q_0,
 \label{fd:hat-laplace-upper}
\end{align}
where the coefficient orders hold on $[-K,K]\times[0,R]$.

Finally, adding the Step~1 bound on
$\big|\E[H(u)]-\E[H^\eta(\boldsymbol Z)]\big|$ in
\eqref{fd:comparison-decomposition} and increasing $C_0$ in $e_\eta$ to
absorb the $O(\eta)$ error gives \eqref{fd:finite-lower} and
\eqref{fd:finite-upper}. When $q=q_0$, both bounds hold for every
$R>\norm{u_0}_\infty$; letting $R\to\infty$ gives \eqref{fd:reference-sign},
since $\delta_R(u_0)\to0$ and $e_\eta$ is independent of $R$.
\endgroup
\end{proof}

\subsection{Completion of the proofs}\label{fd:continuum}
We first prove the local comparison theorem.
Uniqueness for the reference equation then follows by taking the same
coefficient on both sides. Existence follows from the particle
construction and Theorem~\ref{cr:closedness}.

\begin{proof}[Proof of Theorem~\ref{fd:comparison}]
Write $H=H_{\boldsymbol t,\boldsymbol\phi}$.
\begingroup
Take $K=A$ in Proposition~\ref{fd:finite} and set
\[
 \varepsilon_{A,R}:=\delta_R(u_0)
     +\frac{T\norm{u_0}_\infty}{A-R_H}\sum_{j=1}^k\norm{\phi_j}_\infty.
\]
For fixed $T,u_0,\boldsymbol t,\boldsymbol\phi,C$, this error is independent
of $q,q_0,u,u^{(0)}$ and tends to zero as $A,R\to\infty$ by \eqref{fd:local-errors}.
If $q_0\le q$ on $[-A,A]\times[0,R]$, then
\eqref{fd:finite-lower} and \eqref{fd:reference-sign} give
\[
 \E[H(u)]-\E[H^\eta(\boldsymbol Y^\eta)]
    \ge -\varepsilon_{A,R}-e_\eta
\]
and
\[
 \E[H(u^{(0)})]-\E[H^\eta(\boldsymbol Y^\eta)]
    \le e_\eta,
\]
with a common $e_\eta\to0$. Subtracting the second inequality from the first gives
\[
 \E[H(u)]-\E[H(u^{(0)})]
 \ge -\varepsilon_{A,R}-2e_\eta.
\]
Letting $\eta\downarrow0$, we obtain
\[
 \E[H(u)]-\E[H(u^{(0)})]\ge -\varepsilon_{A,R}.
\]
If $q\le q_0$ on $[-A,A]\times[0,R]$, the same argument with
\eqref{fd:finite-upper} and \eqref{fd:reference-sign} gives
\[
 \E[H(u)]-\E[H(u^{(0)})]\le \varepsilon_{A,R}.
\]
\endgroup
\end{proof}

\begin{proof}[Proof of Theorem~\ref{fd:smoothref}]
\emph{Existence.}
Since Proposition~\ref{red:particle} requires compactly supported
initial data, we truncate $u_0$ in space. For fixed $x$, the ratio $q(x,r)/r$
may have no limit as $r\downarrow0$. We therefore define the branching rate
$G_n(x,r)$ using the ratio at $r+n^{-1}>0$.
Choose $\chi_n\in C_c^\infty(\R)$ with $0\le\chi_n\le1$ and
$\chi_n=1$ on $[-n,n]$, and put
\[
 u_0^n:=\chi_nu_0,\qquad
 G_n(x,r):=\frac{q(x,r+n^{-1})}{r+n^{-1}},\qquad
 q_n(x,r):=rG_n(x,r).
\]
Then $G_n$ is continuous and $0\le G_n\le C$, so it satisfies
\condHone{}. Also $q_n(x,0)=0$, $q_n(x,r)\le Cr$, and $q_n\to q$
locally uniformly. Indeed,
\[
 |q_n(x,r)-q(x,r)|
 \le |q(x,r+n^{-1})-q(x,r)|+\frac Cn,
\]
and continuity of $q$ makes the right-hand side tend uniformly to
zero on compact sets.

For each $n$, Proposition~\ref{red:particle} applied to $G_n$
gives a weak solution $u^n$ on $[0,n]$ with initial value $u_0^n$ and
noise coefficient $\sqrt{q_n}$. Since $0\le u_0^n\le u_0$ and
$u_0^n\to u_0$ locally uniformly, Theorem~\ref{cr:closedness} and a
diagonal argument give a global weak solution of~\eqref{eq:spde-q}
with initial value $u_0$.

\emph{Uniqueness.}
Suppose that $q$ satisfies conditions~\textup{(\ref{fd:reference-density})}
and~\textup{(\ref{fd:reference-space})} of Theorem~\ref{fd:smoothref}.
Let $u$ and $\widetilde u$ be two weak solutions on $[0,T]$ with
noise coefficient $\sqrt q$ and the same initial value $u_0$.
For $H$ as in Theorem~\ref{fd:comparison}, taking $q_0=q$ gives
\[
 |\E[H(u)]-\E[H(\widetilde u)]|
 \le\varepsilon_{A,R}\longrightarrow0
 \qquad\text{as }A,R\to\infty.
\]
By uniform approximation, the equality also holds for every choice
of $\phi_1,\ldots,\phi_k\in C_c(\R)_+$. Thus the two associated measure-valued processes
have the same joint Laplace transforms and hence the same law on
$C([0,T],\MF)$. Since $T>0$ was arbitrary, uniqueness in law also holds on
$[0,\infty)$.
\end{proof}

\section{Proof of Theorem~\ref{cr:closedness}}\label{sec:compactness-proof}
The increment estimates give tightness on compact spatial intervals.
A bound on the mass outside these intervals gives tightness in
$C([0,T],L^1(\R))$.

\subsection{Mass moments and spatial tails}\label{cr:sec:estimates}
\begin{lemma}\label{cr:mass-estimates}
Let $M$ be a nonnegative continuous local martingale with $M_0=m\ge0$.
Suppose that $\d\langle M\rangle_t\le CM_t\,\d t$ for some $C<\infty$.
Then $M$ is a square-integrable martingale.
For every $p\ge2$ and $T<\infty$,
\begin{equation}\label{cr:massmoments}
 \E\sup_{t\le T}M_t^p\le C_{p,T,C,m}<\infty.
\end{equation}
Moreover, for $t\ge0$,
\begin{equation}\label{cr:mass3}
 \E M_t^3\le m^3+3Cm^2t+\tfrac32C^2mt^2.
\end{equation}
\end{lemma}

\begin{proof}
For $n>m$, let $\tau_n:=\inf\{t\ge0:M_t\ge n\}$. Applying
It\^o's formula to $x\mapsto |x|^p$ for any real $p\ge2$ gives
\[
 M_{t\wedge\tau_n}^p
 =m^p+p\int_0^{t\wedge\tau_n} M_s^{p-1}\,\d M_s
 +\frac{p(p-1)}2\int_0^{t\wedge\tau_n} M_s^{p-2}\,\d\langle M\rangle_s.
\]
The stochastic integral has mean zero since $M$ is bounded by $n$ up to
$\tau_n$. Taking expectations and using $\d\langle M\rangle_s\le CM_s\,\d s$ gives
\[
\begin{aligned}
 \E M_{t\wedge\tau_n}^p
 &\le m^p+\frac{p(p-1)C}{2}\int_0^t
     \E\bigl[\1_{\{s\le\tau_n\}}M_s^{p-1}\bigr]\,\d s\\
 &\le m^p+\frac{p(p-1)C}{2}\int_0^t
     \E M_{s\wedge\tau_n}^{p-1}\,\d s.
\end{aligned}
\]
Taking $p=2$ and using $\E M_{s\wedge\tau_n}=m$ gives
$\E M_{t\wedge\tau_n}^2\le m^2+Cmt$. Thus $M$ is a martingale by
uniform integrability, and Fatou's lemma gives the same bound for
$\E M_t^2$. For $p=3$, substituting the stopped second-moment bound gives
\[
\begin{aligned}
 \E M_{t\wedge\tau_n}^3
 &\le m^3+3C\int_0^t \E M_{s\wedge\tau_n}^2\,\d s\\
 &\le m^3+3C\int_0^t(m^2+Cms)\,\d s
  =m^3+3Cm^2t+\tfrac32 C^2mt^2.
\end{aligned}
\]
Letting $n\to\infty$ gives \eqref{cr:mass3} by Fatou's lemma.

For any $p\ge2$, using $r^{p-1}\le1+r^p$ for $r\ge0$ in the same estimate gives
\[
 1+\E M_{t\wedge\tau_n}^p
 \le 1+m^p+\frac{p(p-1)C}{2}
        \int_0^t\bigl(1+\E M_{s\wedge\tau_n}^p\bigr)\,\d s.
\]
Gronwall's inequality gives $1+\E M_{T\wedge\tau_n}^p
\le(1+m^p)\exp\bigl(p(p-1)CT/2\bigr)$. By Doob's inequality and Fatou's lemma,
\[
 \E\sup_{t\le T}M_t^p
 \le \left(\frac{p}{p-1}\right)^p\E M_T^p
 \le \left(\frac{p}{p-1}\right)^p\liminf_{n\to\infty}\E M_{T\wedge\tau_n}^p
 \le C_{p,T,C,m},
\]
which proves \eqref{cr:massmoments}.
\end{proof}

\begin{samepage}
\begin{lemma}\label{cr:spatial-tails}
Let $\mu\in\MF$ and let $X$ be a c\`adl\`ag $\MF$-valued process
with $X_0=\mu$. Then the following assertions hold.
\begin{enumerate}[label=\textup{(\roman*)},ref=\roman*,leftmargin=*]
\item\label{cr:weight-exists} There exists a $C^2$ function $w\ge1$
with bounded first two derivatives such that $w(x)\to\infty$ as $|x|\to\infty$
and $\mu(w)<\infty$.
\item Suppose that $X_t(f)-\int_0^t X_s(Af)\,\d s$ is a local martingale for every
$f\in C_b^2(\R)$, where $A=\tfrac12\partial_{xx}$ or $A=A_\eta$ as in
\eqref{plp:Ah} with $0<\eta\le1$. Then for any $T\ge0$, $L>0$ and $w$ as in
\textup{(\ref{cr:weight-exists})},
\begin{equation}\label{cr:weightbound}
 \Pp\left(\sup_{s\le T}X_s(w)>L\right)
       \le\frac{\e^{dT}\mu(w)}{L},\qquad d:=\tfrac12\norm{w''}_\infty.
\end{equation}
\end{enumerate}
\end{lemma}
\end{samepage}

\begin{proof}
\textup{(i)} Choose $1<R_1<R_2<\cdots$ with $R_{k+1}-R_k>1$ and
$\mu(\{|x|>R_k\})\le2^{-k}$. Let $\chi\colon\R\to[0,1]$ be a
smooth nondecreasing function with $\chi(s)=0$ for $s\le0$ and $\chi(s)=1$
for $s\ge1$. Then $w(x):=1+\sum_k\chi(|x|-R_k)$ has
bounded first two derivatives by disjointness of the transition intervals,
and $\mu(w)\le\mu(1)+\sum_k2^{-k}$.

\textup{(ii)} For $w$ as in \textup{(\ref{cr:weight-exists})},
put $w_n:=\theta_n(w)$ with $\theta_n(r):=nr/(n+r)$ for $r\ge0$.
To prove $Aw_n\le d w_n$, where $d=\tfrac12\norm{w''}_\infty$, first note that
\[
 \theta_n'(r)=\frac{n^2}{(n+r)^2}>0,\qquad
 \theta_n''(r)=-\frac{2n^2}{(n+r)^3}<0.
\]
By concavity, $0=\theta_n(0)\le\theta_n(w)-w\theta_n'(w)$. Since $w\ge1$, we obtain
\begin{equation}\label{cr:theta-bounds}
 0<\theta_n'(w)\le w\theta_n'(w)\le\theta_n(w)=w_n\le n.
\end{equation}

For $A=\tfrac12\partial_{xx}$, we have $Aw=\tfrac12 w''\le d$, and the chain rule gives
\[
 Aw_n=\theta_n'(w)Aw+\tfrac12\theta_n''(w)(w')^2
     \le\theta_n'(w)Aw.
\]

For $A=A_\eta$, concavity gives
$\theta_n(b)-\theta_n(a)\le\theta_n'(a)(b-a)$ for $a,b\ge0$.
Take $a=w(x)$ and apply this inequality at $b=w(x+\eta)$ and $b=w(x-\eta)$.
Adding the two bounds and using \eqref{plp:Ah}, we obtain
\[
\begin{aligned}
 A_\eta w_n(x)
 &=\frac{\theta_n(w(x+\eta))+\theta_n(w(x-\eta))-2\theta_n(w(x))}{2\eta^2}\\
 &\le\theta_n'(w(x))\frac{w(x+\eta)+w(x-\eta)-2w(x)}{2\eta^2}
   =\theta_n'(w(x))A_\eta w(x).
\end{aligned}
\]
Taylor's formula gives $w(x\pm\eta)\le w(x)\pm\eta w'(x)+d\eta^2$, so
\[
 A_\eta w(x)
 =\frac{w(x+\eta)+w(x-\eta)-2w(x)}{2\eta^2}
 \le\frac{\eta w'(x)-\eta w'(x)+2d\eta^2}{2\eta^2}=d.
\]

For either operator, using $Aw\le d$ and \eqref{cr:theta-bounds} gives
\[
 Aw_n\le\theta_n'(w)Aw\le d\,\theta_n'(w)\le d\,w_n.
\]
With $f=w_n\in C_b^2(\R)$ in \textup{(ii)}, integration by parts shows that
$\e^{-dt}X_t(w_n)$ has drift rate $\e^{-dt}X_t(Aw_n-d w_n)\le0$, so it is a
nonnegative local supermartingale and hence a supermartingale.
For each $n$, the maximal inequality at level $L\e^{-dT}$ gives
\[
 \Pp\left(\sup_{s\le T}X_s(w_n)>L\right)
       \le\frac{\e^{dT}\mu(w_n)}{L}
       \le\frac{\e^{dT}\mu(w)}{L}.
\]
Since $w_n\uparrow w$, we have
$\{\sup_{s\le T}X_s(w_n)>L\}\uparrow\{\sup_{s\le T}X_s(w)>L\}$.
Letting $n\to\infty$ gives \eqref{cr:weightbound}.
\end{proof}

\subsection{Compactness and identification}

\begin{proof}[Proof of Theorem~\ref{cr:closedness}]
Fix $T>0$.

\smallskip\noindent\emph{Step 1.} To prove tightness of the laws of $u^n$
in $C([0,T],L^1(\R))$ for the norm $\sup_{0\le t\le T}\norm{f_t}_1$,
we first prove tightness on bounded rectangles and then control the mass
in the spatial tails uniformly in time. Fix $R>0$. On $C([0,T]\times[-R,R])$
we use the supremum norm $\sup_{0\le t\le T,\,|x|\le R}|f(t,x)|$.
Let $W^n$ be the white noise driving $u^n$. By the mild representation
\eqref{cr:mild} in Lemma~\ref{lem:weak-mild},
\[
 u_t^n(x)=(S_tu_0^n)(x)+
 \underbrace{\int_0^t\!\int_\R p_{t-s}(x-y)
        \sqrt{q_n(y,u_s^n(y))}\,W^n(\d s,\d y)}_{J_n(t,x)} .
\]
Since $0\le u_0^n\le u_0$, \eqref{plr:pointwise-mean} gives
$\E[u_t^n(x)]\le\norm{u_0}_\infty$ uniformly in $n$.
For $z=(t,x)$ and $z'=(s,y)$, write $\norm{z-z'}_2$ for their Euclidean distance.
If $\norm{z-z'}_2\le1$, the increment bound \eqref{cr:pointwise-time} of
Lemma~\ref{plr:convolution-moments} with $p=16$ gives
\[
 \sup_n\E|J_n(z)-J_n(z')|^{16}
 \le K\bigl(|x-y|^8+|t-s|^4\bigr)
 \le K\bigl((t-s)^2+(x-y)^2\bigr)^2
 =K\norm{z-z'}_2^4.
\]
The estimate extends to $\norm{z-z'}_2>1$ after increasing $K$, since
$J_n(0,\cdot)=0$ and \eqref{cr:pointwise-time} bounds $\E|J_n(t,x)|^{16}$ uniformly.
The Kolmogorov--Chentsov criterion
\cite[Corollary~16.9, p.~313]{Kallenberg2002} gives tightness of the laws of
$J_n|_{[0,T]\times[-R,R]}$ in the uniform topology.

For the initial term, fix $A>R$ and split the heat kernel integral
at $|h|=(A-R)/\sqrt{T}$. Since $0\le u_0^n\le u_0$, for $0\le t\le T$ and
$|x|\le R$ we obtain
\[
\begin{aligned}
 |(S_tu_0^n)(x)-(S_tu_0)(x)|
 &=\int_\R p_1(h)\,\bigl|u_0^n(x-\sqrt{t}\,h)-u_0(x-\sqrt{t}\,h)\bigr|\,\d h\\
 &\le \sup_{|y|\le A}|u_0^n(y)-u_0(y)|
       +\norm{u_0}_\infty\int_{|h|>(A-R)/\sqrt{T}}p_1(h)\,\d h.
\end{aligned}
\]
Using the locally uniform convergence $u_0^n\to u_0$ in
assumption~\hyperref[cr:closedness]{\textup{(i)}} and then letting $A\to\infty$,
we obtain $S_tu_0^n\to S_tu_0$ uniformly on $[0,T]\times[-R,R]$.
Adding these uniformly convergent terms to $J_n$ in \eqref{cr:mild} proves
the asserted tightness in $C([0,T]\times[-R,R])$.

Fix $\varepsilon>0$. For each integer $R\ge1$, choose
$\mathcal K_R\subset C([0,T]\times[-R,R])$ compact in the supremum norm such that
$\sup_n\Pp(u^n|_{[0,T]\times[-R,R]}\notin\mathcal K_R)\le 2^{-R-1}\varepsilon$.
Set
\[
 \mathcal K:=\bigl\{f\in C([0,T]\times\R):
   f|_{[0,T]\times[-R,R]}\in\mathcal K_R
   \text{ for every integer }R\ge1\bigr\}.
\]
By a diagonal argument, $\mathcal K$ is compact for the topology of uniform
convergence on each $[0,T]\times[-R,R]$. The union bound gives
\begin{equation}\label{cr:compact-K}
 \sup_n\Pp(u^n\notin\mathcal K)
 \le \sum_{R=1}^{\infty}2^{-R-1}\varepsilon
 = \frac{\varepsilon}{2}.
\end{equation}

\begingroup
To upgrade this to tightness in $C([0,T],L^1(\R))$, we control the spatial
tails using Lemma~\ref{cr:spatial-tails}. Take $w$ from
Lemma~\ref{cr:spatial-tails}\textup{(\ref{cr:weight-exists})} with
$\mu(\d x)=u_0(x)\,\d x$, so that $w(x)\to\infty$ as $|x|\to\infty$ and
$\ip{u_0^n}{w}\le\ip{u_0}{w}<\infty$. By \eqref{cr:weightbound}, we may
choose $L>0$ such that
\begin{equation}\label{cr:compact-tail}
 \sup_n\Pp\!\left(\sup_{t\le T}\ip{u_t^n}{w}>L\right)\le\frac{\varepsilon}{2}.
\end{equation}
Set
\[
 \widetilde{\mathcal K}
 :=\Bigl\{f\in\mathcal K:f\ge0\text{ and }\sup_{t\le T}\ip{f_t}{w}\le L\Bigr\}.
\]
By Fatou's lemma, $\widetilde{\mathcal K}$ is closed in $\mathcal K$ for
local uniform convergence and is therefore compact in that topology. Every
$f\in\widetilde{\mathcal K}$ satisfies the uniform tail bound
\[
 \sup_{t\le T}\int_{|x|>R}f_t(x)\,\d x
 \le\frac{L}{\inf_{|x|>R}w(x)}\longrightarrow0
 \qquad\text{as }R\to\infty,
\]
since $w(x)\to\infty$ as $|x|\to\infty$. Together with uniform continuity
on each $[0,T]\times[-R,R]$, this shows that
$\widetilde{\mathcal K}\subset C([0,T],L^1(\R))$. Moreover, for any
$f,g\in\widetilde{\mathcal K}$ and $R>0$,
\[
 \sup_{t\le T}\norm{f_t-g_t}_1
 \le 2R\sup_{\substack{t\le T\\|x|\le R}}|f_t(x)-g_t(x)|
     +\frac{2L}{\inf_{|x|>R}w(x)}.
\]
Hence, on $\widetilde{\mathcal K}$, local uniform convergence implies
uniform $L^1(\R)$ convergence on $[0,T]$ (first take the local uniform
limit, then let $R\to\infty$), so $\widetilde{\mathcal K}$ is compact in
$C([0,T],L^1(\R))$. Since $u^n\ge0$, \eqref{cr:compact-K} and
\eqref{cr:compact-tail} give
\[
 \sup_n\Pp(u^n\notin\widetilde{\mathcal K})
 \le\sup_n\Pp(u^n\notin\mathcal K)
    +\sup_n\Pp\!\left(\sup_{t\le T}\ip{u_t^n}{w}>L\right)
 \le\frac{\varepsilon}{2}+\frac{\varepsilon}{2}=\varepsilon,
\]
which proves tightness of $(u^n)$ in $C([0,T],L^1(\R))$.
\endgroup

\begingroup
\smallskip\noindent\emph{Step 2.} To identify the limit, fix a subsequence
with $u^{n_k}\Rightarrow u$ in $C([0,T],L^1(\R))$. By Step~1 the pairs
$(u^{n_k},u^{n_k})$ are tight in $C([0,T],L^1(\R))\times C([0,T]\times\R)$,
with uniform convergence on each $[0,T]\times[-R,R]$ in the second factor.
Choose a further subsequence $(u^{n_{k_j}})_{j\ge1}$ with a joint limit
in law. By Skorokhod's representation theorem we may realize this
convergence almost surely.
The first limit has the law of $u$. The two limits agree in
$C([0,T],L^1([-R,R]))$ for every $R>0$, since convergence in either
factor implies convergence in this space. Writing $u$ for the continuous
representative on the new probability space, we have almost surely
\[
 \sup_{0\le t\le T}\norm{u_t^{n_{k_j}}-u_t}_1
 +\sup_{\substack{0\le t\le T\\ |x|\le R}}|u_t^{n_{k_j}}(x)-u_t(x)|
 \xrightarrow[j\to\infty]{}0\qquad\text{for every }R>0.
\]
In particular, $u\ge0$ and $u(0,\cdot)=u_0$.

We next show that $u$ solves the martingale problem for \eqref{eq:spde-q}
with noise coefficient $\sqrt q$ on $[0,T]$. For $\phi\in C_b^2(\R)$,
define $M^{n_{k_j}}(\phi)$ by \eqref{eq:mp} with
$\mu_t(\d x)=u_t^{n_{k_j}}(x)\,\d x$, and define $M(\phi)$ analogously
from $u$. The $C([0,T],L^1(\R))$ convergence immediately gives
$M^{n_{k_j}}(\phi)\to M(\phi)$ uniformly on $[0,T]$ almost surely. To
pass to the limit in the quadratic variations, note that local uniform
convergence and assumption~\hyperref[cr:closedness]{\textup{(ii)}} give
$q_{n_{k_j}}(x,u_t^{n_{k_j}}(x))\to q(x,u_t(x))$ for every $(t,x)$. By
the linear growth bound,
\[
 \bigl|q_{n_{k_j}}(x,u_t^{n_{k_j}}(x))-q(x,u_t(x))\bigr|
 \le C\bigl(u_t^{n_{k_j}}(x)+u_t(x)\bigr),
\]
and the right-hand side converges to $2Cu$ in $L^1([0,T]\times\R)$.
Applying Fatou's lemma to the right-hand side minus the left-hand side
gives
\[
 \int_0^T\norm{q_{n_{k_j}}(\cdot,u_s^{n_{k_j}})-q(\cdot,u_s)}_1\,\d s
 \xrightarrow[j\to\infty]{}0\qquad\text{almost surely}.
\]
Consequently, for every $\phi,\psi\in C_b^2(\R)$,
\[
 \begin{aligned}
  \langle M^{n_{k_j}}(\phi),M^{n_{k_j}}(\psi)\rangle_t
  &=\int_0^t\!\int_\R\phi(x)\psi(x)q_{n_{k_j}}(x,u_s^{n_{k_j}}(x))\,\d x\,\d s\\
  &\xrightarrow[j\to\infty]{}
   \int_0^t\!\int_\R\phi(x)\psi(x)q(x,u_s(x))\,\d x\,\d s
 \end{aligned}
\]
uniformly for $t\in[0,T]$, almost surely.

To pass the martingale property to the limit via
Lemma~\ref{plr:martingale-limits}, we verify uniform integrability.
Testing the weak equation for $u^{n_{k_j}}$ with $1$ shows that
$\norm{u_t^{n_{k_j}}}_1$ is a nonnegative continuous local martingale with
quadratic variation density
$\int_\R q_{n_{k_j}}(x,u_t^{n_{k_j}}(x))\,\d x\le C\norm{u_t^{n_{k_j}}}_1$.
Since $\norm{u_0^{n_{k_j}}}_1\le\norm{u_0}_1$,
Lemma~\ref{cr:mass-estimates} yields the uniform bound
\[
 \sup_{j\ge1}\E\!\left[\sup_{s\le T}\norm{u_s^{n_{k_j}}}_1^4\right]<\infty.
\]
By \eqref{eq:mp} and $q_{n_{k_j}}(x,r)\le Cr$, both $M_t^{n_{k_j}}(\phi)$
and
$M_t^{n_{k_j}}(\phi)M_t^{n_{k_j}}(\psi)
-\langle M^{n_{k_j}}(\phi),M^{n_{k_j}}(\psi)\rangle_t$
have uniformly bounded second moments for each $t\le T$, and hence are
uniformly integrable. Since spatial averages of $u_t\in L^1(\R)$ recover
$u_t(x)$ at every $x$, the continuous field $u$ is predictable in its
natural filtration, so the limiting processes
\[
 M_t(\phi)\qquad\text{and}\qquad
 M_t(\phi)M_t(\psi)
 -\int_0^t\!\int_\R\phi(x)\psi(x)q(x,u_s(x))\,\d x\,\d s
\]
are adapted to this filtration. Applying Lemma~\ref{plr:martingale-limits}
with $u^{n_{k_j}}$ as the first coordinate shows that both are martingales
in the usual augmentation of this filtration. Finally, Fatou's lemma gives
$\E[\sup_{s\le T}\norm{u_s}_1^4]<\infty$, so $M(\phi)$ is
square-integrable and
$\E\int_0^T\int_\R q(x,u_s(x))\,\d x\,\d s
\le C\E\int_0^T\norm{u_s}_1\,\d s<\infty$.
Lemma~\ref{cr:white-noise}, with covariance density $q(x,u_s(x))$, now
shows that $u$ is a weak solution of \eqref{eq:spde-q} with noise
coefficient $\sqrt q$ on $[0,T]$. Since passing to $(u^{n_{k_j}})$
preserves the $C([0,T],L^1(\R))$ law of $u$, every subsequential limit of
$(u^n)$ is identified.
\endgroup
\end{proof}

\begingroup
\section{Proof of Theorem~\ref{thm:global-wellposed}}\label{sec:global-wellposed-proof}

The proof of Theorem~\ref{thm:global-wellposed} is based on
the uniqueness criterion in Theorem~\ref{thm:criterion}.
We first construct the lower and upper extremal solution
families and verify \condCone{} and \condCtwo{} in
Proposition~\ref{red:extremal}.
We then establish the short-time estimate \condCthree{}
in Proposition~\ref{red:shorttime}.
Theorem~\ref{thm:criterion} then yields uniqueness in law,
completing the proof of Theorem~\ref{thm:global-wellposed}.
Throughout this section, assume \condHone{} and
\eqref{eq:global-bounds}, and write $q(x,r):=rG(x,r)$.
The first step is carried out in the following proposition.

\begin{proposition}\label{red:extremal}
For every initial value $u_0\in C_b(\R)_+\cap L^1(\R)$,
equation \eqref{eq:spde} admits two weak solutions $u^-$ and $u^+$,
with $u_0^-=u_0^+=u_0$, such that the two families satisfy
conditions \condCone{} and \condCtwo{}.
\end{proposition}

\subsection{Construction and properties of extremal solutions}

\begingroup
\begin{definition}\label{cr:def-coupling}
For $j=1,2$, let $u^j$ be a weak solution of \eqref{eq:spde-q} on $\R$
with $q=q_j$ and initial density $u_0^j=v_j$. A \emph{coupling} of $u^1$
and $u^2$ is a pair of processes $(U^1,U^2)$ on a common probability
space such that
\[
 \mathcal L(U^j)=\mathcal L(u^j)
 \quad\text{on } C([0,\infty),L^1(\R)),\qquad j=1,2.
\]
Here the path space carries the topology of uniform convergence in
$L^1(\R)$ on each finite time interval.
\end{definition}
We construct such a coupling by starting a third particle system from the smaller
of the two initial densities and killing its particles when they leave the
region where the coefficients agree. The particles remaining in this system
give a lower bound for the mass common to the two solutions.

Let $I$ be a bounded open interval or $\R$. For standard Brownian motion $B$
started at $x\in I$, put $\tau_I:=\inf\{s\ge0:B_s\notin I\}$.
For bounded Borel $f$ on $I$, extended by zero outside $I$, define
\[
 (S_I(t)f)(x):=\mathbb E_x\!\left[f(B_t)\mathbf 1_{\{t<\tau_I\}}\right],
 \qquad t\ge0.
\]
Since $|S_I(t)f|\le S_t|f|$ on $I$, $S_I(t)$ extends to a contraction
on $L^1(I)$.

\begin{lemma}\label{cr:reference-coupling}
Let $u^1,u^2$ be as in Definition~\ref{cr:def-coupling}, with
$v_1,v_2\in C_b(\R)_+\cap L^1(\R)$. Suppose that $q_1,q_2$ agree on
$I\times[0,\infty)$ and satisfy conditions~\textup{(\ref{fd:reference-density})}
and~\textup{(\ref{fd:reference-space})} of Theorem~\ref{fd:smoothref}.
Then there is a coupling $(U^1,U^2)$ such that for every $t\ge0$
and every bounded Borel $f:I\to[0,\infty)$,
\[
 \E\int_I f(x)\bigl(U_t^1(x)\wedge U_t^2(x)\bigr)\,\d x
 \ge \int_I f(x)\bigl[S_I(t)(v_1\wedge v_2)\bigr](x)\,\d x .
\]
\end{lemma}

\begingroup
\begin{proof}
Write $v_0:=v_1\wedge v_2$.

\smallskip\noindent\emph{Step 1.}
We first construct coupled particle systems with order preservation for
$v_1,v_2\in\Cc$. More precisely, putting $h=h_N$, we define a nonexplosive
continuous-time Markov chain $(Z^{1,N},Z^{2,N},K^N)$ whose marginals
$Z^{1,N},Z^{2,N}$ are the particle systems of Section~\ref{sec:particles}
for $q_1,q_2$, and whose third component $K^N$ satisfies
$K_i^N(t)\le Z_i^{1,N}(t)\wedge Z_i^{2,N}(t)$ for all $x_i\in I$ and $t\ge0$.

For $j=1,2$, put $G_j(x,r):=q_j(x,r)/r$ for $r>0$ and
$G_j(x,0):=\partial_rq_j(x,0)$. Since $q_j(x,0)=0$ and $\partial_rq_j$ is
jointly continuous, $G_j(x,r)=\int_0^1\partial_rq_j(x,\theta r)\,\d\theta$
is continuous on $\R\times[0,\infty)$ with $0\le G_j\le C$, so $G_j$
satisfies \condHone{}. Write $G_0$ for the common value of $G_1$ and $G_2$
on $I\times[0,\infty)$.

Let $\mathcal Z:=\{z=(z_i)_{i\in\mathbb Z}\in\mathbb N_0^{\mathbb Z}:
\sum_{i\in\mathbb Z}z_i<\infty\}$, let $e_i\in\mathcal Z$ denote the vector
with $1$ at site $i$ and $0$ elsewhere, and set
$I_h:=\{i\in\mathbb Z:x_i=ih\in I\}$ and
$\mathcal Z_I:=\{\kappa\in\mathcal Z:\kappa_i=0\text{ for all }i\notin I_h\}$.
For $\boldsymbol\zeta=(z^1,z^2,\kappa)\in\mathcal Z\times\mathcal Z\times\mathcal Z_I$
and $i\in\mathbb Z$, set
\[
 \begin{aligned}
  b_i^j&:=\frac{N}{2}z_i^j G_j\!\left(x_i,\frac{z_i^j}{Nh}\right),&
  m_i^j&:=\frac{z_i^j}{2h^2}\qquad(j=1,2),\\
  b_i^0&:=\frac{N}{2}\kappa_i G_0\!\left(x_i,\frac{\kappa_i}{Nh}\right),&
  m_i^0&:=\frac{\kappa_i}{2h^2}\qquad(i\in I_h).
 \end{aligned}
\]
Set $b_i^0=m_i^0=0$ for $i\notin I_h$.
For $(r^1,r^2,r^0)\in[0,\infty)^3$ and nonempty $S\subseteq\{1,2,0\}$, define
\[
 \rho(S;r^1,r^2,r^0)
 :=\int_0^\infty\mathbf 1_{\{\{l\in\{1,2,0\}:\,r^l\ge u\}=S\}}\,\d u.
\]
Then $\rho(S;r^1,r^2,r^0)=0$ whenever $r^l=0$ for some $l\in S$, and
$\sum_{S\ni l}\rho(S;r^1,r^2,r^0)=\int_0^\infty\mathbf 1_{\{u\le r^l\}}\,\d u=r^l$
for each $l\in\{1,2,0\}$.
For a site $i\in\mathbb Z$, jump direction $\epsilon\in\{-1,1\}$, and
nonempty $S\subseteq\{1,2,0\}$, define the branching and migration jump
vectors $e_i^S,\Delta_{i,\epsilon}^S\in(\mathbb Z^{\mathbb Z})^3$
componentwise for $l\in\{1,2,0\}$ by $(e_i^S)_l:=e_i\mathbf 1_{S}(l)$ and
\[
 (\Delta_{i,\epsilon}^S)_l:=
 \begin{cases}
  -e_i+e_{i+\epsilon}, & l\in S\cap\{1,2\},\\
  -e_i+e_{i+\epsilon}\mathbf 1_{I_h}(i+\epsilon), & l=0\in S,\\
  0, & l\notin S.
 \end{cases}
\]
Define $(Z^{1,N},Z^{2,N},K^N)$ as the continuous-time Markov chain on
$\mathcal Z\times\mathcal Z\times\mathcal Z_I$ whose transitions from any
state $\boldsymbol\zeta=(z^1,z^2,\kappa)$ are given below for each $i\in\mathbb Z$
and nonempty $S\subseteq\{1,2,0\}$, with $\epsilon=\pm1$ in the migration rule.
\[
 \begin{aligned}
  &\text{Birth:}     &\qquad \boldsymbol\zeta &\longrightarrow \boldsymbol\zeta+e_i^S
                     &&\text{at rate }\rho(S;b_i^1,b_i^2,b_i^0),\\
  &\text{Death:}     &\qquad \boldsymbol\zeta &\longrightarrow \boldsymbol\zeta-e_i^S
                     &&\text{at rate }\rho(S;b_i^1,b_i^2,b_i^0),\\
  &\text{Migration:} &\qquad \boldsymbol\zeta &\longrightarrow \boldsymbol\zeta+\Delta_{i,\epsilon}^S
                     &&\text{at rate }\rho(S;m_i^1,m_i^2,m_i^0).
 \end{aligned}
\]
Every positive-rate jump stays in $\mathcal Z\times\mathcal Z\times\mathcal Z_I$,
the total jump rate out of $\boldsymbol\zeta$ is at most
$(h^{-2}+NC)\sum_i(z_i^1+z_i^2+\kappa_i)$, and each jump adds at most $3$
particles; hence $(Z^{1,N},Z^{2,N},K^N)$ is well defined and nonexplosive as
in Lemma~\ref{plp:construction}\textup{(i)}.

We next verify that $(Z^{1,N},Z^{2,N},K^N)$ is a coupling of the desired
particle systems. For each $l\in\{1,2,0\}$, the identity
$\sum_{S\ni l}\rho(S;r^1,r^2,r^0)=r^l$ shows that the marginal transition
rates of the $l$-th coordinate depend only on its own state: $Z^{1,N}$ and
$Z^{2,N}$ have generator \eqref{plp:configuration-generator} with $G_1$ and
$G_2$, respectively, while $K^N$ evolves on $I_h$ with branching rates
determined by $G_0$ and particles killed on leaving $I$.

Take the initial configuration from
\eqref{pl:initial}:
\[
 Z_i^{j,N}(0)=\left\lfloor N\int_{C_i^h}v_j(x)\,\d x\right\rfloor\quad
 (i\in\mathbb Z),\qquad
 K_i^N(0)=\left\lfloor N\int_{C_i^h}v_0(x)\,\d x\right\rfloor\mathbf 1_{I_h}(i).
\]
We now verify order preservation, namely that
$K_k^N(t)\le Z_k^{1,N}(t)\wedge Z_k^{2,N}(t)$ for all $k\in I_h$ and
$t\ge0$. Since $v_0\le v_j$, this holds at $t=0$, and it suffices to check
that from any state $\boldsymbol\zeta=(z^1,z^2,\kappa)$ satisfying
$\kappa_k\le z_k^1\wedge z_k^2$ for all $k\in I_h$, every transition
violating this order has rate $0$.

Observe first that if $r^a\le r^b$ for some $a,b\in\{1,2,0\}$, then
$r^a\ge u$ implies $r^b\ge u$ for every $u>0$; hence, for every $S$ with
$a\in S$ and $b\notin S$,
\begin{equation}\label{cr:zero-rate}
 \rho(S;r^1,r^2,r^0)
 =\int_0^\infty\mathbf 1_{\{\{l\in\{1,2,0\}:\,r^l\ge u\}=S\}}\,\d u
 =0.
\end{equation}
Fix such a state $\boldsymbol\zeta=(z^1,z^2,\kappa)$, $j\in\{1,2\}$ and
$k\in I_h$. Every transition increases $\kappa_k-z_k^j$ by at most $1$, so
$\kappa_k\le z_k^j$ can be violated only when $\kappa_k=z_k^j$. In that
case,
\[
 b_k^0=b_k^j,\qquad m_k^0=m_k^j,\qquad m_{k-\epsilon}^0\le m_{k-\epsilon}^j
 \quad(\epsilon=\pm1),
\]
and by \eqref{cr:zero-rate} both moves violating $\kappa_k\le z_k^j$ have
total rate $0$:
\[
 \begin{aligned}
  (\kappa_k,z_k^j)&\to(\kappa_k+1,z_k^j): &&\sum_{0\in S,\,j\notin S}\Bigl[
   \rho(S;b_k^1,b_k^2,b_k^0)
   +\sum_{\epsilon=\pm1}\rho(S;m_{k-\epsilon}^1,m_{k-\epsilon}^2,m_{k-\epsilon}^0)
  \Bigr]=0,\\
  (\kappa_k,z_k^j)&\to(\kappa_k,z_k^j-1): &&\sum_{j\in S,\,0\notin S}\Bigl[
   \rho(S;b_k^1,b_k^2,b_k^0)
   +2\rho(S;m_k^1,m_k^2,m_k^0)
  \Bigr]=0.
 \end{aligned}
\]
Hence $K_k^N(t)\le Z_k^{1,N}(t)\wedge Z_k^{2,N}(t)$ for all $k\in I_h$ and
$t\ge0$.

Writing $X_t^{j,N}:=N^{-1}\sum_i Z_i^{j,N}(t)\delta_{x_i}$ {and $Y_t^N:=N^{-1}\sum_{i\in I_h}K_i^N(t)\delta_{x_i}$}, we obtain, almost surely,
\begin{equation}\label{cr:particle-common-order}
 Y_t^N(A)\le X_t^{j,N}(A),\qquad t\ge0,\quad j=1,2,\quad A\subseteq\R\ \text{Borel}.
\end{equation}
Since $\partial I$ has Lebesgue measure zero, restriction to $I$ in
Lemma~\ref{plp:construction}\textup{(ii)} gives $Y_0^N\Rightarrow v_0(x)\,\d x$
on $I$. By Lemma~\ref{plk:killed-first-moment}, for $t>0$ and $f\in C_c(I)$,
\begin{equation}\label{cr:killed-mean-limit}
 \E Y_t^N(f)\longrightarrow \int_I f(x)\bigl(S_I(t)v_0\bigr)(x)\,\d x
 \qquad\text{as }N\to\infty .
\end{equation}

\smallskip\noindent\emph{Step 2.} We pass to the limit in \eqref{cr:particle-common-order}.
By Proposition~\ref{red:particle} and uniqueness in law
(Theorem~\ref{fd:smoothref}), along a {diagonal} subsequence we have, for every $T>0$,
\[
 (X^{1,N},X^{2,N})\Rightarrow(X^1,X^2)
 \quad\text{in }D([0,T],\MF)^2 ,
\]
where $X^j$ has the law of $(u_s^j(x)\,\d x)_{s\ge0}$ for $j=1,2$.
The densities $U^j$ determined by $X^j$ have continuous paths in $L^1(\R)$
(Lemma~\ref{plr:regularization}) and thus form a \hyperref[cr:def-coupling]{coupling}
of the given solutions $u^1,u^2$.

Fix $t>0$. Since $X^1$ and $X^2$ have continuous paths by
Proposition~\ref{plp:C-tightness}, evaluating the joint convergence at $t$ gives
$(X_t^{1,N},X_t^{2,N})\Rightarrow(X_t^1,X_t^2)$ (see also \eqref{plp:uniform-test}).
By \eqref{cr:particle-common-order}, $Y_t^N\le X_t^{1,N}$, so tightness of
the laws of $X_t^{1,N}$ implies tightness of the laws of $Y_t^N$.
Along a further subsequence,
\[
 (X_t^{1,N},X_t^{2,N},Y_t^N)\Rightarrow(X_t^1,X_t^2,Y_t)
 \quad\text{in }\MF^3 .
\]
Since $\mu\mapsto\mu(g)$ is continuous for $g\in C_c(\R)_+$,
\eqref{cr:particle-common-order} gives, almost surely,
\[
 Y_t\le X_t^j\quad(j=1,2)
 \quad\Longrightarrow\quad
 Y_t(\d x)\le\bigl(U_t^1(x)\wedge U_t^2(x)\bigr)\,\d x .
\]
For $g\in C_c(I)_+$, \eqref{plp:mass-sup} gives
$\sup_N\E[Y_t^N(g)^2]\le\|g\|_\infty^2\sup_N\E[X_t^{1,N}(1)^2]<\infty$.
Uniform integrability and \eqref{cr:killed-mean-limit} give
\[
 \E Y_t(g)=\lim_{N\to\infty}\E Y_t^N(g)=\int_I g(x)\bigl(S_I(t)v_0\bigr)(x)\,\d x .
\]
The mean measure of $Y_t$ is finite since $\E Y_t(1)\le\E X_t^1(1)<\infty$.
As $C_c(I)_+$ determines finite Borel measures on $I$, we obtain
$\E[Y_t(A)]=\int_A \bigl(S_I(t)v_0\bigr)(x)\,\d x$ for every Borel set $A\subseteq I$.

For bounded Borel $f:I\to[0,\infty)$, integrate the measure inequality
above against $f$. The formula for the mean measure, first for
nonnegative simple functions and then by monotone convergence, gives
\[
 \E\int_I f(x)\bigl(U_t^1(x)\wedge U_t^2(x)\bigr)\,\d x
 \ge \E\int_I f(x)\,Y_t(\d x)
 =\int_I f(x)\bigl(S_I(t)v_0\bigr)(x)\,\d x .
\]

\smallskip\noindent\emph{Step 3.} We now construct a coupling
for general initial densities $v_1,v_2\in C_b(\R)_+\cap L^1(\R)$. Choose
$\chi_m\in C_c(\R)$ with $0\le\chi_m\le1$ and $\chi_m=1$ on $[-m,m]$.
For each $m$, Step~2 gives a coupling $(U^{1,m},U^{2,m})$ for the
compactly supported initial densities $\chi_m v_1$ and $\chi_m v_2$.
Since $0\le\chi_m v_j\le v_j$ and $\chi_m v_j\to v_j$ locally uniformly,
Theorem~\ref{cr:closedness} with $q_j$ fixed and uniqueness in law from
Theorem~\ref{fd:smoothref} give $U^{j,m}\Rightarrow u^j$ in
$C([0,T],L^1(\R))$ for every $T>0$ and $j=1,2$.
The joint laws are therefore tight on each finite time interval.
Taking a diagonal subsequence over $T=1,2,\ldots$, we obtain
\[
 (U^{1,m},U^{2,m})\Rightarrow(U^1,U^2)
 \quad\text{in } C([0,\infty),L^1(\R))^2 .
\]
The marginal convergence gives $\mathcal L(U^j)=\mathcal L(u^j)$ for $j=1,2$,
so $(U^1,U^2)$ is a coupling of the solutions started from $v_1$ and $v_2$.

It remains to prove the lower bound for this coupling.
Fix $t>0$ and a bounded Borel function $f:I\to[0,\infty)$, and put
\[
 Z_m:=\int_I f(x)\bigl(U_t^{1,m}(x)\wedge U_t^{2,m}(x)\bigr)\,\d x,\qquad
 Z:=\int_I f(x)\bigl(U_t^1(x)\wedge U_t^2(x)\bigr)\,\d x .
\]
For bounded $f$, the map $(a,b)\mapsto\int_I f(x)\bigl(a_t(x)\wedge b_t(x)\bigr)\,\d x$ is
continuous on {$C([0,\infty),L^1(\R))^2$}, so the joint convergence gives
$Z_m\Rightarrow Z$ along the chosen subsequence.

{Applying \eqref{cr:mass3} of
Lemma~\ref{cr:mass-estimates} to $M_s=\|U_s^{1,m}\|_1$ with
$M_0=\|\chi_m v_1\|_1\le\|v_1\|_1$ gives $\sup_m\E\|U_t^{1,m}\|_1^3<\infty$.}
Since $0\le Z_m\le\|f\|_\infty\|U_t^{1,m}\|_1$, we have $\sup_m\E[Z_m^3]<\infty$.
For fixed $K>0$, bounded continuity of $z\mapsto z\wedge K$ on $[0,\infty)$
gives $\E[Z_m\wedge K]\to\E[Z\wedge K]$ as $m\to\infty$. Moreover,
\[
 \sup_m\E[Z_m-(Z_m\wedge K)]\le K^{-2}\sup_m\E[Z_m^3]
 \longrightarrow 0\qquad\text{as }K\to\infty .
\]
Letting $m\to\infty$ first and then $K\to\infty$ gives $\E Z_m\to\E Z$,
since $Z\wedge K\uparrow Z$.

By the $L^1(I)$ contraction of $S_I(t)$,
\[
 \left|\int_I f(x)\bigl[S_I(t)(\chi_m v_0-v_0)\bigr](x)\,\d x\right|
 \le \|f\|_\infty\|\chi_m v_0-v_0\|_{L^1(I)}
 \le \|f\|_\infty\int_{|x|>m} v_0(x)\,\d x \longrightarrow 0 .
\]
Since $(\chi_m v_1)\wedge(\chi_m v_2)=\chi_m v_0$, taking the limit
in the lower bound from Step~2 gives
\[
 \E Z=\lim_{m\to\infty}\E Z_m
 \ge\lim_{m\to\infty}\int_I f(x)\bigl[S_I(t)(\chi_m v_0)\bigr](x)\,\d x
 =\int_I f(x)\bigl(S_I(t)v_0\bigr)(x)\,\d x .
\]
\end{proof}
\endgroup

\begin{lemma}\label{cr:coupling-initial}
Let $q$ satisfy conditions~\textup{(\ref{fd:reference-density})}
and~\textup{(\ref{fd:reference-space})} of Theorem~\ref{fd:smoothref}.
For any $v,w\in C_b(\R)_+\cap L^1(\R)$, there is a coupling $(U^v,U^w)$
of weak solutions to \eqref{eq:spde-q} with initial densities $v$ and $w$,
respectively, such that for every $t\ge0$,
\begin{equation}\label{cr:refcontraction}
 \E\|U_t^v-U_t^w\|_1\le\|v-w\|_1.
\end{equation}
\end{lemma}
\begin{proof}
Take $I=\R$, $q_1=q_2=q$ and $f=1$ in Lemma~\ref{cr:reference-coupling}.
By \eqref{plr:pointwise-mean} and preservation of mass by $S_t$,
\[
 \E\|U_t^v-U_t^w\|_1
 \le \int_\R \Bigl[v(x)+w(x)-2\bigl(v(x)\wedge w(x)\bigr)\Bigr]\,\d x=\|v-w\|_1 .
\]
\end{proof}
\endgroup

\begin{proposition}\label{cr:canonical}
For every $u_0\in C_b(\R)_+\cap L^1(\R)$, there exist weak solutions
$u^-,u^+$ of \eqref{eq:spde-q} on $[0,\infty)$ with initial density $u_0$
and the following properties.
\begin{enumerate}
\item[(i)] For every weak solution $u$ of \eqref{eq:spde-q} on $[0,\infty)$
with initial density $u_0$ and every
joint Laplace functional $H_{\boldsymbol t,\boldsymbol\phi}$ in \eqref{red:laplace},
\begin{equation}\label{cr:attainment}
 \E[H_{\boldsymbol t,\boldsymbol\phi}(u^-)]
 \le \E[H_{\boldsymbol t,\boldsymbol\phi}(u)]
 \le \E[H_{\boldsymbol t,\boldsymbol\phi}(u^+)].
\end{equation}
\item[(ii)] There are smooth coefficients $q_n^\pm$, independent of $u_0$,
such that $q_n^-\le q\le q_n^+$ and $q_n^\pm\to q$ locally uniformly.
Let $u^{n,\pm}$ solve \eqref{eq:spde-q} with coefficient $q_n^\pm$ and
initial density $u_0$. These solutions are unique in law, and for each sign
and every $T>0$,
\begin{equation}\label{cr:canonical-approx}
 u^{n,\pm}\Rightarrow u^\pm
 \quad\text{in } C([0,T],L^1(\R)) \quad\text{as } n\to\infty .
\end{equation}
\item[(iii)] For each sign and all $v,w\in C_b(\R)_+\cap L^1(\R)$,
there is a coupling $(U^{v,\pm},U^{w,\pm})$ of the solutions $u^\pm$
started from $v$ and $w$, respectively, such that
\begin{equation}\label{a6.1}
 \mathbb E\|U_t^{v,\pm}-U_t^{w,\pm}\|_1
 \le\|v-w\|_1,\qquad t\ge0.
\end{equation}
Write $P_t^\pm f(v):=\E[f(u_t^\pm)]$ for $u_0^\pm=v$.
Then, for every function $f$ that is Lipschitz in the $L^1(\R)$ distance,
\begin{equation}\label{cr:canonicalcontraction}
 |P_t^\pm f(v)-P_t^\pm f(w)|
 \le\Lip_{L^1(\R)}(f)\|v-w\|_1,\qquad t\ge0.
\end{equation}

\item[(iv)] As $u_0$ varies, $u^-$ and $u^+$ form two time-homogeneous Markov
families on $C_b(\R)_+\cap L^1(\R)$. Their transition semigroups on bounded
Borel functions are $(P_t^-)_{t\ge0}$ and $(P_t^+)_{t\ge0}$, respectively.
\end{enumerate}
\end{proposition}
\begin{proof}
\emph{Step 1.} We prove \textup{(i)} and \textup{(ii)}.
By Lemma~\ref{red:smooth-envelopes}, there are smooth $q_n^\pm$
satisfying conditions~\textup{(\ref{fd:reference-density})}
and~\textup{(\ref{fd:reference-space})} of Theorem~\ref{fd:smoothref} such that
\begin{equation}\label{cr:reference-order}
\tfrac12 c_0r\le q_n^-(x,r)\le q(x,r)\le q_n^+(x,r)\le2\overline Gr,
 \qquad q_n^\pm\to q~\text{locally uniformly as }n\to\infty.
\end{equation}
Fix any weak solution $u$ of \eqref{eq:spde-q} with initial density $u_0$.
If $t_1=0$, the first factor in \eqref{red:laplace} is the same constant
$\exp(-\langle u_0,\phi_1\rangle)$ for all solutions, so we may assume $t_1>0$.
For $\phi_j\in C_c^\infty(\R)_+$ and fixed $n$, apply
Theorem~\ref{fd:comparison} to $u$ with each of the reference solutions
$u^{n,-}$ and $u^{n,+}$. Letting $A,R\to\infty$ gives
\begin{equation}\label{cr:reference-sandwich-explicit}
 \E[H_{\boldsymbol t,\boldsymbol\phi}(u^{n,-})]
 \le \E[H_{\boldsymbol t,\boldsymbol\phi}(u)]
 \le \E[H_{\boldsymbol t,\boldsymbol\phi}(u^{n,+})].
\end{equation}
Write $P_n^\sigma:=\mathcal L(u^{n,\sigma})$ for $\sigma\in\{-,+\}$.
By Theorem~\ref{cr:closedness}, for each sign these laws are tight on
$C([0,T],L^1(\R))$ for every $T<\infty$. A diagonal argument over
$[0,m]$, $m\in\mathbb N$, gives a common subsequence $(n_j)$ along which
$P_{n_j}^\sigma\Rightarrow P^\sigma$ for each sign on
$C([0,\infty),L^1(\R)_+)$ equipped with the topology of uniform
$L^1(\R)$ convergence on finite time intervals. The same theorem identifies
the restriction of $P^\sigma$ to each $[0,T]$ as the law of a weak solution from $u_0$.
The martingale identities therefore hold on every finite interval, and
Lemma~\ref{cr:white-noise} gives a global weak solution $u^\sigma$ with law $P^\sigma$.
Since $H_{\boldsymbol t,\boldsymbol\phi}$ is bounded and continuous,
passing to the limit in \eqref{cr:reference-sandwich-explicit} gives
\eqref{cr:attainment} for smooth tests at positive times.
For $\phi_j\in C_c(\R)_+$, choose $\phi_{j,\ell}\in C_c^\infty(\R)_+$
converging uniformly to $\phi_j$. For each of the three solutions, its
measure process $X$ satisfies $\E X_t(1)=\|u_0\|_1$ by \eqref{plr:pointwise-mean}.
Since $|\e^{-a}-\e^{-b}|\le |a-b|$ for $a,b\ge0$,
\[
 \left|\E\e^{-\sum_{j=1}^k X_{t_j}(\phi_{j,\ell})}
       -\E\e^{-\sum_{j=1}^k X_{t_j}(\phi_j)}\right|
 \le \|u_0\|_1\sum_{j=1}^k\|\phi_{j,\ell}-\phi_j\|_\infty
 \longrightarrow0 \qquad(\ell\to\infty).
\]
This proves \eqref{cr:attainment} for every $H$ in \eqref{red:laplace}.

Suppose the laws of $u^-$ and $\tilde u^-$ are limits along two subsequences
of the lower approximations. Applying \eqref{cr:attainment} in both directions gives
$\E[H(u^-)]\le\E[H(\tilde u^-)]\le\E[H(u^-)]$ for every such $H$.
The same argument, with the inequalities reversed, applies to the upper
approximations. These joint Laplace functionals determine the law of
$(X_t)_{t\in\mathbb Q_+}$. At each rational $t$,
$u_t=\lim_{m\to\infty}\rho_{1/m}*X_t$ in $L^1(\R)$, with the mollifier
of \eqref{plk:averaging-map}. Thus $u_t$ is a measurable function of $X_t$.
By continuity in $L^1(\R)$, the densities at rational times determine the
whole path. For each sign the subsequential limits therefore coincide, and
tightness gives \eqref{cr:canonical-approx} for the full sequence.

\emph{Step 2.} To prove \textup{(iii)}, fix $v,w$ and a sign $\sigma$.
For each $n$, Lemma~\ref{cr:coupling-initial} gives a coupling
$(U^{n,v,\sigma},U^{n,w,\sigma})$ of the reference solutions from $v$ and
$w$ with coefficient $q_n^\sigma$ such that
\[
 \mathbb E\|U_t^{n,v,\sigma}-U_t^{n,w,\sigma}\|_1
 \le\|v-w\|_1,\qquad t\ge0.
\]
Let $u_v^\sigma$ and $u_w^\sigma$ denote the extremal solutions from $v$
and $w$, respectively. By \eqref{cr:canonical-approx}, for each $T>0$,
\[
 U^{n,v,\sigma}\Rightarrow u_v^\sigma,\qquad
 U^{n,w,\sigma}\Rightarrow u_w^\sigma
 \quad\text{in }C([0,T],L^1(\R)).
\]
Hence the joint laws are tight on $C([0,T],L^1(\R))^2$. A diagonal
subsequence over integer $T$ gives a coupling $(U^{v,\sigma},U^{w,\sigma})$
on $[0,\infty)$ with marginal laws $\mathcal L(u_v^\sigma)$ and $\mathcal L(u_w^\sigma)$.
At each fixed $t$, the map
$(u,w)\mapsto\|u_t-w_t\|_1$
is nonnegative and continuous on the path space.
The Portmanteau theorem therefore yields
\eqref{a6.1}. Applying the
Lipschitz inequality for $f$, we obtain
\eqref{cr:canonicalcontraction}.

\emph{Step 3.} We prove \textup{(iv)}. Fix $n$ and a sign $\sigma$, and let
$u^{n,\sigma}$ start from $v$. For $s\ge0$, put
$\mathcal F_s^n:=\sigma(u_r^{n,\sigma}:0\le r\le s)$ and let $Q_s^n$ be
the conditional law of $(u_{s+t}^{n,\sigma})_{t\ge0}$ given $\mathcal F_s^n$.
Under $Q_s^n$ the coordinate process $u$ starts at $u_s^{n,\sigma}$, which
belongs to $C_b(\R)_+\cap L^1(\R)$ almost surely by Lemma~\ref{plr:global-convolution}.
For each $T<\infty$, Lemma~\ref{cr:mass-estimates} gives
$\E\sup_{r\le s+T}\|u_r^{n,\sigma}\|_1^2<\infty$. Conditioning on
$\mathcal F_s^n$ and using $q_n^\sigma(x,r)\le2\overline G r$ gives,
almost surely for every integer $T\ge1$,
\[
 \E_{Q_s^n}\!\left[\sup_{0\le t\le T}\|u_t\|_1^2+
   \int_0^T\!\int_\R q_n^\sigma(x,u_t(x))\,\d x\,\d t\right]<\infty .
\]
For $\phi,\psi\in C_c^\infty(\R)$, define $M_t(\phi)$ by \eqref{eq:mp}
with $\mu_t(\d x)=u_t(x)\,\d x$. For almost every realization of the past,
the processes $M_t(\phi)$ and
\[
 M_t(\phi)M_t(\psi)
 -\int_0^t\!\int_\R q_n^\sigma(x,u_r(x))\phi(x)\psi(x)\,\d x\,\d r
\]
are martingales under $Q_s^n$ in the natural filtration of $u$. Indeed, the tower property
gives the martingale identities for the shifted path on a countable
determining class of spatial tests and past cylinder events at rational
times. Continuity and a monotone class argument extend them to all such
tests and all times. Lemma~\ref{cr:white-noise} gives the white-noise
representation. By Theorem~\ref{fd:smoothref}, $Q_s^n$ is therefore almost
surely the unique weak solution law with coefficient $q_n^\sigma$ and initial density $u_s^{n,\sigma}$.

For bounded Lipschitz $f$, write $P_{n,t}^\sigma f(w):=\E[f(u_t^{n,\sigma})]$
when $u^{n,\sigma}_0=w$. By \eqref{cr:refcontraction},
$\Lip_{L^1(\R)}(P_{n,t}^\sigma f)\le\Lip_{L^1(\R)}(f)$. The conditional law above gives
$\E[f(u_{s+t}^{n,\sigma})\mid\mathcal F_s^n]=P_{n,t}^\sigma f(u_s^{n,\sigma})$.
Thus, for every $F(\omega)=g(\omega(t_1),\ldots,\omega(t_k))$ with
$0\le t_1<\cdots<t_k\le s$ and $g\in C_b((L^1(\R))^k)$,
\[
 \E[F(u^{n,\sigma})f(u_{s+t}^{n,\sigma})]
 =\E[F(u^{n,\sigma})P_{n,t}^\sigma f(u_s^{n,\sigma})].
\]
By \eqref{cr:canonical-approx}, $P_{n,t}^\sigma f(w)\to P_t^\sigma f(w)$
for each initial state $w$. The uniform Lipschitz bound above therefore gives
$P_{n,t}^\sigma f(w_n)\to P_t^\sigma f(w)$ whenever $w_n\to w$
in $L^1(\R)$. For $u^\sigma$ started from $v$, the path convergence
in \eqref{cr:canonical-approx} now gives
\[
 \E[F(u^\sigma)f(u_{s+t}^\sigma)]
 =\E[F(u^\sigma)P_t^\sigma f(u_s^\sigma)].
\]
By \eqref{cr:canonicalcontraction}, $v\mapsto P_t^\sigma f(v)$
is continuous for bounded Lipschitz $f$. A monotone class argument
gives Borel measurability for bounded Borel $f$ and extends the last
identity to all such $f$ and all bounded $F$ measurable with respect
to the past up to $s$. Thus, for the natural filtration $(\mathcal F_s)$ of $u^\sigma$,
\begin{equation}\label{cr:canonical-markov-identity-six}
 \E[f(u_{s+t}^\sigma)\mid\mathcal F_s]
 =P_t^\sigma f(u_s^\sigma),\qquad s,t\ge0.
\end{equation}
Taking expectations gives $P_{s+t}^\sigma f(v)
=P_s^\sigma(P_t^\sigma f)(v)$, and $P_0^\sigma f=f$.

The Markov identity \eqref{cr:canonical-markov-identity-six} also holds
for the usual augmentation. For bounded Lipschitz $f$, path continuity
and \eqref{cr:canonicalcontraction} give joint continuity of
$(t,v)\mapsto P_t^\sigma f(v)$. For $t>0$ and $A\in\mathcal F_{s+}$,
integrate \eqref{cr:canonical-markov-identity-six} over $A$ at times
$s_m\downarrow s$, $s<s_m<s+t$, with lag $s+t-s_m$. Bounded
convergence gives the identity for $\mathcal F_{s+}$. Completion and
a monotone class argument give it for every bounded Borel $f$.
\end{proof}

\begin{proof}[Proof of Proposition~\ref{red:extremal}]
Take $u^-,u^+$ from Proposition~\ref{cr:canonical}.
The comparison \eqref{cr:attainment} gives \eqref{red:bracket}, and
part~\textup{(iv)} gives the Markov property. This proves \condCone{}.
If $F\in\mathcal B_1$, then
$\|P_t^\pm F\|_\infty\le\|F\|_\infty\le1$ since $P_t^\pm$ is Markov,
and \eqref{cr:canonicalcontraction} gives
$\Lip_{L^1(\R)}(P_t^\pm F)\le\Lip_{L^1(\R)}(F)\le1$.
Thus $P_t^\pm F\in\mathcal B_1$, proving \condCtwo{}.
\end{proof}

\subsection{Comparison and spatial localization}\label{cr:sec:cone}

To prove the short-time estimate in
Proposition~\ref{red:shorttime}, we first establish a
comparison principle for single-time cylinder functions
(Proposition~\ref{fd:cylinders}), which yields the cone
order for the extremal laws (Lemma~\ref{cr:cone}).
This order is then used in the finite-dimensional barrier
estimate (Lemma~\ref{lem:barrier}).
For this purpose, we introduce the following class of test
functions.
For $d\ge1$ define
\begin{equation}\label{aaeq:barrier}
 \mathcal D_d:=\left\{\Psi\in C_b^3([0,\infty)^d):
 \partial_i\Psi\le0,\quad\partial_{ij}\Psi\ge0\quad\mbox{for }1\le i,j\le d \right\}.
\end{equation}
The second inequalities are entrywise; they do not require the Hessian
to be positive semidefinite.
Fix $T>0$, $d\ge1$, $0\le t\le T$,
$\phi_\alpha\in C_c^\infty(\R)_+$ for $1\le\alpha\le d$, and
$\Psi\in\mathcal D_d$.
Choose $R_\phi$ so that all $\phi_\alpha$ are supported in
$[-R_\phi,R_\phi]$, and put
\[
 A_\Psi:=\sum_{\alpha=1}^d
       \norm{\partial_\alpha\Psi}_\infty\norm{\phi_\alpha}_\infty,
 \qquad \operatorname{osc}(\Psi):=\sup\Psi-\inf\Psi.
\]
The following proposition extends Theorem~\ref{fd:comparison} to these
cylinder functions; its proof is in Appendix~\ref{fd:cylinder-comparison-proof}.

\begin{proposition}
\label{fd:cylinders}
Let $q,q_0,u,u^{(0)}$ satisfy the coefficient and initial-state
hypotheses of Theorem~\ref{fd:comparison}, and let $X,X^0$ be the
measure-valued processes associated with $u,u^{(0)}$, respectively.
Write $B=\norm{u_0}_\infty$ and $m=\norm{u_0}_1$ for their common initial
density $u_0\in C_b(\R)_+\cap L^1(\R)$.
Fix $K>R_\phi$ and $R>B$, and let $\delta_R(u_0)$ be as in
\eqref{fd:local-errors}.
\begin{enumerate}
\item[(i)]
If $q_0\le q$ on $[-K,K]\times[0,R]$, then
\[
 \E\!\left[\Psi\bigl(X_t(\phi_1),\ldots,X_t(\phi_d)\bigr)\right]
 \ge
 \E\!\left[\Psi\bigl(X_t^0(\phi_1),\ldots,X_t^0(\phi_d)\bigr)\right]
 -\operatorname{osc}(\Psi)\,\delta_R(u_0)-\frac{A_\Psi BT}{K-R_\phi}.
\]
\item[(ii)]
If $q\le q_0$ on $[-K,K]\times[0,R]$, then
\[
 \E\!\left[\Psi\bigl(X_t(\phi_1),\ldots,X_t(\phi_d)\bigr)\right]
 \le
 \E\!\left[\Psi\bigl(X_t^0(\phi_1),\ldots,X_t^0(\phi_d)\bigr)\right]
 +\operatorname{osc}(\Psi)\,\delta_R(u_0)+\frac{A_\Psi BT}{K-R_\phi}.
\]
\end{enumerate}
\end{proposition}

This comparison yields the corresponding order for the extremal laws.
For $v\in C_b(\R)_+\cap L^1(\R)$, let $\mathcal P(v)$ be
the set of laws on $C([0,\infty),L^1(\R)_+)$ of weak solutions to
\eqref{eq:spde-q} from $v$. Write $\mathbb P_v^\sigma:=\mathcal L(u^\sigma)$
for the law of the corresponding extremal solution in
Proposition~\ref{cr:canonical}, $\sigma\in\{-,+\}$.

\begin{lemma}\label{cr:cone}
Fix $v\in C_b(\R)_+\cap L^1(\R)$ and $P\in\mathcal P(v)$.
Then, for bounded nonnegative Borel functions $\phi_1,\ldots,\phi_d$
and $\Psi\in\mathcal D_d$, we have
\begin{equation}\label{cr:coneorder}
 \E_{\mathbb P_v^-}\Psi(X_t(\phi_1),\ldots,X_t(\phi_d))
 \le\E_P\Psi(X_t(\phi_1),\ldots,X_t(\phi_d))
 \le\E_{\mathbb P_v^+}\Psi(X_t(\phi_1),\ldots,X_t(\phi_d)).
\end{equation}
\end{lemma}
\begin{proof}
\emph{Step 1.}
Assume first that $\phi_i\in C_c^\infty(\mathbb R)_+$ for
$1\le i\le d$. Then Proposition~\ref{fd:cylinders} applies directly.
Take the smooth coefficients $q_n^\pm$ from
Proposition~\ref{cr:canonical}\textup{(ii)}.
For each fixed $n$,
applying Proposition~\ref{fd:cylinders} to $q$ and the reference
coefficients $q_n^\pm$ and then taking $K,R\to\infty$, one gets
\begin{equation}\label{cr:coneorderaa}
 \E_{P_n^-}\Psi(X_t(\phi_1),\ldots,X_t(\phi_d))
 \le\E_P\Psi(X_t(\phi_1),\ldots,X_t(\phi_d))
 \le\E_{P_n^+}\Psi(X_t(\phi_1),\ldots,X_t(\phi_d)),
\end{equation}
where $P_n^\pm$ are the reference laws with initial value $v$.
By Proposition~\ref{cr:canonical}(ii), $P_n^\sigma\Rightarrow\mathbb P_v^\sigma$
in $C([0,T],L^1(\R))$ for each sign $\sigma$.
For a density path $u$, write
$F(u):=\Psi(\langle u_t,\phi_1\rangle,\ldots,\langle u_t,\phi_d\rangle)$.
This is bounded and continuous on $C([0,T],L^1(\R))$, since
$|\langle u_t-w_t,\phi_i\rangle|\le\|\phi_i\|_\infty\|u_t-w_t\|_1$.
Consequently,
weak convergence and bounded continuity imply
$\mathbb E_{P_n^\pm}F
 \rightarrow
 \mathbb E_{\mathbb P_v^\pm}F$
 as $n\to\infty$.
Letting $n\to\infty$ in \eqref{cr:coneorderaa} gives
\eqref{cr:coneorder}.

 \emph{Step 2.}
Now let $\phi_i\ge0$ be bounded Borel functions.
The assertion at $t=0$ is immediate since all processes
start from $v$. We therefore
assume $t>0$.
Put
\[
 (S_tv)(x):=\int_{\mathbb R}p_t(x-y)v(y)\,\d y,
 \qquad
 p_t(z):=(2\pi t)^{-1/2}\e^{-z^2/(2t)},
 \qquad
 \mu_t(\d x):=(S_tv)(x)\,\d x.
\]
By the regularity of the finite measure $\mu_t$, choose $g_i^{(m)}\in C_c(\mathbb R)_+$ with
$0\le g_i^{(m)}\le\|\phi_i\|_\infty$
and
$\lim_{m\to\infty}\int_{\R}|g_i^{(m)}(x)-\phi_i(x)|\mu_t(\d x)=0$.
Let $\rho\in C_c^\infty(\mathbb R)_+$ satisfy $\int_{\R}\rho(x)\d x=1$, set
$\rho_\varepsilon(x):=\varepsilon^{-1}\rho(x/\varepsilon)$, and choose
$\varepsilon_m\downarrow0$ such that
\[
 \phi_i^{(m)}(x):=(\rho_{\varepsilon_m}*g_i^{(m)})(x)
 \in C_c^\infty(\mathbb R)_+,
~0\le\phi_i^{(m)}\le\|\phi_i\|_\infty,
~
\lim_{m\to\infty}\int_{\R}|\phi_i^{(m)}(x)-\phi_i(x)|\mu_t(\d x)=0.
\]
By \eqref{plr:pointwise-mean}, for every $Q\in\{P,\mathbb P_v^-,\mathbb P_v^+\}$,
\[
 \mathbb E_Q\left|X_t(\phi_i^{(m)})-X_t(\phi_i)\right|
 \le \int_{\mathbb R}|\phi_i^{(m)}(x)-\phi_i(x)|(S_tv)(x)\,\d x
 \rightarrow0
\]
as $m\to\infty$.
Define
$\|\nabla\Psi\|_\infty:=\max_{1\le i\le d}\|\partial_i\Psi\|_\infty$.
Since $\|\nabla\Psi\|_\infty<\infty$,
\[
\begin{aligned}
&\mathbb E_Q\left|
 \Psi\bigl(X_t(\phi_1^{(m)}),\ldots,X_t(\phi_d^{(m)})\bigr)
 -\Psi\bigl(X_t(\phi_1),\ldots,X_t(\phi_d)\bigr)
 \right|\\
&\qquad\le \|\nabla\Psi\|_\infty
 \sum_{i=1}^d\mathbb E_Q\left|X_t(\phi_i^{(m)})-X_t(\phi_i)\right|
 \rightarrow0
\end{aligned}
\]
as $m\to\infty$.
Applying the assertion in Step 1 and
letting $m\to\infty$ gives \eqref{cr:coneorder}.
\end{proof}

Write $\E_v^\pm$ for expectation under $\mathbb P_v^\pm$.
For $h\ge0$, define
\begin{equation}\label{cr:Ddef}
 D_h(v):=\E_v^+X_h(1)^2-\E_v^-X_h(1)^2.
\end{equation}
For bounded nonnegative Borel functions $\phi,\psi$,
Lemma~\ref{cr:cone} gives
\begin{equation}\label{cr:covorder}
 \operatorname{Cov}_v^+(X_t(\phi),X_t(\psi))
       -\operatorname{Cov}_v^-(X_t(\phi),X_t(\psi))\ge0.
\end{equation}
Indeed, apply \eqref{cr:coneorder} to smooth approximations of
$(A-z_1)_+(A-z_2)_+$. The two laws have the same first moments by
\eqref{plr:pointwise-mean}, so the constant and linear terms in
$(A-z_1)(A-z_2)$ cancel. The error from truncation is bounded by
$C_{\phi,\psi}A^{-1}(\E_v^+X_t(1)^3+\E_v^-X_t(1)^3)$,
which tends to zero by \eqref{cr:mass3}. This proves \eqref{cr:covorder}.
Taking $t=h$ and $\phi=\psi=1$ in \eqref{cr:covorder} and using the
common mean of $X_h(1)$ gives $D_h(v)\ge0$.

We prove Proposition~\ref{red:shorttime} by establishing
several preliminary results for the transition semigroups
$P_t^-$ and $P_t^+$ associated with the extremal solution
families in Proposition~\ref{red:extremal}.
In particular, we prove uniqueness for the spatially
clamped equation in Lemma~\ref{ki:clamped-uniqueness},
and use Lemma~\ref{cr:coupling-local}
to couple its solution with each extremal solution
in Corollary~\ref{ki:canonical-coupling}.

\begin{proposition}\label{red:shorttime}
The transition semigroups $P_t^+$ and $P_t^-$ satisfy
\condCthree{}.
\end{proposition}

For $I=(a,b)$, put
\[
 \clamp_I x:=(x\vee a)\wedge b,\qquad
 q^I(x,r):=rG(\clamp_I x,r).
\]

\begin{lemma}\label{ki:clamped-uniqueness}
Suppose that $G$ is continuous,
 \begin{equation}\label{aa6.1}
0<c_0\le G\le C,\qquad |G(x,r)-G(y,r)|\le L|x-y|,~x,y\in\R,\,r\ge0.
 \end{equation}
Let $I=(x_0-\ell,x_0+\ell)$, where $x_0\in\R$ and $\ell L/c_0<1$.
Put $G^I(x,r):=G(\clamp_I x,r)$ and $q^I(x,r):=rG^I(x,r)$.
Then, for every $v\in C_b(\R)_+\cap L^1(\R)$, the equation \eqref{eq:spde-q}
with coefficient $q^I$ and initial density $u_0=v$ has a unique weak law
on $C([0,T],L^1(\R))$ for every $T>0$ and on $C([0,\infty),L^1(\R))$.
\end{lemma}
\begin{proof}
\emph{Step 1.}
Existence follows from Theorem~\ref{fd:smoothref}. Fix a weak solution $u$
on $[0,T]$ from $v$ and a joint Laplace functional
$H=H_{\boldsymbol t,\boldsymbol\phi}$ with $0<t_1<\cdots<t_k\le T$
and $\phi_j\in C_c^\infty(\R)_+$.
Since $G^I$ satisfies \eqref{aa6.1}, Proposition~\ref{cr:canonical}
gives a lower extremal solution $u^-$ for $q^I$ with initial density $v$.
We prove that $\E[H(u)]=\E[H(u^-)]$.

\emph{Step 2.} We use parabolic scaling to prove the upper bound
\eqref{ki:wholeline-dilation}. For $1<b\le2$, put $T_bx:=x_0+b(x-x_0)$ and
$\kappa:=\ell L/c_0<1$. Writing $d:=|x-x_0|$, we have
\[
 |\clamp_I(T_bx)-\clamp_I x|
 =\min\{bd,\ell\}-\min\{d,\ell\}\le \ell(1-b^{-1}).
\]
By \eqref{aa6.1}, $L\ell\le\kappa G^I(x,r)$. Thus
\[
 bG^I(T_bx,r)\ge bG^I(x,r)-(b-1)L\ell
 \ge [1+(1-\kappa)(b-1)]G^I(x,r).
\]
Concavity gives $b^{1-\kappa}\le 1+(1-\kappa)(b-1)$.
Multiplying by $r$ now gives
\begin{equation}\label{ki:dilated-reference-order}
\begin{aligned}
 q^{[b]}(x,r):=bq^I(T_bx,r)
 =brG^I(T_bx,r)
 \ge b^{1-\kappa}rG^I(x,r)
 =b^{1-\kappa}q^I(x,r).
\end{aligned}
\end{equation}
Put $v_b:=v\circ T_b^{-1}$. Let $u^{b,-}$ be a lower extremal
solution for $q^I$ from $v_b$, with driving white noise $W$, and set
$V_t(x):=u^{b,-}_{b^2t}(T_bx)$.
Then $V_0(x)=v_b(T_bx)=v(x)$.
It follows that $V$
satisfies \eqref{eq:spde-q} with $q$ and $W$
replaced by $q^{[b]}$ and $\widetilde W$, respectively.
Here $
 \widetilde W([0,t]\times B)
 :=b^{-3/2}W([0,b^2t]\times T_bB)$.

Take the smooth lower and upper references $q_n^\pm=rG_n^\pm$
for $q^I$ from Lemma~\ref{red:smooth-envelopes}, as in
Proposition~\ref{cr:canonical}\textup{(ii)}. Then
$q_n^-\le q^I\le q_n^+$ and $G_n^+\to G^I$ locally uniformly as $n\to\infty$.
Choose $A$ so that $\operatorname{supp}\phi_j\subset(-A,A)$ for all $j$,
and fix $R>\|v\|_\infty$. For all sufficiently large $n$,
$G_n^+-G^I\le c_0(b^{1-\kappa}-1)$ on $[-A,A]\times[0,R]$. Hence on this rectangle
\[
 q_n^+
 \le rG^I+r c_0\bigl(b^{1-\kappa}-1\bigr)
 \le b^{1-\kappa}q^I
 \le q^{[b]},
\]
where the second inequality uses $G^I\ge c_0$ and the last one is
\eqref{ki:dilated-reference-order}. Thus, for all sufficiently large $n$,
$q^I\le q_n^+\le q^{[b]}$ on $[-A,A]\times[0,R]$.
Let $U^{\mathrm{ref}}$ be the solution with coefficient $q_n^+$ and
initial density $v$.
Since $G^I\le C$ and $1<b\le2$,
\[
 q^I(x,r)=rG^I(x,r)\le Cr,
 \qquad
 q^{[b]}(x,r)=bq^I(T_bx,r)\le2Cr.
\]
Applying Theorem~\ref{fd:comparison} to $u$ and
$U^{\mathrm{ref}}$, and then to $V$ and $U^{\mathrm{ref}}$, gives
\[
 \mathbb E[H(u)]
 \le \mathbb E[H(U^{\mathrm{ref}})]+\varepsilon_{A,R},
 \qquad
 \mathbb E[H(U^{\mathrm{ref}})]
 \le \mathbb E[H(V)]+\varepsilon_{A,R}.
\]
Hence
\[
 \mathbb E[H(u)]
 \le \mathbb E[H(V)]+2\varepsilon_{A,R}.
\]
Here $\varepsilon_{A,R}\rightarrow0$ as $A,R\rightarrow\infty$ uniformly in the reference, since $q_n^+(x,r)\le2Cr$.
Put $\phi_{j,b}:=b^{-1}\phi_j\circ T_b^{-1}$ and
$H_b(w):=\exp\{-\sum_{j=1}^k\langle w_{b^2t_j},\phi_{j,b}\rangle\}$.
Since $H(V)=H_b(u^{b,-})$, letting $A,R\to\infty$ gives
\begin{equation}\label{ki:wholeline-dilation}
 \E[H(u)]\le\E[H_b(u^{b,-})].
\end{equation}

\emph{Step 3.} We let $b\downarrow1$ in \eqref{ki:wholeline-dilation}.
By continuity of dilations in $L^1(\mathbb R)$,
\[
\begin{aligned}
 \|v_b-v\|_1
=\int_{\mathbb R}
 \left|v\bigl(x_0+b^{-1}(x-x_0)\bigr)-v(x)\right|\,\d x
=b\int_{\mathbb R}
 \left|v(y)-v\bigl(x_0+b(y-x_0)\bigr)\right|\,\d y
 \rightarrow0
\end{aligned}
\]
as $b\downarrow1$.
By Proposition~\ref{cr:canonical}\textup{(iii)}, $u^{b,-}$ and $u^-$
admit a coupling $(U^b,U^1)$ for which
\begin{equation}\label{ki:wholeline-dilationfgh}
 \left|\E[H_b(u^{b,-})]-\E[H_b(u^-)]\right|
 \le \sum_{j=1}^k\|\phi_{j,b}\|_\infty
 \mathbb E\|U^b_{b^2t_j}-U^1_{b^2t_j}\|_1
\le \sum_{j=1}^k\|\phi_{j,b}\|_\infty\,\|v_b-v\|_1
 \rightarrow0
\end{equation}
when $b\downarrow1$.
Moreover, by the continuity of the paths in $L^1(\mathbb R)$
and $\|\phi_{j,b}-\phi_j\|_\infty\to0$ as $b\downarrow1$,
we have $H_b(u^-)\to H(u^-)$ almost surely as $b\downarrow1$.
Since $0\le H_b\le1$, dominated convergence gives
$\E[H_b(u^-)]\to\E[H(u^-)]$.
Combining this with \eqref{ki:wholeline-dilation} and \eqref{ki:wholeline-dilationfgh} yields
$\E[H(u)]\le\E[H(u^-)]$.
For the reverse inequality, apply Theorem~\ref{fd:comparison} to $u$ and
the reference solution with coefficient $q_n^-\le q^I$. Letting
$A,R\to\infty$ for fixed $n$ and then $n\to\infty$, using
\eqref{cr:canonical-approx}, gives $\E[H(u^-)]\le\E[H(u)]$.
It thus follows that
$\E[H(u)]=\E[H(u^-)]$. Since these joint Laplace functionals
determine the path law, uniqueness follows on $[0,T]$ and hence on
$[0,\infty)$.
\end{proof}

\begingroup
\begin{lemma}\label{cr:coupling-local}
Let $q_1,q_2$ satisfy conditions~\textup{(\ref{fd:reference-density})}
and~\textup{(\ref{fd:reference-space})} of Theorem~\ref{fd:smoothref}
and agree on $I\times[0,\infty)$ for a bounded open interval $I$.
For every $v\in C_b(\R)_+\cap L^1(\R)$, there is a coupling $(U,V)$
of weak solutions to \eqref{eq:spde-q} on $\R$ with common initial density
$v$ and branching variances $q_1$ and $q_2$, respectively, such that for every
$t\ge0$ and every bounded nonnegative Borel function $f$ on $I$,
\begin{equation}\label{ki:local-L1}
 \E\int_I f(x)|U_t(x)-V_t(x)|\,\d x
 \le 2\int_I f(x)\bigl[(S_tv)(x)-(S_I(t)v)(x)\bigr]\,\d x .
\end{equation}
\end{lemma}
\begin{proof}
Apply Lemma~\ref{cr:reference-coupling} with $v_1=v_2=v$.
Both solutions have mean density $S_tv$ by \eqref{plr:pointwise-mean},
so $|U_t-V_t|=U_t+V_t-2(U_t\wedge V_t)$ gives \eqref{ki:local-L1}.
\end{proof}
\endgroup

\begin{corollary}\label{ki:canonical-coupling}
Let
$I=(x_0-\ell,x_0+\ell)$ with $\ell L/c_0<1$.
Then, for every
$v\in C_b(\mathbb R)_+\cap L^1(\mathbb R)$ and each
$\sigma\in\{-,+\}$, there exists a joint realization
$(U^\sigma,V^\sigma)$ of weak solutions, both starting
from $v$, where $U^\sigma$ solves \eqref{eq:spde-q}
with coefficient $q$,
and $V^\sigma$ solves \eqref{eq:spde-q} with coefficient
$q^I$, such that
$\mathcal L(U^\sigma)=\mathbb P_v^\sigma$ and
$\mathcal L(V^\sigma)=\mathbb P_v^{q^I}$,
where $\mathbb P_v^{q^I}$ is the unique solution law of \eqref{eq:spde-q} with
coefficient $q^I(x,r)$. Furthermore, for every $t\ge0$
and every bounded nonnegative Borel function $f$ on $I$,
\begin{equation}\label{ki:local-L1b}
 \mathbb E\int_I f(x)
 |U_t^\sigma(x)-V_t^\sigma(x)|\,\d x
 \le
 2\int_I f(x)
 \left[
 (S_tv)(x)-(S_I(t)v)(x)
 \right]\d x.
\end{equation}
\end{corollary}
\begin{proof}
Fix $\sigma\in\{-,+\}$. Take the references $q_n^\sigma$ for $q$
in \eqref{cr:reference-order} and set
$\widehat q_n^\sigma(x,r):=q_n^\sigma(\clamp_I x,r)$.
{
Both $q_n^\sigma$ and $\widehat q_n^\sigma$ satisfy conditions~\textup{(\ref{fd:reference-density})}
and~\textup{(\ref{fd:reference-space})} of Theorem~\ref{fd:smoothref} and agree on
$I\times[0,\infty)$. By Lemma~\ref{cr:coupling-local},
we can couple the reference solutions $U^n,V^n$ with respective
coefficients $q_n^\sigma,\widehat q_n^\sigma$ and common initial density
$v$ so that \eqref{ki:local-L1b} holds with $(U^n,V^n)$ in place of
$(U^\sigma,V^\sigma)$.}

{
By Proposition~\ref{cr:canonical}\textup{(ii)}, for every $T>0$,
$\mathcal L(U^n|_{[0,T]})\Rightarrow\mathbb P_v^\sigma|_{[0,T]}$
as $n\to\infty$.
Since $\widehat q_n^\sigma\to q^I$ locally uniformly and
$\widehat q_n^\sigma(x,r)\le 2\overline G r$ for all $n$,
Theorem~\ref{cr:closedness} gives tightness of the laws of $V^n$ on
$C([0,T],L^1(\R))$,} and every subsequential limit
is the law of a weak solution to \eqref{eq:spde-q}
with coefficient $q^I$ and initial condition $v$.
By Lemma~\ref{ki:clamped-uniqueness}, the weak solution
law of \eqref{eq:spde-q} with coefficient $q^I$ and
initial condition $v$ is unique. Hence every subsequential
limit of $\mathcal L(V^n)$ equals
$\mathbb P_v^{q^I}$ on each $[0,T]$.
A diagonal subsequence on $[0,m]$ thus gives a joint law on
$C([0,\infty),L^1(\R))^2$ with marginals $\mathbb P_v^\sigma$ and
$\mathbb P_v^{q^I}$. For fixed $t$ and bounded Borel $f\ge0$, the
nonnegative map $(u,w)\mapsto \int_I f(x)|u_t(x)-w_t(x)|\,\d x$
is continuous on this product path space. Thus, by the Portmanteau theorem, \eqref{ki:local-L1b}
also holds for the limiting pair $(U^\sigma,V^\sigma)$.
\end{proof}

\subsection{Covariance bounds and the short-time estimate}\label{sec:metric}

In this subsection we prove the short-time estimate \condCthree{} in
Proposition~\ref{red:shorttime}, thereby completing the
verification of the conditions in
Theorem~\ref{thm:criterion}.
We first establish an exponential bound on the
total-mass second-moment gap in
Proposition~\ref{prop:gap}. Its proof uses the uniqueness
of spatially clamped equations
(Lemma~\ref{ki:clamped-uniqueness}) and the local
couplings constructed in
Corollary~\ref{ki:canonical-coupling}.
We then use the finite-dimensional barrier estimate
(Lemma~\ref{lem:barrier}) to convert the second-moment
bound into a bounded Lipschitz estimate, yielding
\condCthree{}.

Throughout this subsection, assume the hypotheses of
Lemma~\ref{ki:clamped-uniqueness}.
Choose $\ell>0$ with $2\ell L/c_0<1$ and set
\[
 I_j:=(j\ell-2\ell,j\ell+2\ell),\qquad
 J_j:=(j\ell-\ell,j\ell+\ell),\qquad j\in\mathbb Z.
\]
The inner intervals have overlap at most $N_0=3$ almost everywhere.
Observe that
\begin{equation}\label{a7.0}
\bigcup_{j\in\mathbb Z}(J_j\times J_j)
\supset
\{(x,y)\in\mathbb R^2:|x-y|\le \ell/2\}.
\end{equation}
Recall \eqref{cr:Ddef}.

\begin{proposition}\label{prop:gap}
Let $u^-$ and $u^+$ be the
canonical extremal weak solutions of \eqref{eq:spde-q} with
common initial value $u_0\in C_b(\R)_+\cap L^1(\R)$, and let
$X_t^\pm(\d x)=u_t^\pm(x)\,\d x$. Then,
there are constants $c,C_1>0$ depending only on $c_0,\overline G,L$
and the chosen $\ell$ such that, for every $0<h\le1$,
\begin{equation}\label{eq:gap}
  0\le D_h(u_0)\le
  C_1\bigl(\|u_0\|_1^2+h\norm{u_0}_1\bigr)\e^{-c/h}
\end{equation}
\end{proposition}
\begin{proof}
\emph{Step 1.}
By \eqref{cr:Ddef},
$D_h(u_0)=\E_{u_0}^+\![X_h^+(1)^2]-\E_{u_0}^-\![X_h^-(1)^2]$.
Define
\[C_h^\pm(x,y)
 :=\operatorname{Cov}_{u_0}^\pm\bigl(u_h^\pm(x),u_h^\pm(y)\bigr).
\]
The mild
form of the solution $u^\pm$ to \eqref{eq:spde-q} is
\[
 u_h^\pm(x)
 = (S_hu_0)(x)
 +\int_0^h\int_\R
 p_{h-s}(x-z)\sqrt{q\bigl(z,u_s^\pm(z)\bigr)}\,
 W^\pm(\d s,\d z),
\]
where $(S_hf)(x)=\int_\R p_h(x-z)f(z)\,\d z$.
It follows that for almost every $(x,y)\in\R^2$,
\begin{equation}\label{eq:covariance-mild-gap}
 C_h^\pm(x,y)
 =\int_0^h\int_\R
 p_{h-s}(x-z)p_{h-s}(y-z)
 \E_{u_0}^\pm\!\left[q\bigl(z,u_s^\pm(z)\bigr)\right]\,\d z\,\d s.
\end{equation}
By \eqref{cr:covorder},
\[
 \int_{\R}\int_{\R}f(x)g(y)
 \bigl[C_h^+(x,y)-C_h^-(x,y)\bigr]\,\d x\,\d y\ge0
\]
for all nonnegative $f,g\in C_c^\infty(\R)$. This gives
\begin{equation}\label{eq:covariance-mild-gapaabb}
 D_h^{\rm cov}(x,y):=C_h^+(x,y)-C_h^-(x,y)\ge0
 \text{ for a.e. }(x,y)
\end{equation}
and by Fubini's theorem
\begin{equation}\label{eq:covariance-mild-gapaabbgg}
 D_h(u_0)= \int_{\R}\int_{\R}D_h^{\rm cov}(x,y)\,\d x\,\d y.
\end{equation}
In particular, $D_h(u_0)\ge0$.
Moreover,
we give the estimation of \eqref{eq:gap} by \eqref{eq:covariance-mild-gapaabbgg} in the following.
Since $C_h^-\ge0$,
$D_h^{\rm cov}(x,y)\le C_h^+(x,y)$ by \eqref{eq:covariance-mild-gapaabb}.
For independent variables $X,Y\sim N(0,h-s)$, $X-Y\sim N(0,2(h-s))$
and then
\[
\iint_{|x-y|>\ell/2}
p_{h-s}(x-z)p_{h-s}(y-z)\,\d x\d y
=\mathbb P(|X-Y|>\ell/2)
\le
2\exp(-\frac{\ell^2}{16h}).
\]
Hence, by \eqref{eq:covariance-mild-gap}, \eqref{eq:global-bounds}
and Lemma~\(\ref{cr:mass-estimates}\),
\begin{equation}\label{eq:abcdf}
\begin{aligned}
 &\iint_{|x-y|>\ell/2}D_h^{\rm cov}(x,y)\,\d x\,\d y\\
\le&
\overline{G}\int_0^h\,\d s\int_\R
 \E_{u_0}^+\![u_s^+(z)]
\,\d z\iint_{|x-y|>\ell/2}
p_{h-s}(x-z)p_{h-s}(y-z)\,\d x\d y
 \\
\le& 2\overline{G} h\norm{u_0}_1\e^{-\ell^2/(16h)}.
\end{aligned}
\end{equation}

\emph{Step 2.}
In this step and Step 3 we estimate
$\iint_{|x-y|\le\ell/2}D_h^{\rm cov}(x,y)\,\d x\,\d y$.
We first show that
\begin{equation}\label{eq:sumdelta}
\sum_{j\in\mathbb Z}\delta_j
\le
2N_0\|u_0\|_1e^{-\ell^2/(2h)},
\end{equation}
where
$ \delta_j:=\int_{J_j}
 (S_hu_0-S_{I_j}(h)u_0)(x)\,\d x$.

Let $(B_t)_{t\ge0}$ be a Brownian motion started at $x$ and
$\tau_{I_j}:=\inf\{s\ge0:B_s\notin I_j\}$.
Then
\[
(S_hu_0)(x)-(S_{I_j}(h)u_0)(x)
=
\mathbb E_x\!\left[
u_0(B_h)\mathbf 1_{\{\tau_{I_j}\le h\}}
\right]\ge0.
\]
Write $B_t=x+W_t$, where $(W_t)_{t\ge0}$ is Brownian motion started at zero.
For $x\in J_j$, exit from $I_j$ requires a displacement of at least
$\ell$. By the reflection principle
\cite[Chapter~III, Proposition~3.7]{RevuzYor1999} and the Gaussian tail bound,
\[
 \mathbb P_x(\tau_{I_j}\le h)
 \le \mathbb P\!\left(\sup_{s\le h}|W_s|\ge\ell\right)
 \le 4\mathbb P(W_h\ge\ell)
 \le 2\e^{-\ell^2/(2h)}.
\]
Using the heat semigroup formula and the overlap bound
for the $J_j$, we obtain
\[
 \sum_j\delta_j
 \le \E\!\Big[\mathbf 1_{\{\sup_{s\le h}|W_s|\ge\ell\}}
               \sum_j\int_{J_j}u_0(x+W_h)\,\d x\Big]
 \le N_0\|u_0\|_1\,\mathbb P\!\Big(\sup_{s\le h}|W_s|\ge\ell\Big),
\]
which gives \eqref{eq:sumdelta}.

Since $I_j$ has radius $2\ell$, Lemma~\ref{ki:clamped-uniqueness}
applies. For each $\sigma\in\{-,+\}$ and each $j$, Corollary~\ref{ki:canonical-coupling}
provides a joint realization of the extremal solution law
from $u_0$ and the solution law with coefficient
$q^{I_j}(x,r)=rG(\clamp_{I_j}x,r)$, both starting
from the same initial value. Denote the corresponding
paths by $u^{\sigma,j}$ and $V^{\sigma,j}$, respectively.
Their laws satisfy
$\mathcal L(u^{\sigma,j})=\mathbb P_{u_0}^\sigma$ and
$\mathcal L(V^{\sigma,j})=\mathbb P_{u_0}^{q^{I_j}}$.
Put $A_j^\pm:=\int_{J_j}u_h^{\pm,j}(x)\,\d x$ and
$B_j^\pm:=\int_{J_j}V_h^{\pm,j}(x)\,\d x$.
The estimate \eqref{ki:local-L1b} gives
\begin{equation}\label{eq:gap-local-coupling}
 \E|A_j^\pm-B_j^\pm|
 \le 2\delta_j.
\end{equation}

\emph{Step 3.}
Set $\Delta_j:=\E[(A_j^+)^2]-\E[(A_j^-)^2]$.
By \eqref{plr:pointwise-mean}, $\E A_j^+=\E A_j^-$, so
\begin{equation}\label{eq:sumdeltacc}
 \Delta_j=\iint_{J_j\times J_j}D_h^{\rm cov}(x,y)\,\d x\,\d y.
\end{equation}
Since $D_h^{\rm cov}\ge0$, the covering \eqref{a7.0} and \eqref{eq:sumdeltacc} give
\begin{equation}\label{eq:abcdf2}
 \iint_{|x-y|\le\ell/2}D_h^{\rm cov}(x,y)\,\d x\,\d y
  \le \sum_j\iint_{J_j\times J_j}D_h^{\rm cov}(x,y)\,\d x\,\d y
 =\sum_j\Delta_j.
\end{equation}
For $K>0$, define $F_K(a):=(a\wedge K)^2$, $a\ge0$. Then
\[
 |F_K(a)-F_K(b)|\le2K|a-b|,
 \qquad 0\le a^2-F_K(a)\le\frac{a^3}{K}.
\]
Since $B_j^+$ and $B_j^-$ have the same law,
$\E F_K(B_j^+)=\E F_K(B_j^-)$. Consequently,
by \eqref{eq:gap-local-coupling},
\begin{equation}\label{eq:sumdeltaaa}
\begin{aligned}
 \Delta_j
 &\le \E\bigl[(A_j^+)^2-F_K(A_j^+)\bigr]
   +\bigl|\E F_K(A_j^+)-\E F_K(B_j^+)\bigr|
+\bigl|\E F_K(A_j^-)-\E F_K(B_j^-)\bigr|\\
 &\le \frac{\E[(A_j^+)^3]}{K}
   +2K\bigl(\E|A_j^+-B_j^+|+\E|A_j^--B_j^-|\bigr)\le \frac{\E[(A_j^+)^3]}{K}+8K\delta_j.
\end{aligned}
\end{equation}
Observe that
$X_h^+(J_j)\le X_h^+(1)$ and
$\sum_jX_h^+(J_j)\le N_0X_h^+(1)$.
Thus, by \eqref{cr:mass3}, there is a constant $C_2>0$ such that
\begin{equation}\label{eq:sumdeltabb}
 \sum_j\E[(A_j^+)^3]
 =\E_{u_0}^+\Big[\sum_jX_h^+(J_j)^3\Big]
\le N_0\E_{u_0}^+\Big[X_h^+(1)^3\Big]
 \le C_2\|u_0\|_1
       \bigl(\|u_0\|_1+h\bigr)^2.
\end{equation}
Using \eqref{eq:sumdelta}, \eqref{eq:sumdeltaaa} and \eqref{eq:sumdeltabb}
we obtain, for every $K>0$,
\[
\sum_j\Delta_j
\le
16N_0K\|u_0\|_1\e^{-\ell^2/(2h)}
+
\frac{C_2\|u_0\|_1(\|u_0\|_1+h)^2}{K}.
\]
Choose $K=(\|u_0\|_1+h)e^{\ell^2/(4h)}$.
Then
\[
 \sum_j\Delta_j
 \le
 (16N_0+C_2)\|u_0\|_1
 (\|u_0\|_1+h)\e^{-\ell^2/(4h)}\le
 C_3\bigl(\|u_0\|_1^2+h\|u_0\|_1\bigr)
 \e^{-\ell^2/(4h)}
\]
for some constant $C_3>0$.
It thus follows from \eqref{eq:abcdf2} that
\begin{equation}\label{eq:abcdf3}
 \iint_{|x-y|\le\ell/2}D_h^{\rm cov}(x,y)\,\d x\,\d y
\le  C_3\bigl(\|u_0\|_1^2+h\|u_0\|_1\bigr)
 \e^{-\ell^2/(4h)}.
\end{equation}
Combining \eqref{eq:abcdf3} with \eqref{eq:abcdf} one obtains
\eqref{eq:gap}
\end{proof}

The following finite-dimensional estimate uses the class
$\mathcal D_d$ (defined by \eqref{aaeq:barrier}) of Lemma~\ref{cr:cone}.

\begin{lemma}\label{lem:barrier}
Assume that $Z^\pm\in[0,\infty)^d$ are random vectors satisfying
$\mathbb E\Psi(Z^-)\le\mathbb E\Psi(Z^+)$ for every $\Psi\in\mathcal D_d$,
and let $M^\pm:=\sum_i Z_i^\pm$.
Assume $\E(M^+)=\E(M^-)$ and $\E[(M^+)^2]+\E[(M^-)^2]<\infty$, and write
$D:=\E[(M^+)^2]-\E[(M^-)^2]$. Then, for every $H_0:[0,\infty)^d\to\R$
with $\norm{H_0}_\infty\le1$ and $\Lip_{\ell^1}(H_0)\le1$,
\begin{equation}\label{eq:barrier}
 |\E H_0(Z^+)-\E H_0(Z^-)|
 \le C\min\{1,\sqrt{dD}\}.
\end{equation}
Here $C$ is a universal constant and $
\operatorname{Lip}_{\ell^1}(H_0)
:=
\sup_{z\neq z'}
\frac{|H_0(z)-H_0(z')|}
{\|z-z'\|_{\ell^1}}$, with $\|z\|_{\ell^1}:=\sum_{i=1}^d|z_i|$.
\end{lemma}
\begin{proof}
\emph{Step 1.}
Write
$\Delta\E G
:=\E G(Z^+)-\E G(Z^-)$ and $m(z):=\sum_{i=1}^d z_i$.
For $z\in\R^d$, set
$\widetilde H_0(z):=H_0(z_+)$
and $z_+:=(z_1^+,\ldots,z_d^+)$.
Observe that
\begin{equation}\label{a7.1}
 \|\widetilde H_0\|_\infty\le \|H_0\|_\infty\le1,
 \qquad
 |\widetilde H_0(z)-\widetilde H_0(z')|
=|H_0(z_+)-H_0(z'_+)|
 \le \|z-z'\|_{\ell^1}.
\end{equation}
Choose a function $0\le \rho\in C_c^\infty((-1,1))$
satisfying $\int_{\mathbb R}\rho(s)\,\d s=1$.
For $0<\eta\le1$ and $y=(y_1,\ldots,y_d)\in\mathbb R^d$, define
$\rho_\eta(y)
 :=\prod_{i=1}^d
 \frac1\eta\,\rho\!\left(\frac{y_i}{\eta}\right)$.
Then
\[
0\le\rho_\eta\in C_c^\infty(\mathbb R^d),\qquad
 \int_{\mathbb R^d}\rho_\eta(y)\,\d y=1,
 \qquad
 \operatorname{supp}\rho_\eta\subset[-\eta,\eta]^d.
\]
Put
$H:=\rho_\eta*\widetilde H_0$. Then by \eqref{a7.1},
\begin{equation}\label{a7.4}
 H\in C_b^\infty(\R^d),\qquad
 \|H\|_\infty\le1,\qquad
 \sup_{z\in[0,\infty)^d}
|H(z)-H_0(z)| \le d\eta,
\end{equation}
and, for a universal $C_0$,
\begin{equation}\label{a7.2}
 \|\partial_iH\|_\infty\le1,\qquad
 \|\partial_{ij}H\|_\infty
 \le C_0\eta^{-1}.
\end{equation}
Indeed, the first-derivative bound follows from the Lipschitz
property, while
\[
 \partial_{ij}H
 =(\partial_j\rho_\eta)*(\partial_i\widetilde H_0),
 \qquad
 \|\partial_i\widetilde H_0\|_\infty\le1,
 \qquad
 \|\partial_j\rho_\eta\|_{L^1(\R^d)}\le C_0\eta^{-1}.
\]
Here, derivatives of $\widetilde H_0$ are understood as weak derivatives.

\emph{Step 2.}
Set $a:=C_0\eta^{-1}+3$. For $0<\delta\le1$, define
\[
 F_\delta^\pm(z)
 :=\e^{-\delta m(z)}\bigl(a\delta^{-2}\pm H(z)\bigr),
 \qquad z\in[0,\infty)^d.
\]
Since $a\delta^{-2}\ge1\ge\|H\|_\infty$,
$F_\delta^\pm\ge0$.
By \eqref{a7.2},
\[
 |\partial_iH-\delta H|\le1+\delta\le2
 \le\frac a\delta,~
 \partial_{ij}F_\delta^\pm
 =e^{-\delta m}
 \left[a\pm\bigl(
 \partial_{ij}H-\delta\partial_iH
 -\delta\partial_jH+\delta^2H\bigr)\right]\ge0.
\]
It follows that
\[
 \partial_iF_\delta^\pm
 =e^{-\delta m}
 \left[-\frac a\delta
       \pm(\partial_iH-\delta H)\right]\le0.
\]
Thus $F_\delta^\pm\in\mathcal D_d$. Moreover,
$\Delta\E F_\delta^\pm\ge0$ by the assumptions of this lemma,
hence by definition of $ F_\delta^\pm$,
\begin{equation}\label{a7.3}
 -a\delta^{-2}\Delta\E \e^{-\delta m(Z)}
 \le \Delta\E\!\left[\e^{-\delta m(Z)}H(Z)\right]
 \le a\delta^{-2}\Delta\E \e^{-\delta m(Z)}.
\end{equation}
In particular, since
$G_\delta(z):=\e^{-\delta m(z)}$
satisfies
$\partial_iG_\delta(z)
 =-\delta e^{-\delta m(z)}\le0$
and
$\partial_{ij}G_\delta(z)
 =\delta^2e^{-\delta m(z)}\ge0$,
we have $G_\delta\in\mathcal D_d$. Hence
$0\le
 \Delta\E[\e^{-\delta m(Z)}]$.

\emph{Step 3.}
For every $r\ge0$,
\[
 0\le
 \frac{\e^{-\delta r}-1+\delta r}{\delta^2}
 \le\frac{r^2}{2},~\delta>0,
 \qquad
 \lim_{\delta\downarrow0}
 \frac{\e^{-\delta r}-1+\delta r}{\delta^2}
 =\frac{r^2}{2}.
\]
Using $\E M^+=\E M^-$ and dominated convergence,
\[
 \lim_{\delta\downarrow0}
 \delta^{-2}\Delta\E \e^{-\delta M}
 =\frac12\left(\E[(M^+)^2]-\E[(M^-)^2]\right)
 =:\frac D2.
\]
Consequently, $D\ge0$ by the assertion of Step 2, and
\[
 \left|\Delta\E H(Z)\right|
 =\lim_{\delta\downarrow0}
 \left|\Delta\E[\e^{-\delta M}H(Z)]\right|
\le a\lim_{\delta\downarrow0}\delta^{-2}\Delta\E \e^{-\delta M}
 \le\frac{aD}{2}
\]
by \eqref{a7.3}.
It thus follows from \eqref{a7.4} that
\[
 \begin{aligned}
 \left|\Delta\E H_0(Z)\right|
 &\le
 \left|\Delta\E H(Z)\right|
 +\E|H_0(Z^+)-H(Z^+)|
 +\E|H_0(Z^-)-H(Z^-)|\\
 &\le \frac{aD}{2}+2d\eta
 \le C\left(\eta^{-1} D+d\eta\right)
 \end{aligned}
\]
for some constant $C>0$.
If $0<dD\le1$, choose $\eta=\sqrt{d^{-1}D}$ to obtain
$|\Delta\E H_0(Z)|\le C\sqrt{dD}$.
If $D=0$, let $\eta\downarrow0$; if $dD>1$, use
\[
 |\Delta\E H_0(Z)|
\le|\E H_0(Z^+)|
+|\E H_0(Z^-)|\le2.
\]
Combining the cases proves \eqref{eq:barrier}.
\end{proof}

For a fixed $\lambda>0$, set
\[
 W_\lambda(v):=\int_\R\e^{\lambda|x|}v(x)\,\d x,
 \qquad \Phi_\lambda(v):=1+W_\lambda(v).
\]
Define
\[
 E_\lambda:=\{v\in C_b(\R)_+\cap L^1(\R):\Phi_\lambda(v)<\infty\}.
\]
Then $\Cc\subset E_\lambda$.

\begin{proof}[Proof of Proposition~\ref{red:shorttime}]
\emph{Step 1.}
Fix $v\in E_\lambda$ and $0<h\le1/2$.
For $K\ge1$ and $0<\eta\le1$, divide $[-K,K]$
into $J=\lceil2K/\eta\rceil$ intervals $I_i$ of equal length
$\delta=2K/J\le\eta$.
For each cell $I_i$, define $(R_Jg)(x):=
|I_i|^{-1}\int_{I_i}g(y)\,\d y$ for $x\in I_i$,
and set $(R_Jg)(x):=0$ for $x\notin[-K,K]$.
Put $w(x):=\e^{\lambda|x|}$ and
$m:=\|v\|_1$. By \eqref{plr:pointwise-mean} and
$S_sw(y)\le 2\e^{\lambda^2s/2}w(y)$, we have
\begin{equation}\label{red:weight-bound}
 \E W_\lambda(u_s)=\int_\R v(y)S_sw(y)\,\d y
 \le 2\e^{\lambda^2s/2}W_\lambda(v),\qquad s\ge0 .
\end{equation}
By \eqref{red:weight-bound} and the inequality
$1\le \e^{-\lambda K}\e^{\lambda|x|}$ for $|x|>K$,
we have
\begin{equation}\label{red:weight-boundbb}
\E\int_{|x|>K}u_h(x)\,\d x
\le \e^{-\lambda K}
\E\int_{\mathbb R}\e^{\lambda|x|}u_h(x)\,\d x
=\e^{-\lambda K}\E W_\lambda(u_h)
\le 2\e^{\lambda^2h/2-\lambda K}W_\lambda(v).
\end{equation}
Since $(R_Jg)(x)=0$ for $x\notin[-K,K]$, then \eqref{red:weight-boundbb}
implies
\begin{equation}\label{red:weight-boundcc}
{\E}\int_{|x|>K}|u_h-R_Ju_h|\,\mathrm dx
=
{\E}\int_{|x|>K}u_h(x)\,\mathrm dx
\le 2\e^{\lambda^2h/2-\lambda K}W_\lambda(v).
\end{equation}
On $[-K,K]$ write $u_h=S_hv+J_h$, where $J_h$ is the stochastic integral in \eqref{cr:mild}.
Observe that
\begin{equation}\label{red:weight-bounddd}
\int_{-K}^K
|S_hv(x)-R_J(S_hv)(x)|\,\d x
=\|S_hv-\Pi_\delta S_hv\|_{L^1([-K,K])}
\le \delta\|(S_hv)'\|_1
\le \sqrt{\frac{2}{\pi}}\frac{m\delta}{\sqrt h},
\end{equation}
where $(\Pi_\delta f)(x)
:=\frac{1}{\delta}\int_{I_i}f(z)\,\d z$ for $x\in I_i$.
For $g(x)=p_r(x-y)$, $0<r\le1$,
\[
\int_{I_i}|g(x)-\bar g_i|^2\,\d x
\le
\min\left\{
\int_{I_i}|g(x)|^2\,\d x,\,
\delta^2\int_{I_i}|g'(x)|^2\,\d x
\right\},
\qquad
\bar g_i:=\frac1\delta\int_{I_i}g(z)\,\d z.
\]
Then  for $x,y\in I_i$,
$\e^{-\lambda\delta}
\le \frac{w(x)}{w(y)}
\le \e^{\lambda\delta}$.
Summing and using
$\int_\R w(x)|p_r^{(j)}(x)|^2\,\d x\le C_\lambda r^{-j-1/2}$
for $j=0,1$ gives
\[
 \int_{-K}^K w(x)|g(x)-(R_Jg)(x)|^2\,\d x
 \le C_\lambda w(y)(r^{-1/2}\wedge\delta^2r^{-3/2}).
\]
By stochastic Fubini, the cell-average operator $R_J$
can be moved inside the stochastic integral in
\eqref{cr:mild}. The It\^o isometry, together with
$q(y,u_s(y))\le\overline G u_s(y)$ and
\eqref{red:weight-bound}, gives
\begin{equation}\label{aared:weight-boundcc}
\begin{aligned}
&\E\int_{-K}^K w(x)
|J_h(x)-(R_JJ_h)(x)|^2\,\d x\\
&\le C_\lambda W_\lambda(v)
\int_0^h
\sup_{y\in\mathbb R}
\frac{1}{w(y)}
 {\int_{-K}^K}w(x)
\left|p_r(x-y)-(R_Jp_r(\cdot-y))(x)\right|^2
\,\d x\,\d r\\
&\le C_\lambda W_\lambda(v)
\int_0^h
\left(r^{-1/2}\wedge\delta^2r^{-3/2}\right)\,\d r
\le C_\lambda W_\lambda(v)\delta.
\end{aligned}
\end{equation}
By Cauchy--Schwarz and Jensen's inequalities and \eqref{aared:weight-boundcc},
we obtain
\begin{equation}\label{red:weight-bounff}
\begin{aligned}
&\E\int_{-K}^K
|J_h(x)-(R_JJ_h)(x)|\,\d x\\
\le&
\left(\int_{-K}^K w(x)^{-1}\,\d x\right)^{1/2}
\left(
\E\int_{-K}^K
w(x)|J_h(x)-(R_JJ_h)(x)|^2\,\d x
\right)^{1/2}\\
\le&
\sqrt{\frac2\lambda}
\left(C_\lambda W_\lambda(v)\delta\right)^{1/2}
\le C_\lambda\sqrt{\delta W_\lambda(v)}.
\end{aligned}
\end{equation}
Combining \eqref{red:weight-bounff} with
\eqref{red:weight-boundcc}
and
\eqref{red:weight-bounddd} we get
\begin{equation}\label{eq:reconstruction}
\begin{aligned}
{\E}\|u_h-R_Ju_h\|_1
&\le
\int_{-K}^K|S_hv(x)-R_J(S_hv)(x)|\,\d x
+
{\E}\int_{-K}^K|J_h(x)-(R_JJ_h)(x)|\,\d x \\
&+
{\E}\int_{|x|>K}|u_h-R_Ju_h|\,\mathrm dx \\
& \le \sqrt{2/\pi}\,\frac{m\delta}{\sqrt h}
   + C_\lambda\sqrt{\delta W_\lambda(v)}
   + 2\e^{\lambda^2h/2-\lambda K} W_\lambda(v).
\end{aligned}
\end{equation}

\emph{Step 2.}
We use the cell masses to estimate the difference of the two semigroups. We claim that
\begin{equation}\label{red:one-step}
 \sup_{F\in\bar{\mathcal B}_1}|P_h^+F(v)-P_h^-F(v)|
                  \le C_\lambda h^2\Phi_\lambda(v),
\end{equation}
where
\[
\bar{\mathcal B}_1:=
\left\{
F:L^1(\mathbb R)_+\to\mathbb R:
\|F\|_\infty\le1,\quad
\operatorname{Lip}_{L^1(\R)}(F)\le1
\right\}.
\]
The constant $C_\lambda$ is independent of $v$ and $h$.
Every $F\in\mathcal B_1$ has a unique extension to $L^1(\mathbb R)_+$
with the same uniform and Lipschitz bounds, since
$C_b(\mathbb R)_+\cap L^1(\mathbb R)$ is dense there. It therefore
suffices to prove the estimate for $\bar{\mathcal B}_1$.
Fix $F\in\bar{\mathcal B}_1$.
For $z\in[0,\infty)^{J+1}$ define
\[
 \mathcal R_Jz:=\sum_{i=1}^J\frac{z_i}{|I_i|}\mathbf1_{I_i},
 \qquad H_0(z):=F(\mathcal R_Jz).
\]
Then $\|H_0\|_\infty\le1$ and
$|H_0(z)-H_0(\tilde z)|\le\|\mathcal R_Jz-\mathcal R_J\tilde z\|_1
\le\|z-\tilde z\|_{\ell^1}$. The last coordinate records the exterior
mass and does not enter the reconstruction.

Define
\[
 Z^\pm:=
 \Big(
 \int_{I_1}u_h^\pm(x)\,\d x,\ldots,
 \int_{I_J}u_h^\pm(x)\,\d x,
 \int_{\R\setminus[-K,K]}u_h^\pm(x)\,\d x
 \Big)\in\R_+^{J+1}.
\]
Then $\sum_{i=1}^{J}Z_i^\pm+Z_{J+1}^\pm=\int_\R u_h^\pm(x)\,\d x$.
\eqref{plr:pointwise-mean} implies
$\mathbb E_v^+[\|u_h^+\|_1]=\mathbb E_v^-[\|u_h^-\|_1]=\|v\|_1$.
Applying Lemma~\ref{cr:cone} to the cell indicators and the exterior
indicator gives the order required in Lemma~\ref{lem:barrier}.

Thus, applying Lemma~\ref{lem:barrier} with
$d=J+1$, $H_0(z)=F(\mathcal R_J z)$ and $D=D_h(v)$,
where $D_h(v)$
is defined in \eqref{cr:Ddef},
we obtain
\[|
 \E_v^+F(R_Ju_h^+)-\E_v^-F(R_Ju_h^-)|\le C\sqrt{(J+1)D_h(v)}.
\]
Thus
\begin{equation}\label{aaeq:reconstruction}
|P_h^+F(v)-P_h^-F(v)|
\le \mathbb E_v^+\|u_h^+-R_Ju_h^+\|_1
 +\mathbb E_v^-\|u_h^--R_Ju_h^-\|_1
 +C\sqrt{(J+1)D_h(v)}.
\end{equation}
Choose $\eta=h^4$ and $K=1+\frac4\lambda\log(1/h)$.
Then $J+1\le 2+2K/\eta$.
By \eqref{eq:gap} in Proposition~\ref{prop:gap},
$C\sqrt{(J+1)D_h(v)}
\le \hat{C}_\lambda h^2(1+\|v\|_1)$
for some constant $\hat{C}_\lambda>0$.
Since $\delta\le h^4$ and $\e^{-\lambda K}\le h^4$, the
right-hand side of \eqref{eq:reconstruction} is at most
$C_\lambda h^2\Phi_\lambda(v)$. Substitution into
\eqref{aaeq:reconstruction} gives \eqref{red:one-step}.

\emph{Step 3.}
In this step we use \eqref{red:one-step} to verify \condCthree{}.
Fix $T>0$ and $v\in\Cc$, and take $\lambda=1$. Then
\eqref{red:weight-bound} implies
\[
 \mathbb E[W_1(u_s^+)]\le 2e^{T/2}W_1(v)<\infty,
 \qquad 0\le s\le T,
\]
so $u_s^+\in E_1$ almost surely.
Applying \eqref{red:one-step} at $u_s^+$ and using
\eqref{red:weight-bound}, we obtain
\[
\begin{aligned}
\sup_{F\in\bar{\mathcal B}_1}
\mathbb E\left[\left|(P_h^+-P_h^-)F(u_s^+)\right|\right]
\le C_1h^2\mathbb E[\Phi_1(u_s^+)]
=C_1h^2P_s^+\Phi_1(v)\le C_{T,v}h^2
\end{aligned}
\]
for all $0\le s\le T$ and $0<h\le1/2$,
where $C_{T,v}\ge0$.
Restricting to the Lipschitz extensions of functions in $\mathcal B_1$ gives \condCthree{}.
\end{proof}

\begin{proof}[Proof of Theorem~\ref{thm:global-wellposed}]
Fix $u_0\in C_b(\R)_+\cap L^1(\R)$. By
Proposition~\ref{red:extremal}, there exist weak extremal solutions
$u^-$ and $u^+$ to \eqref{eq:spde} with
$u_0^-=u_0^+=u_0$,
and \condCone{} and \condCtwo{} hold.
Proposition~\ref{red:shorttime} verifies \condCthree{}.
Theorem~\ref{thm:criterion} therefore gives uniqueness for this initial
value, which proves uniqueness among weak solutions defined on
$[0,\infty)$.

It remains to extend this uniqueness to weak solutions of \eqref{eq:spde}
defined only on $[0,T]$, for a fixed $T>0$.
Let $u$ be any weak solution of \eqref{eq:spde} on $[0,T]$ with
initial density $u_0$. Fix $H=H_{\boldsymbol t,\boldsymbol\phi}$ as in
\eqref{red:laplace}, with $0\le t_1<\cdots<t_k\le T$ and
$\phi_j\in C_c^\infty(\R)_+$.
If $t_1=0$, the corresponding factor is deterministic
and can be taken out of the expectation. Thus we may
assume $t_1>0$.
For the reference solutions $u^{n,\pm}$ with
coefficients $q_n^\pm$ in \eqref{cr:reference-order},
Theorem~\ref{fd:comparison} gives, for every fixed $n$,
\[
 \E[H(u)]\ge
 \E[H(u^{n,-})]-\varepsilon_{n,A,R},
 \qquad
 \E[H(u)]\le
 \E[H(u^{n,+})]+\varepsilon_{n,A,R},
\]
where $\lim_{A,R\to\infty}\varepsilon_{n,A,R}=0$.
Therefore,
\[
 \E[H(u^{n,-})]
 \le \E[H(u)]
 \le \E[H(u^{n,+})].
\]
By \eqref{cr:canonical-approx}, $u^{n,\sigma}\Rightarrow u^\sigma$
in $C([0,T],L^1(\R))$ for each sign $\sigma$. Bounded continuity of $H$ gives
\begin{equation}\label{aaeq:reconstructionaa}
 \E[H_{\boldsymbol t,\boldsymbol\phi}(u^-)]
 \le \E[H_{\boldsymbol t,\boldsymbol\phi}(u)]
 \le \E[H_{\boldsymbol t,\boldsymbol\phi}(u^+)].
\end{equation}
Uniqueness on $[0,\infty)$ gives $\mathcal L(u^-)=\mathcal L(u^+)$,
so \eqref{aaeq:reconstructionaa} yields
\[
 \E[H_{\boldsymbol t,\boldsymbol\phi}(u^-)]
 =\E[H_{\boldsymbol t,\boldsymbol\phi}(u)]
 =\E[H_{\boldsymbol t,\boldsymbol\phi}(u^+)]
\]
for every joint Laplace functional
$H=H_{\boldsymbol t,\boldsymbol\phi}$ with observation times
in $[0,T]$. These functionals determine all finite-dimensional
distributions of the associated measure-valued process $(u_t(x)\,\d x)_{0\le t\le T}$. Since these processes
have continuous paths in $\MF$, their laws on
$C([0,T],\MF)$ are uniquely determined by these distributions.
This proves uniqueness in law on $[0,T]$.
\end{proof}
\endgroup

\begin{appendices}
\section{Regularity and auxiliary constructions}\label{sec:auxiliary}

\subsection{Discrete heat kernels and spatial averaging}\label{plk:heat}
We prove Lemma~\ref{plk:smoothing} using the discrete mild decomposition.

For $p=1,2$, let $\ell_{h_N}^p$ be the space of functions on $h_N\mathbb Z$
with finite norm $\norm f_{p,h_N}:=(h_N\sum_{i\in\mathbb Z}|f(x_i)|^p)^{1/p}$,
where $x_i=ih_N$. On the cells $C_i^{h_N}=[x_i-h_N/2,x_i+h_N/2)$, set
\[
 (\mathsf I_{h_N}f)(x):=f(x_i)\quad(x\in C_i^{h_N}).
\]
Thus $\mathsf I_{h_N}$ is an isometry from $\ell_{h_N}^2$ into $L^2(\R)$.
In this subsection $\|\cdot\|_2$ denotes the norm in $L^2(\R)$.
For $f\in L^2(\R)$, define the cell averages
\[
 (\mathsf Q_{h_N}f)(x_i):=h_N^{-1}\int_{C_i^{h_N}}f(x)\,\d x.
\]
The operators $\mathsf Q_{h_N}$ and $\mathsf I_{h_N}\mathsf Q_{h_N}$ are contractions;
the latter is the orthogonal projection onto the functions constant on
the cells $C_i^{h_N}$.

We use $U^N(t)$ for the grid function with values $U_i^N(t)$;
its reconstruction is the field $U^N(t,x)$ defined in
\eqref{pl:fields}. In particular, an operator on $\ell_{h_N}^2$
acts on the grid function. Lemma~\ref{plp:mass} gives
\begin{equation}\label{plk:mass-input}
 \E X_t^N(1)=X_0^N(1)\le\norm{u_0}_1,
 \qquad t\ge0.
\end{equation}
The following estimates use only the bound $0\le G\le \overline{G}$.

\subsubsection*{Fourier normalization and heat-kernel estimates}

Let
\[
 (\mathrm A_{h_N}f)(x_i):=
 \frac{f(x_i+h_N)+f(x_i-h_N)-2f(x_i)}{2h_N^2},
 \qquad
 (\nabla_{h_N} f)(x_i):=\frac{f(x_i+h_N)-f(x_i)}{h_N}.
\]
The semigroup generated by the bounded operator $\mathrm A_{h_N}$ on
$\ell_{h_N}^2$ is denoted by $\mathsf S_{h_N}(t)$.
Its kernel relative to $h_N$ times counting measure is
\[
 p_{h_N}(t,x_i):=h_N^{-1}\Pp_0(Y_t=x_i),
 \qquad
 (\mathsf S_{h_N}(t)f)(x_i)
   =h_N\sum_jp_{h_N}(t,x_i-x_j)f(x_j),
\]
where $Y$ is the nearest-neighbour walk with generator $\mathrm A_{h_N}$.
In particular, $p_{h_N}(0,x_i)=h_N^{-1}\mathbf1_{\{i=0\}}$.

For $f\in\ell_{h_N}^1\cap\ell_{h_N}^2$ use the Fourier transform
\[
 \widehat f_{h_N}(\xi):=h_N\sum_{j\in\mathbb Z}f(x_j)\e^{-\mathrm i\xi x_j},
 \qquad \xi\in\mathcal B_{h_N}:=[-\pi/h_N,\pi/h_N].
\]
It extends to an isometry from $\ell_{h_N}^2$ into
$L^2(\mathcal B_{h_N},\d\xi/(2\pi))$. The inverse and Parseval formulas are
\begin{equation}\label{plk:fourier}
 f(x_j)=\frac1{2\pi}\int_{\mathcal B_{h_N}}
                \widehat f_{h_N}(\xi)\e^{\mathrm i\xi x_j}\,\d\xi,
 \qquad
 \norm f_{2,h_N}^2=\frac1{2\pi}\int_{\mathcal B_{h_N}}
                         |\widehat f_{h_N}(\xi)|^2\,\d\xi.
\end{equation}
For general $\ell_{h_N}^2$ functions the inverse is understood in $\ell_{h_N}^2$;
point evaluation is continuous in that space for fixed $h_N$.
Define
\begin{equation}\label{plk:symbol}
 a_{h_N}(\xi):=\frac{1-\cos(h_N\xi)}{h_N^2}.
\end{equation}
Then
\[
 \widehat{\mathrm A_{h_N}f}_{h_N}=-a_{h_N}\widehat f_{h_N},\qquad
 \widehat{p_{h_N}(t)}_{h_N}=\e^{-ta_{h_N}},\qquad
 \widehat{\nabla_{h_N} f}_{h_N}(\xi)
       =\frac{\e^{\mathrm ih_N\xi}-1}{h_N}\widehat f_{h_N}(\xi).
\]
The squared modulus of the last multiplier is $2a_{h_N}(\xi)$.
The elementary sine bounds on $[-\pi/2,\pi/2]$ give
\begin{equation}\label{plk:symbol-comparison}
 \frac{2}{\pi^2}\xi^2\le a_{h_N}(\xi)\le\frac12\xi^2,
 \qquad \xi\in\mathcal B_{h_N}.
\end{equation}

\begin{lemma}\label{plk:kernel}
There is a numerical constant $C$ such that, for every positive lattice spacing
$h_N$, every $t>0$, $\delta\ge0$, and $a\in h_N\mathbb Z$,
\begin{align}
 \norm{p_{h_N}(t)}_{2,h_N}^2
   &\le \min\{h_N^{-1},Ct^{-1/2}\},                         \notag\\
 \int_0^t\norm{p_{h_N}(s)}_{2,h_N}^2\,\d s
   &\le C\sqrt t,                                      \label{plk:k0}\\
 \int_0^t\norm{\nabla_{h_N}p_{h_N}(s)}_{2,h_N}^2\,\d s
   &=h_N^{-1}-\norm{p_{h_N}(t)}_{2,h_N}^2
   \le h_N^{-1},                                         \label{plk:energy}\\
 \int_0^t\norm{p_{h_N}(s,\cdot+a)-p_{h_N}(s)}_{2,h_N}^2\,\d s
   &\le C|a|,                                          \label{plk:kspace}\\
 \int_0^t\norm{p_{h_N}(s+\delta)-p_{h_N}(s)}_{2,h_N}^2\,\d s
 +\int_0^\delta\norm{p_{h_N}(s)}_{2,h_N}^2\,\d s
   &\le C\sqrt\delta.                                   \label{plk:ktime}
\end{align}
The constants are independent of the lattice spacing.
\end{lemma}

\begin{proof}
By \eqref{plk:fourier} and \eqref{plk:symbol-comparison},
\[
 \norm{p_{h_N}(t)}_{2,h_N}^2
   =\frac1{2\pi}\int_{\mathcal B_{h_N}}\e^{-2ta_{h_N}(\xi)}\,\d\xi
   \le \min\left\{\frac1{h_N},\,
       \frac1{2\pi}\int_\R \e^{-4t\xi^2/\pi^2}\,\d\xi\right\}.
\]
Integration of the $Ct^{-1/2}$ bound proves \eqref{plk:k0}.
The identity
\[
 -\frac{\d}{\d s}\norm{p_{h_N}(s)}_{2,h_N}^2
   =\frac1{2\pi}\int_{\mathcal B_{h_N}}
                       2a_{h_N}(\xi)\e^{-2sa_{h_N}(\xi)}\,\d\xi
   =\norm{\nabla_{h_N}p_{h_N}(s)}_{2,h_N}^2
\]
is valid also at $s=0$ for each fixed $h_N$. Since
$\norm{p_{h_N}(0)}_{2,h_N}^2=h_N^{-1}$, it gives \eqref{plk:energy}.

For $a\ne0$, Parseval and Tonelli give
\[
 \begin{split}
 &\int_0^t\norm{p_{h_N}(s,\cdot+a)-p_{h_N}(s)}_{2,h_N}^2\,\d s\\
 &\quad=\frac1{2\pi}\int_{\mathcal B_{h_N}}
       |\e^{\mathrm ia\xi}-1|^2
       \frac{1-\e^{-2ta_{h_N}(\xi)}}{2a_{h_N}(\xi)}\,\d\xi\\
 &\quad\le C\int_\R
             \frac{\min\{a^2\xi^2,4\}}{\xi^2}\,\d\xi
       \le C|a|.
 \end{split}
\]
At $\xi=0$ the ratios are defined by continuity.
The case $a=0$ is immediate.

For the time estimate, the first term on the left side of
\eqref{plk:ktime} is at most
\[
 \frac1{2\pi}\int_{\mathcal B_{h_N}}
             \frac{(1-\e^{-\delta a_{h_N}(\xi)})^2}{2a_{h_N}(\xi)}\,\d\xi
 \le \frac1{2\pi}\int_{\mathcal B_{h_N}}
             \frac{1-\e^{-2\delta a_{h_N}(\xi)}}{2a_{h_N}(\xi)}\,\d\xi
 =\int_0^\delta\norm{p_{h_N}(s)}_{2,h_N}^2\,\d s.
\]
Here $(1-\e^{-z})^2\le1-\e^{-2z}$ for $z\ge0$.
Apply \eqref{plk:k0} to the two terms.
\end{proof}

We also record the exact relation between grid translations and
translations of the step reconstruction.
For $a\ge0$ write $a=(k+\theta)h_N$ with $k\in\mathbb Z_+$ and
$0\le\theta<1$. Direct integration over the cells gives
\begin{equation}\label{plk:step-translation}
 \begin{split}
 \norm{(\mathsf I_{h_N}f)(\cdot+a)-\mathsf I_{h_N}f}_2^2
   ={}&(1-\theta)\norm{f(\cdot+kh_N)-f}_{2,h_N}^2\\
      &+\theta\norm{f(\cdot+(k+1)h_N)-f}_{2,h_N}^2 .
 \end{split}
\end{equation}
The identity first follows for finitely supported $f$ and then for
all $f\in\ell_{h_N}^2$ by approximation.
The norm of the translation difference is even in $a$.
Thus an estimate $C|a|$ on grid shifts passes to all real shifts
with the same constant. In particular, no residual error of order
$h_N$ is needed for translations shorter than one cell.

\subsubsection*{The mild decomposition}

Let $B_i^N$ be $1/N$ times the compensated birth count minus
$1/N$ times the compensated death count at $x_i$.
For $\epsilon\in\{-1,1\}$, let $R_{i,\epsilon}^N$ be $1/N$
times the compensated jump count from $x_i$ to $x_i+\epsilon h_N$.
These martingales are pairwise orthogonal, and
\begin{align}
 \d\langle B_i^N\rangle_s
    &=h_NU_i^N(s)G(x_i,U_i^N(s))\,\d s,                    \label{plk:bracket-b}\\
 \d\langle R_{i,\epsilon}^N\rangle_s
    &=\frac{U_i^N(s)}{2Nh_N}\,\d s.                       \label{plk:bracket-r}
\end{align}
Values at jump times in the integrands mean the predictable
left limits; the distinction is immaterial in the displayed
Lebesgue-time integrals.
The orthogonality follows from the independent Poisson drivers
and the absence of simultaneous jumps, and persists although
their intensities depend on the current state.

Define the stochastic convolutions from branching and spatial motion,
respectively, by
\begin{align}
 J_t^{N,\mathrm{br}}(x_i)
  &:=\sum_j\int_0^t p_{h_N}(t-s,x_i-x_j)\,\d B_j^N(s),
                                                               \label{plk:jbr}\\
 J_t^{N,\mathrm{mov}}(x_i)
  &:=\sum_{j,\epsilon}\int_0^t
       \bigl[p_{h_N}(t-s,x_i-x_j-\epsilon h_N)
                     -p_{h_N}(t-s,x_i-x_j)\bigr]\,
                              \d R_{j,\epsilon}^N(s).
                                                               \label{plk:jmov}
\end{align}
For fixed $N$ these integrals are well-defined in $\ell_{h_N}^2$.
For example, the expected trace of the instantaneous covariance
of the density branching martingale is at most $\overline{G}X_0^N(1)/h_N$.
For spatial motion it is $2X_0^N(1)/(Nh_N^3)$.
Both are finite, and integration over a bounded time interval is
finite by \eqref{plk:mass-input}.
For each fixed $t$, the martingale isometry and the $\ell_{h_N}^2$
contraction of $\mathsf S_{h_N}(t-s)$ give convergence of both sums in
$L^2(\Omega;\ell_{h_N}^2)$.

The particle jumps give the density equation
\[
 \begin{split}
 \d U_i^N(t)
 &= (\mathrm A_{h_N}U^N(t))(x_i)\,\d t+h_N^{-1}\d B_i^N(t)\\
 &\quad+h_N^{-1}\bigl[\d R_{i-1,1}^N(t)+\d R_{i+1,-1}^N(t)
                  -\d R_{i,1}^N(t)-\d R_{i,-1}^N(t)\bigr].
 \end{split}
\]
The last line records arrivals at $x_i$ minus departures from $x_i$.
For each fixed $N$, the drift $\mathrm A_{h_N}$ is bounded on $\ell_{h_N}^2$.
Variation of constants, first for the finite sums of stochastic
integrals and then by the Hilbert space isometry, gives
\begin{equation}\label{plk:mild}
 U^N(t)=\mathsf S_{h_N}(t)U^N(0)
                 +J_t^{N,\mathrm{br}}+J_t^{N,\mathrm{mov}}.
\end{equation}

\begin{lemma}\label{plk:convolutions}
Let $t\ge0$ and $a\in\R$. Then
\begin{align}
 \E\norm{J_t^{N,\mathrm{br}}}_{2,h_N}^2
       &\le C\overline{G}X_0^N(1)\sqrt t,                              \label{plk:br-size}\\
 \E\norm{(\mathsf I_{h_N}J_t^{N,\mathrm{br}})(\cdot+a)
                  -\mathsf I_{h_N}J_t^{N,\mathrm{br}}}_2^2
       &\le C\overline{G}X_0^N(1)|a|,                                 \label{plk:br-space}\\
 \E\norm{J_t^{N,\mathrm{mov}}}_{2,h_N}^2
       &\le\frac{X_0^N(1)}{Nh_N}.                            \label{plk:mov-size}
\end{align}
In particular, for every $T<\infty$,
\begin{equation}\label{plk:mov-l2}
 \E\int_0^T\norm{\mathsf I_{h_N}J_t^{N,\mathrm{mov}}}_2^2\,\d t
       \le\frac{TX_0^N(1)}{Nh_N}\longrightarrow0.
\end{equation}
The constants in the first two bounds are numerical apart
from the displayed factors $\overline{G}$ and $X_0^N(1)$.
\end{lemma}

\begin{proof}
Orthogonality, the stochastic isometry and Tonelli give
\[
 \begin{split}
 \E\norm{J_t^{N,\mathrm{br}}}_{2,h_N}^2
 &=\int_0^t\sum_jh_N\,\E\bigl[U_j^N(s)G(x_j,U_j^N(s))\bigr]\,
                   \norm{p_{h_N}(t-s)}_{2,h_N}^2\,\d s\\
 &\le \overline{G}X_0^N(1)\int_0^t\norm{p_{h_N}(r)}_{2,h_N}^2\,\d r.
 \end{split}
\]
This proves \eqref{plk:br-size}.
Replacing the kernel by its grid translation difference and
using \eqref{plk:kspace} gives \eqref{plk:br-space} for
$a\in h_N\mathbb Z$. Formula \eqref{plk:step-translation} gives it
for every real $a$.

For $J^{N,\mathrm{mov}}$, translations preserve $\ell_{h_N}^2$ norms and the
two directions give equal norms. Consequently,
\[
 \begin{split}
 \E\norm{J_t^{N,\mathrm{mov}}}_{2,h_N}^2
 &=\int_0^t\sum_{j,\epsilon}
      \frac{\E U_j^N(s)}{2Nh_N}\,
      \norm{p_{h_N}(t-s,\cdot-\epsilon h_N)-p_{h_N}(t-s)}_{2,h_N}^2\,\d s\\
 &=\frac{X_0^N(1)}{Nh_N^2}\int_0^t
                    \norm{p_{h_N}(r,\cdot+h_N)-p_{h_N}(r)}_{2,h_N}^2\,\d r\\
 &=\frac{X_0^N(1)}{N}\int_0^t
                              \norm{\nabla_{h_N}p_{h_N}(r)}_{2,h_N}^2\,\d r
 \le\frac{X_0^N(1)}{Nh_N}.
 \end{split}
\]
Integrating over $t\in[0,T]$ proves \eqref{plk:mov-l2}.
Every interchange is justified by nonnegativity and the finite
bounds just obtained.
\end{proof}

\subsubsection*{The deterministic initial term}

The heat semigroup $(S_t)_{t\ge0}$ defined in
Subsection~\ref{sec:uniqueness-inputs} is contractive on $L^2(\R)$.

\begin{lemma}
\label{plk:deterministic}
Let $v\in L^2(\R)$ and $T<\infty$. Then
\begin{equation}\label{plk:semigroup-convergence}
 \sup_{0\le t\le T}
 \norm{\mathsf I_{h_N}\mathsf S_{h_N}(t)\mathsf Q_{h_N}v-S_tv}_2
       \longrightarrow0
 \quad\hbox{as }h_N\to0.
\end{equation}
If the initial counts are given by \eqref{pl:initial} and
the scales satisfy \eqref{pl:scales}, then
\begin{equation}\label{plk:initial-convergence}
 \sup_{0\le t\le T}
 \norm{\mathsf I_{h_N}\mathsf S_{h_N}(t)U^N(0)-S_tu_0}_2
       \longrightarrow0.
\end{equation}
\end{lemma}

\begin{proof}
Write $h:=h_N$, $P_h:=\mathsf I_h\mathsf Q_h$, and let $\mu_{h,t}$ be
the law at time $t$ of the lattice walk started from zero. Since
$\mathsf I_h$ commutes with translations by multiples of $h$, the kernel
formula gives $\mathsf I_h\mathsf S_h(t)\mathsf Q_hv=\mu_{h,t}*P_hv$.
The Fourier transform of $\mu_{h,t}$ is $\e^{-ta_h(\xi)}$ for all
$\xi\in\R$, by periodicity and \eqref{plk:symbol}. Convolution with
$\mu_{h,t}$ is a contraction on $L^2(\R)$. Thus Plancherel's identity gives
\begin{equation}\label{plk:multiplier-error}
 \sup_{0\le t\le T}\norm{\mathsf I_h\mathsf S_h(t)\mathsf Q_hv-S_tv}_2
 \le \norm{P_hv-v}_2+
 \left(\frac{1}{2\pi}\int_\R |\widehat v(\xi)|^2
 \sup_{0\le t\le T}\big|\e^{-ta_h(\xi)}-\e^{-t\xi^2/2}\big|^2
 \,\d\xi\right)^{1/2}.
\end{equation}
By Jensen's inequality on each cell,
$\norm{P_hv-v}_2^2\le2\sup_{|z|\le h}\norm{v(\cdot+z)-v}_2^2$,
which tends to zero by continuity of translations in $L^2(\R)$.
For each $\xi$, $a_h(\xi)\to\xi^2/2$, so the multipliers converge
uniformly in $t\in[0,T]$. Dominated convergence in
\eqref{plk:multiplier-error} proves \eqref{plk:semigroup-convergence}.

For the rounded configuration,
\[
 0\le(\mathsf Q_{h_N}u_0)(x_i)-U_i^N(0)<\frac1{Nh_N}.
\]
If $\operatorname{supp}u_0\subset[-R_0,R_0]$ and $h_N\le1$,
the difference vanishes off cells contained in
$[-R_0-1,R_0+1]$. Therefore
\[
 \norm{U^N(0)-\mathsf Q_{h_N}u_0}_{2,h_N}
       \le\frac{\sqrt{2R_0+2}}{Nh_N}\longrightarrow0.
\]
Contraction of $\mathsf S_{h_N}(t)$ and
\eqref{plk:semigroup-convergence} prove
\eqref{plk:initial-convergence}, including $t=0$.
\end{proof}

\subsubsection*{Proof of Lemma~\ref{plk:smoothing}}

\begin{proof}
We first compare the cell density with its own spatial average,
then compare the averages of the cell density and empirical measure.
Write $\tau_af(x):=f(x-a)$ and set
\[
 D_t^N:=\mathsf I_{h_N}\mathsf S_{h_N}(t)U^N(0).
\]
By \eqref{plk:initial-convergence},
$\sup_{t\le T}\norm{D_t^N-S_tu_0}_2\to0$.
Since $S_t$ is a contraction and commutes with translations,
\begin{align*}
 \norm{\tau_aD_t^N-D_t^N}_2
 &\le2\norm{D_t^N-S_tu_0}_2
          +\norm{S_t(\tau_au_0-u_0)}_2\\
 &\le2\sup_{s\le T}\norm{D_s^N-S_su_0}_2
          +\norm{\tau_au_0-u_0}_2.
\end{align*}

For the other two terms in \eqref{plk:mild},
\eqref{plk:br-space} and \eqref{plk:mov-l2} give
\begin{align*}
 \E\int_0^T
 \norm{\tau_a\mathsf I_{h_N}J_t^{N,\mathrm{br}}
                  -\mathsf I_{h_N}J_t^{N,\mathrm{br}}}_2^2\,\d t
 &\le C\overline G\norm{u_0}_1T|a|,\\
 \E\int_0^T
 \norm{\tau_a\mathsf I_{h_N}J_t^{N,\mathrm{mov}}
                  -\mathsf I_{h_N}J_t^{N,\mathrm{mov}}}_2^2\,\d t
 &\le\frac{4T\norm{u_0}_1}{Nh_N}.
\end{align*}
Jensen's inequality gives
\[
 \norm{U^N(t,\cdot)-\rho_\varepsilon*U^N(t,\cdot)}_2^2
 \le\int_\R\rho_\varepsilon(a)
          \norm{U^N(t,\cdot)-\tau_aU^N(t,\cdot)}_2^2\,\d a.
\]
Insert the three terms of \eqref{plk:mild}, integrate in time,
and use $\operatorname{supp}\rho_\varepsilon\subset[-\varepsilon,\varepsilon]$.
The preceding bounds imply
\begin{equation}\label{plk:density-average-error}
 \begin{aligned}
 &\limsup_{N\to\infty}\E\int_0^T
       \norm{U^N(t,\cdot)-\rho_\varepsilon*U^N(t,\cdot)}_2^2\,\d t\\
 &\quad\le
 CT\sup_{|a|\le\varepsilon}\norm{\tau_au_0-u_0}_2^2
       +C\overline G\norm{u_0}_1T\varepsilon
       \longrightarrow0\quad\text{as }\varepsilon\downarrow0.
 \end{aligned}
\end{equation}
Here the last limit follows from continuity of translations in $L^2(\R)$.

It remains to replace the smoothed density by the smoothed measure.
By \eqref{pl:fields},
\[
 (\rho_\varepsilon*U^N(t,\cdot))(x)
 =\sum_i\frac{Z_i^N(t)}{N}
      \frac1{h_N}\int_{C_i^{h_N}}\rho_\varepsilon(x-y)\,\d y.
\]
Using \eqref{plk:averaging-map} and $|y-x_i|\le h_N/2$ on $C_i^{h_N}$,
we obtain
\begin{align*}
 &\norm{\rho_\varepsilon*U^N(t,\cdot)
                  -(\mathcal J_\varepsilon X^N)(t,\cdot)}_2\\
 &\quad\le\sum_i\frac{Z_i^N(t)}{Nh_N}
        \int_{C_i^{h_N}}
        \norm{\rho_\varepsilon(\cdot-y)
                   -\rho_\varepsilon(\cdot-x_i)}_2\,\d y\\
 &\quad\le\frac{h_N}{2}\norm{\rho_\varepsilon'}_2X_t^N(1).
\end{align*}
Consequently, Lemma~\ref{plp:mass} yields, for fixed $\varepsilon>0$,
\begin{equation}\label{plk:measure-average-error}
 \E\int_0^T
 \norm{\rho_\varepsilon*U^N(t,\cdot)-(\mathcal J_\varepsilon X^N)(t,\cdot)}_2^2\,\d t
 \le\frac{Th_N^2}{4}\norm{\rho_\varepsilon'}_2^2
       \E\sup_{t\le T}X_t^N(1)^2\longrightarrow0.
\end{equation}
Combining \eqref{plk:density-average-error} and
\eqref{plk:measure-average-error} gives
\[
 \lim_{\varepsilon\downarrow0}\limsup_{N\to\infty}
 \E\norm{U^N-\mathcal J_\varepsilon X^N}_{L^2([0,T]\times\R)}^2=0.
\]
For $\delta>0$, Markov's inequality gives
\[
 \Pp\left(\norm{U^N-\mathcal J_\varepsilon X^N}_{L^2([0,T]\times\R)}
       >\delta\right)
 \le\delta^{-2}\E\norm{U^N-\mathcal J_\varepsilon X^N}_{L^2([0,T]\times\R)}^2.
\]
Taking the limit superior as $N\to\infty$ and then letting
$\varepsilon\downarrow0$ proves \eqref{plk:smoothing-error}.
\end{proof}

\subsection{Weak solutions and the martingale problem}\label{plr:sec}
We use the following martingale convergence criterion
(cf.\ Ethier and Kurtz~\cite[Chapter~7, Problem~7, p.~362]{EthierKurtz1986}).

\begin{lemma}\label{plr:martingale-limits}
Let $E$ be a Polish space and fix $T>0$. For each $n$, let $X^n$ be an
adapted $E$-valued process and $Y^n$ a real-valued martingale on a
filtered probability space. Suppose that $(X^n,Y^n)$ converges in law to
a continuous process $(X,Y)$ in $D([0,T],E)\times D([0,T],\R)$
with the product of the Skorokhod $J_1$ topologies.
{Assume that $\{Y_t^n:n\ge1\}$ is uniformly integrable for
each $t\in[0,T]$ and that $Y$ is adapted to the natural filtration of $X$.
Then $Y$ is a martingale in the usual augmentation of that filtration.}
\end{lemma}
\begin{proof}
{Fix $0\le r_1<\cdots<r_m\le s<t\le T$ and $F\in C_b(E^m)$.
Since the limit paths are continuous, the values of $(X^n,Y^n)$ at these
times converge jointly in law. Uniform integrability at $s$ and $t$ gives
$\E|Y_s|+\E|Y_t|<\infty$ and
\[
 \E\!\left[(Y_t-Y_s)F(X_{r_1},\ldots,X_{r_m})\right]
 =\lim_{n\to\infty}\E\!\left[(Y_t^n-Y_s^n)
       F(X^n_{r_1},\ldots,X^n_{r_m})\right]=0,
\]
where the last equality uses the adaptedness of $X^n$ and the martingale
property of $Y^n$. By the monotone class theorem and the adaptedness of $Y$,
$\E[Y_t\mid\sigma(X_r:0\le r\le s)]=Y_s$. Completion preserves this identity,
and reverse martingale convergence as $r\downarrow s$, together with
$Y_r\to Y_s$, extends it to the usual augmentation.}
\end{proof}

We next record the martingale representation and heat-kernel estimates
used to construct a continuous density.

\begin{lemma}\label{cr:white-noise}
Let $I\subseteq\R$ be an open interval, possibly $\R$, and let $a$
be a nonnegative predictable field on a filtered probability space
satisfying the usual conditions. Suppose that
$\E\int_0^T\int_I a_s(x)\,\d x\,\d s<\infty$ for every $T<\infty$.
Let $\{M(\phi):\phi\in C_c^\infty(I)\}$ be a linear family of
continuous square-integrable martingales starting from zero, with
\[
 \langle M(\phi),M(\psi)\rangle_t
 =\int_0^t\int_I a_s(x)\phi(x)\psi(x)\,\d x\,\d s.
\]
Then $M_t(\phi)=\int_0^t\int_I\phi(x)\mathcal N(\d s,\d x)$ for a
continuous orthogonal martingale measure $\mathcal N$. For all Borel sets
$A,B'\subseteq I$,
\begin{equation}\label{plr:mm-covariance}
 \langle\mathcal N(A),\mathcal N(B')\rangle_t
 =\int_0^t\int_{A\cap B'}a_s(x)\,\d x\,\d s.
\end{equation}
On an extension of the filtered probability space, there is a
space-time white noise $W$ on $[0,\infty)\times I$ for which
$\mathcal N(\d s,\d x)=\sqrt{a_s(x)}\,W(\d s,\d x)$.
Stochastic integration against $\mathcal N$ satisfies
\begin{equation}\label{plr:isometry}
 \E\left|\int H\,\d\mathcal N\right|^2
 =\E\int |H(s,x)|^2a_s(x)\,\d x\,\d s
\end{equation}
for predictable $H$ with finite right-hand side.
The representation also holds for any bounded test for which the
given martingale family and bracket identity are defined.
All conclusions hold on $[0,T]$ if the hypotheses are imposed only
on that interval.
\end{lemma}

\begin{proof}
For a fixed $T$, define the finite measure
$\nu_T(A):=\E\int_0^T\int_A a_s(x)\,\d x\,\d s$. Since
\[
 \E\sup_{t\le T}|M_t(\phi)-M_t(\psi)|^2
 \le4\norm{\phi-\psi}_{L^2(I,\nu_T)}^2,
\]
the family extends by completion to $L^2(I,\nu_T)$. Set
$\mathcal N_t(A):=M_t(\1_A)$ using this extension. The definitions
are consistent as $T$ varies, and countable additivity holds in
$L^2(\Omega;C([0,T]))$. Passage to the limit in the product
martingales gives \eqref{plr:mm-covariance}, so $\mathcal N$ is
continuous and orthogonal. The same approximation identifies any
bounded test already in the original family.
By Corollary~2.9 and Theorem~2.5 of \cite{Walsh1986}, $\mathcal N$
is worthy and satisfies \eqref{plr:isometry}. Equivalently, its
integral is obtained by completing elementary predictable
integrands in the norm on the right; its bracket is the corresponding
integral without expectation.

Apply El Karoui and M\'el\'eard~\cite[Theorem~III-7]{ElKarouiMeleard1990}
with a strictly positive probability density $\rho$ on $I$, base
measure $\rho(x)\d x$, and coefficient $\sqrt{a_s(x)/\rho(x)}$.
It gives, on an extension, an orthogonal martingale measure of
covariance $\rho(x)\d x\,\d s$ representing $\mathcal N$ with this
coefficient. Multiplication by $\rho^{-1/2}$ gives $W$; its
deterministic covariance and the martingale characterization of
Brownian motion show that it is a space-time white noise.
The same construction on a fixed interval proves the last assertion.
\end{proof}

\begin{lemma}\label{cr:convolution-estimates}
For the heat kernel $p_t$, the following bounds hold for $s,t,\delta\ge0$
and $a\in\R$, with absolute constants in the last two inequalities:
\begin{align}
 A_t:=\int_0^t\norm{p_r}_2^2\d r
     &=\pi^{-1/2}\sqrt t,                                  \label{plr:heat-A}\\
 \int_0^s\norm{p_r(\cdot+a)-p_r}_2^2\d r
     &\le C|a|,                                           \label{plr:heat-space}\\
 \int_0^s\norm{p_{r+\delta}-p_r}_2^2\d r
       +\int_0^\delta\norm{p_r}_2^2\d r
     &\le C\sqrt\delta.                                    \label{plr:heat-time}
\end{align}

Let $\mathcal N$ be a continuous orthogonal martingale measure with
covariance density $a_s(y)\le Ku_s(y)$, where $u$ is nonnegative and
predictable. Let $p\ge2$ and let $H$ be a deterministic kernel with
$A:=\int |H(s,y)|^2\,\d y\,\d s<\infty$. Then the integral below is well
defined whenever its right-hand side is finite, and
\begin{align}
 \E\left|\int H\,\d\mathcal N\right|^p
 &\le C_p K^{p/2}
       A^{p/2-1}\int |H(s,y)|^2\E u_s(y)^{p/2}\d y\,\d s.
                                                        \label{plr:BDG-bootstrap}
\end{align}
\end{lemma}

\begin{proof}
The identity \eqref{plr:heat-A} follows by integrating
$\norm{p_r}_2^2=(2\sqrt{\pi r})^{-1}$. Moreover,
$\norm{\partial_xp_r}_2^2\le Cr^{-3/2}$ and
$\norm{\partial_rp_r}_2^2\le Cr^{-5/2}$.
Splitting the integral in \eqref{plr:heat-space} at $r=a^2$,
and that in \eqref{plr:heat-time} at $r=\delta$, proves the
claims by the fundamental theorem of calculus.

For the stochastic integral, BDG and the covariance bound give
\[
 \E\left|\int H\,\d\mathcal N\right|^p
 \le C_pK^{p/2}\E\left(\int |H(s,y)|^2u_s(y)\,\d y\,\d s\right)^{p/2}.
\]
For $A=0$ the assertion is trivial. Otherwise apply Jensen to
the probability measure $A^{-1}|H|^2\d s\,\d y$. Localization
of the stochastic integral followed by Fatou's lemma proves
\eqref{plr:BDG-bootstrap} whenever its right-hand side is finite,
so no higher integrability is presumed.

\end{proof}

\begingroup
\begin{samepage}
\begin{lemma}
\label{plr:convolution-moments}
Fix $0<T<\infty$. Let $\mathcal N$ be a continuous orthogonal martingale
measure with covariance density $a_r(z)\le C\varrho_r(z)$, where $\varrho$
is nonnegative and predictable. Suppose that, for some $B<\infty$,
$\E[\varrho_r(z)]\le B$ for $\d r\,\d z$-almost every $(r,z)$.
Then the stochastic convolution
\[
 J_t(x):=\int_0^t\!\int_\R p_{t-r}(x-z)\,\mathcal N(\d r,\d z)
\]
has a jointly measurable version with $\E[J_t(x)]=0$ and
$\E|J_t(x)|^2\le CB\sqrt{t/\pi}$ for every $t\in[0,T]$ and $x\in\R$.

Suppose further that for some $u_0\in C_b(\R)_+\cap L^1(\R)$ with
$\norm{u_0}_\infty\le B$, the identity $\varrho_t(x)=(S_tu_0)(x)+J_t(x)$
holds $\Pp\otimes\d t\otimes\d x$-almost everywhere.
Then, for each $p=2,4,8,\ldots$, there is a constant $K=K(p,T,C,B)$ such that
\begin{equation}\label{cr:pointwise-time}
 \E|J_t(x)-J_s(y)|^p\le K\bigl(|x-y|^{p/2}+|t-s|^{p/4}\bigr)
\end{equation}
for $s,t\in[0,T]$ and $x,y\in\R$ with $|x-y|\le1$.
\end{lemma}
\end{samepage}

\begin{proof}
For fixed $t,x$, the covariance bound and \eqref{plr:heat-A} give
\[
 \E\int_0^t\!\int_\R p_{t-r}(x-z)^2 a_r(z)\,\d z\,\d r
 \le CB\int_0^t\!\int_\R p_{t-r}(x-z)^2\,\d z\,\d r
 =CB\sqrt{t/\pi}.
\]
With $t,x$ fixed, the integral up to $s\le t$ is therefore a
square-integrable martingale starting at zero. The isometry gives the
stated second moment bound for $J_t(x)$, and $\E[J_t(x)]=0$.

Write $b_p:=\operatorname*{ess\,sup}_{(r,z)\in[0,T]\times\R}\E[\varrho_r(z)^p]$.
For $p=2,4,8,\ldots$ with $b_{p/2}<\infty$, \eqref{plr:BDG-bootstrap}
applied to the heat kernel gives
\[
 \E|J_t(x)|^p\le c_{p,C}b_{p/2}(t/\pi)^{p/4}.
\]
Split $J_t(x)-J_s(y)$ at $J_t(y)$. Applying the same inequality to
the spatial and temporal kernel differences and using
\eqref{plr:heat-space} and \eqref{plr:heat-time} gives
\[
 \E|J_t(x)-J_s(y)|^p\le c_{p,C}b_{p/2}
 \bigl(|x-y|^{p/2}+|t-s|^{p/4}\bigr).
\]
Since $b_1\le B$, the case $p=2$ gives a jointly measurable version.
Indeed, rounding $t,x$ down to the nearest multiples of $2^{-n}$ gives
step fields with mean square errors at most $c_{C,B}2^{-n/2}$ at each
fixed $(t,x)$. These bounds are summable, so the pointwise limit,
set to zero where it fails to exist, is a version of $J$.

Now suppose $\varrho_t(x)=(S_tu_0)(x)+J_t(x)$ almost everywhere. Since
$0\le (S_tu_0)(x)\le B$, the moment bound for $J_t(x)$ gives
\[
 b_p\le\sup_{t\le T,\,x\in\R}\E\big|(S_tu_0)(x)+J_t(x)\big|^p
 \le 2^{p-1}\bigl(B^p+c_{p,C}(T/\pi)^{p/4}b_{p/2}\bigr).
\]
Starting with $b_1\le B$ and doubling $p$ in this bound gives
\eqref{cr:pointwise-time} by the increment estimate above.
\end{proof}
\endgroup

\begin{lemma}\label{plr:regularization}
Let $q:\R\times[0,\infty)\to[0,\infty)$ be continuous with $q(x,r)\le Cr$.
Suppose $X$ solves the martingale problem of Definition~\ref{def:martingale-problem}
with $\Cc$ replaced by $C_b(\R)_+\cap L^1(\R)$ for the initial density $u_0$
and $rG(x,r)$ replaced by $q(x,r)$ in \eqref{eq:bracket}.
Then $X$ has a nonnegative predictable density $u$, continuous on
$[0,\infty)\times\R$ with initial value $u_0$, such that, almost surely,
\begin{equation}\label{plr:all-time-density}
 X_t(\d x)=u_t(x)\d x\quad\hbox{for every }t\ge0.
\end{equation}
On an extension of the filtered probability space if necessary,
$u$ is a weak solution of \eqref{eq:spde-q} with paths continuous
in $L^1(\R)$.
Conversely, for every weak solution $u$ with initial value $u_0$,
$X_t(\d x)=u_t(x)\,\d x$ solves this martingale problem with $\varrho=u$,
and $u$ has the stated continuity properties.
The assertions also hold on any finite interval $[0,T]$.
\end{lemma}

\begingroup
We use the same heat-kernel test in the next two proofs. For a weak
solution driven by $W$, put $X_t(\d y)=u_t(y)\,\d y$, $\varrho=u$ and
$\mathcal N(\d s,\d y)=\sqrt{q(y,u_s(y))}\,W(\d s,\d y)$.
In both the weak equation and the martingale problem, testing with $1$
shows that $X_t(1)$ is a nonnegative local martingale. Thus
$\E X_t(1)\le m:=\norm{u_0}_1$ and
$\E\int_0^t\int_\R q(y,\varrho_s(y))\,\d y\,\d s\le Ctm$.
For the martingale problem, polarization of the brackets and
Lemma~\ref{cr:white-noise} therefore give a continuous orthogonal
martingale measure $\mathcal N$ representing the test martingales
with covariance density $q(y,\varrho_s(y))$. Write $B:=\norm{u_0}_\infty$.

Fix $t>0$, $x\in\R$ and $\varepsilon>0$. The test function
$f_s(y)=p_{t-s+\varepsilon}(x-y)$, $0\le s\le t$, has bounded
derivatives and satisfies $\partial_s f_s+\tfrac12\partial_{yy}f_s=0$.
On deterministic time partitions the drift sums converge by continuity
of the tested paths and boundedness of the total mass on $[0,t]$.
The martingale sums converge in mean square by the preceding covariance
bound. The drift cancels, and the endpoint tests $f_t=p_\varepsilon(x-\cdot)$
and $f_0=p_{t+\varepsilon}(x-\cdot)$ give
\begin{equation}\label{plr:smoothed-test}
 X_t\bigl(p_\varepsilon(x-\cdot)\bigr)=(S_{t+\varepsilon}u_0)(x)
 +\int_0^t\!\int_\R p_{t-s+\varepsilon}(x-y)\,\mathcal N(\d s,\d y).
\end{equation}
For fixed $\varepsilon$, the kernel is bounded, so the integral is
square-integrable and has mean zero. Therefore
\begin{equation}\label{plr:smoothed-mean}
 \E X_t\bigl(p_\varepsilon(x-\cdot)\bigr)=(S_{t+\varepsilon}u_0)(x)\le B.
\end{equation}

Once $\E[\varrho_s(y)]\le B$ for $\d s\,\d y$-almost every $(s,y)$,
let $J$ be the stochastic convolution in Lemma~\ref{plr:convolution-moments}.
By \eqref{plr:smoothed-test}, the isometry and \eqref{plr:heat-time},
\begin{equation}\label{plr:kernel-limit}
 \begin{aligned}
 \E\big|X_t(p_\varepsilon(x-\cdot))-(S_{t+\varepsilon}u_0)(x)-J_t(x)\big|^2
 &\le CB\int_0^t\norm{p_{r+\varepsilon}-p_r}_2^2\,\d r\\
 &\le cCB\sqrt{\varepsilon}.
 \end{aligned}
\end{equation}

\begin{proof}[Proof of Lemma~\ref{lem:weak-mild}]
For each fixed $t>0$ and $x\in\R$,
$X_t(p_\varepsilon(x-\cdot))=(S_\varepsilon u_t)(x)\to u_t(x)$ almost
surely because $u_t$ is continuous and integrable. Fatou's lemma in
\eqref{plr:smoothed-mean} gives $\E[u_t(x)]\le B$.
By \eqref{plr:kernel-limit}, $(S_\varepsilon u_t)(x)$ converges in mean
square to $(S_tu_0)(x)+J_t(x)$. Uniqueness of the limit in probability
gives \eqref{cr:mild} with the given $W$. By the first part of
Lemma~\ref{plr:convolution-moments}, $J_t(x)$ is square-integrable
with mean zero. Taking expectations gives \eqref{plr:pointwise-mean}.
At $t=0$ it follows from the initial condition.
\end{proof}

\begin{proof}[Proof of Lemma~\ref{plr:regularization}]
Fix $0<T<\infty$. For $\Pp\otimes\d t$-almost every $(\omega,t)$,
$X_t$ has density $\varrho_t$. At its Lebesgue points,
$X_t(p_\varepsilon(x-\cdot))\to\varrho_t(x)$ as $\varepsilon\downarrow0$.
Thus for $\d t\,\d x$-almost every $(t,x)$ this convergence holds almost
surely along $\varepsilon=2^{-n}$. Fatou's lemma in \eqref{plr:smoothed-mean}
gives $\E[\varrho_t(x)]\le B$ for almost every $(t,x)$. At these points
\eqref{plr:kernel-limit} identifies the limit in probability with
$(S_tu_0)(x)+J_t(x)$. Since $J$ is jointly measurable,
\[
 \varrho_t(x)=(S_tu_0)(x)+J_t(x)
 \qquad \Pp\otimes\d t\otimes\d x\text{-almost everywhere}.
\]
The second part of Lemma~\ref{plr:convolution-moments} now applies.
For $p=16$, \eqref{cr:pointwise-time} bounds the sixteenth moment of the
increment by $K(|x-y|+|t-s|)^4$ when $|x-y|+|t-s|\le1$.
Since $4>2$, the two-parameter Kolmogorov theorem gives a continuous
modification of $J$ on each compact rectangle, with $J_0=0$.
The modifications on countably many rectangles agree on overlaps by
continuity and equality at rational points. With this version,
$u_t(x):=(S_tu_0)(x)+J_t(x)$ is jointly continuous, including at $t=0$
since $S_tu_0\to u_0$ locally uniformly.

Almost surely $X_t(\d x)=u_t(x)\,\d x$ for almost every $t$.
For each $\phi$ in a countable determining family in $C_c^\infty(\R)$,
both $X_t(\phi)$ and $\int_\R\phi(x)u_t(x)\,\d x$ are continuous in $t$.
Equality therefore extends to every $t$ on one event of probability one,
giving \eqref{plr:all-time-density}. In particular, $u_t$ is nonnegative
and integrable for every $t$. If $t_n\to t$, then $u_{t_n}\to u_t$
pointwise and $\int_\R u_{t_n}(x)\,\d x=X_{t_n}(1)\to X_t(1)=\int_\R u_t(x)\,\d x$.
Scheff\'e's lemma gives $\norm{u_{t_n}-u_t}_1\to0$.

For each $x$, $J_t(x)$ is adapted, and so is its continuous modification
by completeness of the filtration. Continuity in $t$ gives predictability.
Approximation in $x$ by rational step maps gives joint predictable--Borel
measurability. On the exceptional null set, which belongs to $\mathcal F_0$,
take $u_t=S_tu_0$. Since $u=\varrho$ almost everywhere, replacing $\varrho$
by $u$ preserves the brackets. Lemma~\ref{cr:white-noise} represents
$\mathcal N(\d s,\d x)=\sqrt{q(x,u_s(x))}\,W(\d s,\d x)$ on an extension
if necessary. The test martingale identities then give \eqref{eq:weak-spde}
with coefficient $\sqrt q$. The same construction on increasing finite
intervals gives consistent continuous densities.

Conversely, let $u$ be a weak solution. By \eqref{plr:pointwise-mean},
$\E X_s(1)=m$. For $\phi\in C_b^2(\R)$ the weak equation gives the stated
bracket, with expectation at most $Ctm\norm{\phi}_\infty^2$ up to time $t$.
Thus each test martingale is square-integrable. The tested paths are
continuous for $1$ and for a countable family in $C_c^\infty(\R)$ dense
in $C_c(\R)$ in the uniform norm. Uniform approximation gives vague
continuity, which together with continuity of the total mass gives weak
continuity of $X$, and predictability of $u$ gives adaptedness of $X$.
The constructed density agrees with $u$ at every positive time by
\eqref{plr:all-time-density} and spatial continuity, and at time zero by
the initial condition. This gives the asserted path properties.
\end{proof}
\endgroup

Let $C_0(\R)$ be the space of continuous functions vanishing
at infinity, equipped with the uniform norm.

\begin{lemma}\label{plr:global-convolution}
Let $u$ be as in Lemma~\ref{lem:weak-mild} on $[0,T]$, with $0<T<\infty$. Set
$J_t:=u_t-S_tu_0$. Then $J\in C([0,T],C_0(\R))$ almost surely, and
\begin{equation}\label{cr:globalsup}
 \E\!\left[\sup_{0\le s\le T}\norm{J_s}_\infty^{16}\right]
 \le C_{T,C,\norm{u_0}_\infty}\norm{u_0}_1.
\end{equation}
In particular, almost surely $u_t\in C_0(\R)$ for every
$t\in(0,T]$ and $u_t\in C_b(\R)_+\cap L^1(\R)$ for every $t\in[0,T]$.
\end{lemma}

\begin{proof}
\begingroup
Put $B:=\norm{u_0}_\infty$, $m:=\norm{u_0}_1$ and
$I_p:=\sup_{r\le T}\int_\R\E[u_r(y)^p]\,\d y$. By \eqref{plr:pointwise-mean},
$I_1=m$. For a deterministic kernel $h$ and $p\ge2$, integrate
\eqref{plr:BDG-bootstrap} in $x$ with kernel $h_r(x-y)$ and use
$q(y,u_r(y))\le Cu_r(y)$ to obtain, whenever the right-hand side is finite,
\[
 \int_\R\E\left|\int_0^T\!\int_\R h_r(x-y)\sqrt{q(y,u_r(y))}\,W(\d r,\d y)\right|^p\,\d x
 \le C_{p,C} I_{p/2}\left(\int_0^T\norm{h_r}_2^2\,\d r\right)^{p/2}.
\]
Taking $h_r=p_{t-r}$ for $r<t$ and zero otherwise, use \eqref{cr:mild},
\eqref{plr:heat-A} and $\int_\R (S_tu_0(x))^p\,\d x\le B^{p-1}m$ to obtain
\begin{equation}\label{cr:moments}
 I_p\le 2^{p-1}B^{p-1}m+C_{p,T,C}I_{p/2},\qquad p=2,4,8.
\end{equation}
Iterating gives $I_8\le C_{T,C,B}m$. Now take $p=16$ and use the spatial
and temporal differences of the heat kernel in the same bound.
By \eqref{plr:heat-space} and \eqref{plr:heat-time},
\begin{align}
 \int_\R\E|J_t(x+a)-J_t(x)|^{16}\,\d x
     &\le C_{T,C,B}m|a|^8, \label{cr:intspace}\\
 \int_\R\E|J_t(x)-J_s(x)|^{16}\,\d x
     &\le C_{T,C,B}m|t-s|^4. \label{cr:inttime}
\end{align}

By Lemma~\ref{plr:regularization}, $J$ is continuous on each rectangle
$D_k=[0,T]\times[k,k+1]$. The fractional Sobolev inequality with
$p=16$ and $\theta=3/16>2/16$ gives
\begin{equation}\label{cr:sobolev}
 \sup_{D_k}|J|^{16}\le C_T\left(\int_{D_k}|J(z)|^{16}\,\d z+
 \iint_{D_k^2}\frac{|J(z)-J(w)|^{16}}{|z-w|^5}\,\d z\,\d w\right).
\end{equation}
The constant is independent of $k$ by translation of the rectangle.
Sum over $k$ and take expectations. The first term is bounded by
\eqref{cr:inttime} with $s=0$, since $J_0=0$. In the double integral,
split $J_t(x)-J_s(y)$ at $J_t(y)$ and integrate first in $x$ for fixed
$a=y-x$. By \eqref{cr:intspace} and \eqref{cr:inttime}, the displacement
integral near the diagonal is bounded by $C_{T,C,B}m\int_0^1 r^{4-5}r\,\d r$.
Away from the diagonal the displacements are bounded and the denominator
is bounded below. Thus
\[
 \E\sum_{k\in\mathbb Z}\sup_{D_k}|J|^{16}\le C_{T,C,B}m.
\]
This proves \eqref{cr:globalsup}. Almost surely $\sup_{D_k}|J|\to0$ as
$|k|\to\infty$. Together with continuity on compact rectangles, this gives
$J\in C([0,T],C_0(\R))$. For $t>0$, $S_tu_0\in C_0(\R)$ since
$u_0\in L^1(\R)$, and hence $u_t\in C_0(\R)$. At $t=0$ use the hypothesis
on $u_0$.
\endgroup
\end{proof}

\begin{proof}[Proof of Proposition~\ref{prop:martingale-wellposed}]
\phantomsection\label{proof:martingale-wellposed}
Let $u$ be the weak solution given by Theorem~\ref{thm:main}.
Since $q(x,r)=rG(x,r)$ is continuous and $0\le q(x,r)\le\overline{G}r$,
Lemma~\ref{plr:regularization} shows that the process $X$ in
\eqref{eq:measure-process} solves the martingale problem.

For uniqueness, let $\mu$ be any solution of this problem.
On an extension of the filtered probability space if necessary, the same
lemma gives a weak solution $v$ of \eqref{eq:spde} with initial value $u_0$
such that, almost surely, $\mu_t(\d x)=v_t(x)\,\d x$ for all $t\ge0$.
By Theorem~\ref{thm:main}, $\mu$ and $X$ have the same law on
$C([0,\infty),\MF)$.
\end{proof}

\subsection{Local averages and exit estimates}\label{cr:sec:regularity}

\begin{proof}[Proof of Lemma~\ref{fd:hats}]
Put $B:=\norm{u_0}_\infty$ and $J_s:=u_s-S_su_0$.
For $0<s\le T$, $x\in\R$ and $|a|\le1$, \eqref{cr:pointwise-time}
with $p=2$ and $\norm{p_s'}_1=\sqrt{2/(\pi s)}$ give
\begingroup
\begin{equation}\label{cr:hatincrement}
\begin{aligned}
 \E|u_s(x+a)-u_s(x)|
 &\le \bigl(\E|J_s(x+a)-J_s(x)|^2\bigr)^{1/2}
       +B\norm{p_s(\cdot+a)-p_s}_1\\
 &\le C_{T,C,B}|a|^{1/2}+B|a|\sqrt{2/(\pi s)}.
\end{aligned}
\end{equation}
\endgroup
Distributionally,
$\chi_i''=\eta^{-1}(\delta_{x_{i-1}}-2\delta_{x_i}+\delta_{x_{i+1}})$.
Test the weak formulation of \eqref{eq:spde-q} with smooth
convolutions of $\chi_i/\eta$. By \eqref{cr:hatincrement}, the drift
converges in $L^1(\Omega)$ after time integration to the integral of
$(u_s(x_{i-1})-2u_s(x_i)+u_s(x_{i+1}))/(2\eta^2)$.
Writing $u_s(x_j)=Z_j(s)+r_j(s)$ at the interior sites and retaining
$u_s(-K)$ and $u_s(K)$ at the boundary gives the drift in
\eqref{fd:local-martingale}. Uniform convergence of the test functions,
$q(x,u_s(x))\le Cu_s(x)$ and the white-noise isometry give convergence
of the stochastic integrals at $T$ to $N_i(T)$ in $L^2(\Omega)$.
Doob's inequality then gives convergence to $N_i$ in
$L^2(\Omega;C([0,T]))$, with the supremum norm on $C([0,T])$.
The covariation formula for integrals against $W$ gives \eqref{fd:hatbracket}.
The normalized hat has integral one. Averaging \eqref{cr:hatincrement}
over it bounds $\E|r_i(s)|$. Applying the same estimate between $x$ and
$x_i$ gives, for $0<s\le T$,
\[
 \E|r_i(s)|+
 \sup_{|x-x_i|\le\eta}\E|u_s(x)-Z_i(s)|
 \le C_{T,C,B}\bigl(\sqrt\eta+\eta/\sqrt s\bigr).
\]
Integrating in $s$, using $\int_0^T s^{-1/2}\,\d s=2\sqrt T$ and
$\eta\le1$, proves \eqref{fd:haterror}.
\end{proof}

\begin{proof}[Proof of Lemma~\ref{fd:mean-exit}]
Put $B:=\norm{u_0}_\infty$. The mean formula in
Lemma~\ref{lem:weak-mild} and preservation of mass by the heat semigroup give
\[
 \E[u_s(x)]=(S_su_0)(x)\le B,\qquad
 \E\!\left[\norm{u_s}_1\right]=\int_\R (S_su_0)(x)\,\d x=\norm{u_0}_1.
\]

By Lemma~\ref{plr:global-convolution}, $u_s=S_su_0+J_s$ with
$J\in C([0,T],C_0(\R))$ and $J_0=0$. The map $s\mapsto S_su_0$ is
continuous in the uniform norm for $s>0$. As $s\downarrow0$, pointwise
convergence and $\norm{S_su_0}_\infty\le B$ give $\norm{S_su_0}_\infty\to B$.
Thus $s\mapsto\norm{u_s}_\infty$ is continuous and adapted, so $\tau_R$
in \eqref{fd:local-errors} is a stopping time. For $R>B$, Markov's
inequality and \eqref{cr:globalsup} give
\[
 \Pp(\tau_R\le T)
 \le \Pp\!\left(\sup_{0\le s\le T}\norm{J_s}_\infty\ge R-B\right)
 \le 1\wedge\frac{C_{T,C,B}\norm{u_0}_1}{(R-B)^{16}}
 =\delta_R(u_0).
\]
\end{proof}

\subsection{Particles killed on leaving an interval}\label{plk:killed-particles}

\begingroup
Let $I$ be a bounded open interval or $\R$, and let $S_I(t)$ be the semigroup
of standard Brownian motion killed on leaving $I$. For $h=h_N>0$, fix
a finite initial configuration of particles on $I\cap h\mathbb Z$.
Each particle jumps to each neighbouring site at rate $1/(2h^2)$ and is
killed on leaving $I$. At a branching event it dies or splits into two
particles at the same site with equal probability. The branching rate per
particle may depend on the site and the configuration and is bounded for
each fixed $N$. If $K_i^N(t)$ counts the particles at $x_i=ih$ at time $t$,
their empirical measure is
\[
 Y_t^N:=\frac1N\sum_{i:\,x_i\in I}K_i^N(t)\,\delta_{x_i}.
\]

\begin{lemma}\label{plk:killed-first-moment}
Suppose that $h_N\to0$ and $Y_0^N$ converges to $v_0(x)\,\d x$ against
every $g\in C_b(I)$, where $0\le v_0\in L^1(I)$. Then for every $t>0$ and
$f\in C_c(I)$,
\[
 \lim_{N\to\infty}\E Y_t^N(f)=\int_I f(x)\bigl(S_I(t)v_0\bigr)(x)\,\d x .
\]
\end{lemma}

\begin{proof}
Only killing contributes to the drift of the total mass, so stopping and
Fatou's lemma give $\E Y_s^N(1)\le Y_0^N(1)$. Since the rates per particle
are bounded for fixed $N$, the expected number of jumps before $t$ is finite.
For a bounded lattice function $g$ extended by zero off $I$, the birth and
death terms in the drift of $Y^N(g)$ cancel. With $A_h$ as in \eqref{plp:Ah},
\[
 \E Y_t^N(g)=Y_0^N(g)+\int_0^t\E Y_s^N(A_hg)\,\d s .
\]
In particular, if $A_hg=-\lambda g$ on $I\cap h\mathbb Z$, then
\[
 \E Y_t^N(g)=\e^{-t\lambda}Y_0^N(g).
\]

For $I=\R$, take $g(x)=\e^{-\mathrm i\xi x}$. Then $A_hg=-a_h(\xi)g$,
where $a_h(\xi)=(1-\cos(h\xi))/h^2\to\xi^2/2$ by \eqref{plk:symbol}.
Since $S_{\R}(t)g=\e^{-t\xi^2/2}g$, weak convergence at time zero gives
the limit for $g$. Fourier inversion and the mass bound give it for
$f\in C_c^\infty(\R)$, and uniform approximation extends it to $C_c(\R)$.

For $I=(a,b)$, the first exterior lattice sites are
$\ell_h:=h\lfloor a/h\rfloor$ and $r_h:=h\lceil b/h\rceil$. For $k\ge1$ put
$\xi_h:=k\pi/(r_h-\ell_h)$ and $\xi:=k\pi/(b-a)$. The function
$g_h(x):=\sin(\xi_h(x-\ell_h))$ vanishes at both exterior sites, so
$A_hg_h=-a_h(\xi_h)g_h$ on the interior grid. There $g_h$ converges
uniformly to $g(x):=\sin(\xi(x-a))$, and $a_h(\xi_h)\to\xi^2/2$.
The mass bound and weak convergence at time zero therefore give
\[
 \lim_{N\to\infty}\E Y_t^N(g)
 =\e^{-t\xi^2/2}\int_I g(x)v_0(x)\,\d x
 =\int_I (S_I(t)g)(x)v_0(x)\,\d x .
\]
Finite sine sums uniformly approximate every $f\in C_c(I)$. The mass
bound and symmetry of $S_I(t)$ yield the stated limit.
\end{proof}
\endgroup

\section{The lattice diffusion and its backward equation}\label{fd:lattice-proofs}

We prove Propositions~\ref{fd:lattice-wellposed}
and~\ref{fd:lattice-backward}.
In this and the next two appendices, write $q_i(r):=q_0(x_i,r)$,
$1\le i\le N-1$.
The backward equation uses the derivative estimates of
Lemma~\ref{fd:jets}, whose proof is given in Appendix~\ref{fd:jets-proof}.

\subsection{Strong existence and uniqueness}\label{fd:lattice-wellposed-proof}

For the white noise in \eqref{fd:lattice-sde}, set
\[
 B_i(t):=\eta^{-1/2}\int_0^t\int_{x_i-\eta/2}^{x_i+\eta/2}
                    W^\eta(\d s,\d x),\qquad 1\le i\le N-1.
\]
The disjoint integration intervals have length $\eta$, so the $B_i$ are
independent standard Brownian motions, and \eqref{fd:lattice-sde} is equivalent to
\[
 \d Y_i^\eta(t)=(\mathbf Q_\eta\boldsymbol Y^\eta(t))_i\,\d t
       +\sqrt{q_0(x_i,Y_i^\eta(t))/\eta}\,\d B_i(t).
\]

\begin{proof}[Proof of Proposition~\ref{fd:lattice-wellposed}]
Extend each $q_i$ by zero on $(-\infty,0)$. The drift in
\eqref{fd:lattice-sde} is linear, and
\[
 \left|\sqrt{q_i(a)/\eta}-\sqrt{q_i(b)/\eta}\right|^2
 \le\frac{M_1}{\eta}|a-b|,\qquad a,b\in\R.
\]
Theorem~1 of Yamada and Watanabe~\cite{YamadaWatanabe1971}, which
allows coupled Lipschitz drift and diagonal noise depending on the
individual coordinates, therefore gives pathwise uniqueness.

For existence, choose a smooth $\theta:[0,2]\to[0,1]$ with
$\theta=1$ on $[0,1]$, $\theta>0$ on $[0,2)$, and $\theta(2)=0$.
For integers $H>\norm{\boldsymbol{z}}_\infty$, set
$q_{i,H}(r):=q_i(r)\theta(r/H)$ on $[0,2H]$.
These coefficients agree with $q_i$ on $[0,H]$, are positive in
$(0,2H)$, and vanish at both endpoints. After scaling the state by
$2H$, the squared diffusion coefficients are
$q_{i,H}(2Hr)/(\eta(2H)^2)$, and the linear drift points into every
face of the unit cube. Hutzenthaler and Pieper~\cite[Theorem~4.1(i)]{HP}
therefore provide a solution $\boldsymbol{Y}^H$ in $[0,2H]^{N-1}$ driven by the
prescribed Brownian motions. Whenever $H'>H$, pathwise uniqueness
gives $\boldsymbol{Y}^{H'}=\boldsymbol{Y}^H$ up to
$\tau_H:=\inf\{t:\max_iY_i^H(t)\ge H\}$.
Their mass $\eta\sum_iY_i^H(t)$ is a nonnegative supermartingale:
its drift is $-(Y_1^H(t)+Y_{N-1}^H(t))/(2\eta)$. Thus, for every $T>0$,
\[
 \Pp(\tau_H\le T)\le\frac{\eta\sum_i z_i}{\eta H}
 \longrightarrow0\qquad(H\to\infty).
\]
The consistent solutions have increasing exit times $\tau_H$, so
$\tau_H\uparrow\infty$ almost surely. They define a global strong
solution, which is unique by the first part of the proof.
\end{proof}

\subsection{The backward equation}\label{fd:lattice-backward-proof}

\begin{proof}[Proof of Proposition~\ref{fd:lattice-backward}]
For part~\textup{(\ref{fd:semigroup-regularity})}, Lemma~\ref{fd:jets}
gives $P_r^\eta\Phi\in C_b^3(\R_+^{N-1})$ and joint continuity of the state derivatives.
Differentiating \eqref{fd:backward} with $F=\Phi$ and putting $r=t-s$
give the $C^{1,2}$ regularity and \eqref{fd:semigroup-backward}.

For part~\textup{(\ref{fd:laplace-regularity})}, the Markov property applied to \eqref{fd:laplace-backward} at the next
observation time gives
\begin{equation}\label{fd:recursion}
\begin{aligned}
 h_{t_k}(\boldsymbol z)&=\exp\left\{-\eta\sum_i z_i\phi_k(x_i)\right\},\\
 h_{t_j}(\boldsymbol z)&=\exp\left\{-\eta\sum_i z_i\phi_j(x_i)\right\}
     (P_{t_{j+1}-t_j}^\eta h_{t_{j+1}})(\boldsymbol z),\quad 1\le j<k.
\end{aligned}
\end{equation}
Between observation times, the same property gives
$h_s=P_{t_j-s}^\eta h_{t_j}$ for $t_{j-1}<s\le t_j$, and
$h_0=P_{t_1}^\eta h_{t_1}$.
Each exponential factor belongs to $C_b^3(\R_+^{N-1})$.
Backward induction using part~\textup{(\ref{fd:semigroup-regularity})}
gives $h_s\in C_b^3(\R_+^{N-1})$, the $C^{1,2}$ regularity between observation times,
and the backward equation on each interval.
For $j<k$, continuity of the semigroup gives
$h_{t_j+}=P_{t_{j+1}-t_j}^\eta h_{t_{j+1}}$.
Thus \eqref{fd:recursion} yields the relation at $t_j$.
For $s>t_k$, the sum in \eqref{fd:laplace-backward} is empty, so
$h_s=1$ and $h_{t_k+}=1$. The bounds $0\le h_s\le1$ follow
directly from the same expectation formula.
\end{proof}

\section{Derivative estimates for the lattice diffusion}\label{fd:jets-proof}\label{fd:lattice}
We prove the derivative bounds used in the comparison. The derivative
representations are established first, including at the state boundary;
heat-kernel and collision estimates then give bounds uniform in the mesh.

\subsection{Derivative representations and the state boundary}
To estimate these derivatives, we use the semigroup
$(S_D^\eta(t))_{t\ge0}$ on $\R^{N-1}$, defined by the matrix exponential
\[
 S_D^\eta(t):=\exp(t\mathbf{Q}_\eta)=\sum_{n=0}^{\infty}\frac{t^n}{n!}\mathbf{Q}_\eta^n.
\]
Since $\mathbf{Q}_\eta$ is a finite matrix, this series converges absolutely
in any matrix norm for every $t\ge0$.
It is the sub-Markov semigroup of the killed walk defined above.
Its transition probabilities, denoted by $K_D^\eta(t;i,j)$, satisfy
\[
 (S_D^\eta(t)\boldsymbol{w})_i=\sum_{j=1}^{N-1}K_D^\eta(t;i,j)w_j,
 \qquad\boldsymbol{w}\in\R^{N-1}.
\]
The subscript $D$ in $S_D^\eta$ and $K_D^\eta$ denotes the zero
Dirichlet conditions at the spatial endpoints.

We begin with representations of the first three state derivatives
of $P_t^\eta$. The proof below establishes simultaneous convergence
of the function and its first three derivative arrays.
The auxiliary marks below record derivative indices.
Their walks describe how these indices move under the discrete heat
operator, and coincidences of indices give the additional potential
and source terms.

For a tuple of live marks $I=(i_1,\ldots,i_k)$, $k\le3$, set
\begin{align}
 A_k&:=\mathcal{L}_\eta+\sum_{\ell=1}^k\mathbf{Q}_\eta^{(\ell)}
       +\frac1{2\eta}\sum_{\ell=1}^k
             q'_{i_\ell}(z_{i_\ell})D_{i_\ell},\label{fd:marked}\\
 V_k&:=\frac1{2\eta}\sum_{\ell<h}
       \1_{\{i_\ell=i_h\}}q''_{i_\ell}(z_{i_\ell}).\label{fd:potential}
\end{align}
Here $\mathbf{Q}_\eta^{(\ell)}$ acts on the index $i_\ell$.
Each mark is killed at $0$ or $N$, and the entire marked payoff
is zero once any mark is killed. Thus cemetery marks never
contribute collisions. The scalar process, with no marks, is not
killed. The additional state drift is inward at zero because
$q_i'(0)\ge0$. The marks have state-independent jump rates;
their marginal law consists of independent killed walks, although
they are not independent of the auxiliary state process.

\begin{lemma}\label{fd:jets}
If $F\in C_b^3(\R_+^{N-1})$, then $P_t^\eta F$ has continuous
state derivatives through order three up to every boundary face.
Let $T_k(t)$ be the Feynman--Kac semigroup of $A_k+V_k$, with
$V_1=0$, and let
\[
 (C_{32}W)(\boldsymbol{z};i,j,h):=\frac{q_i'''(z_i)}{2\eta}
               \1_{\{i=j=h\}}W(\boldsymbol{z};i,i).
\]
Then
\begin{align}
 DP_t^\eta F&=T_1(t)DF,&
 D^2P_t^\eta F&=T_2(t)D^2F,\label{fd:jets12}\\
 D^3P_t^\eta F&=T_3(t)D^3F+
       \int_0^tT_3(t-s)C_{32}D^2P_s^\eta F\,\d s.\label{fd:jets3}
\end{align}
For fixed mesh the derivatives are bounded on finite time intervals
and jointly continuous locally in $(t,\boldsymbol{z})$. Moreover
\begin{equation}\label{fd:backward}
 P_t^\eta F(\boldsymbol{z})=F(\boldsymbol{z})+\int_0^t\mathcal{L}_\eta P_s^\eta F(\boldsymbol{z})\,\d s.
\end{equation}
Consequently the backward continuation is $C^{1,2}$ up to the state boundary. If deterministic weights $w_i\ge0$ satisfy
$|D_iF|\le w_i$ for every $i$, then
\begin{equation}\label{fd:weighted}
 |D_iP_t^\eta F|\le(S_D^\eta(t)\boldsymbol{w})_i.
\end{equation}
\end{lemma}

The scalar $C^3$ semigroup input is
Hutzenthaler and Pieper~\cite[Lemma~3.1]{HP}. The argument below
uses no state derivative of order greater than three. Inequality
\eqref{fd:weighted} follows directly from the first representation
and the killed-walk marginal.

\begin{proof}[Proof of Lemma~\ref{fd:jets}]
Fix the mesh and the number of sites, and write
$\Lambda:=\{1,\ldots,N-1\}$. Throughout this proof,
$M_j:=\max_{i\in\Lambda}\norm{q_i^{(j)}}_\infty$, $j=1,2,3$.
We first prove the derivative formulas on a compact density cube and
then remove the cutoff. Constants in this proof may depend on the
mesh. On a closed cube the state derivatives extend continuously to the
boundary, with one-sided derivatives at the faces. The fundamental
theorem of calculus applies along coordinate segments.
Convergence in $C^m$ on the cube means uniform convergence of the
functions and their partial derivatives through order $m$.

\emph{Compact cutoff and auxiliary processes.}
Fix a smooth function $\theta:[0,2]\to[0,1]$ such that
$\theta=1$ on $[0,1]$, $\theta>0$ on $[0,2)$, and
$\theta(s)=2-s$ in a neighborhood of $2$. For $H\ge1$, put
\[
 q_{i,H}(r):=q_i(r)\theta(r/H),\qquad 0\le r\le2H.
\]
Then $q_{i,H}\in C^3([0,2H])$, equals $q_i$ on $[0,H]$, is positive
in the interior, and vanishes at both endpoints. Since $q_i(0)=0$
and $q_i>0$ to its right, $q_i'(0)\ge0$. At the upper endpoint,
$q_{i,H}'(2H)=-q_i(2H)/H<0$. Product differentiation gives
\begin{equation}\label{fd:cutoff-bounds}
\begin{aligned}
 0\le q_{i,H}(r)&\le M_1r,&
 \norm{q_{i,H}'}_\infty&\le C_\theta M_1,\\
 \norm{q_{i,H}''}_\infty&\le M_2+C_\theta M_1/H,&
 \norm{q_{i,H}'''}_\infty&\le M_3+C_\theta M_2/H+C_\theta M_1/H^2.
\end{aligned}
\end{equation}
Here $C_\theta$ depends only on the fixed cutoff. These bounds are
uniform in $H\ge1$, including when $q_i'(0)=0$. The compact-cube
construction below is carried out for each fixed $H$.
Write $D_H:=[0,2H]^{N-1}$, and put a superscript $H$ on operators constructed
with $q_{i,H}$. The linear drift $\mathbf{Q}_\eta\boldsymbol{z}$
points inward on $D_H$. The added marked drifts are
also inward because $q_{i,H}'(0)\ge0$ and $q_{i,H}'(2H)<0$; the diffusion
coefficients vanish on the corresponding faces.

For $k\ge1$, put $J_k:=\Lambda^k\cup\{\dagger\}$. Run $k$
independent nearest-neighbour walks, each jumping to either neighbour
at rate $1/(2\eta^2)$, and send their entire tuple to the single
absorbing state $\dagger$ at the first exit of any walk from $\Lambda$.
On live tuples this chain has generator
$\sum_{r=1}^k \mathbf{Q}_\eta^{(r)}$ acting on arrays extended by zero at the
endpoints. At $\dagger$ set the additional density drift, potential,
source, and derivative payoff equal to zero. The density itself
continues with the base lattice dynamics. This is a conservative
finite-chain realization of killing the entire marked payoff.
In particular, killed marks never create collisions at a common
cemetery state. The zeroth, scalar component is never killed.

The unweighted auxiliary process consists of this chain, independent
of the driving Brownian motions, together with the density SDE
prescribed by $A_k^H$ while the tuple is live. Its jump rates are
fixed and state-independent. Between its jumps the state drift is
Lipschitz and the diagonal coefficients satisfy
\[
 \left|\sqrt{q_{i,H}(x)/\eta}-\sqrt{q_{i,H}(y)/\eta}\right|^2
 \le \eta^{-1}\norm{q_{i,H}'}_\infty |x-y|.
\]
Since $q_{i,H}'$ is only $C^2$, we verify the $C^3$ drift hypothesis
of Hutzenthaler--Pieper, Theorem~4.1(i) \cite{HP}, by approximation.
For each $i$, choose $p_{i,n}\in C^\infty([0,2H])$ converging to
$q_{i,H}'$ in $C^1$, with $p_{i,n}(0)=q_{i,H}'(0)$ and
$p_{i,n}(2H)=q_{i,H}'(2H)$.
To obtain such functions, smoothly approximate $q_{i,H}'$ in $C^1$
and subtract the affine interpolant of the two endpoint errors.
Replace the added marked drift $q_{i,H}'$ by $p_{i,n}$, keeping the same
coefficient $\sqrt{q_{i,H}/\eta}$ in every approximant. For each fixed
mark tuple, Theorem~4.1(i) applies after rescaling: the diffusion
squares are $C^3$, positive in the interior and zero at the endpoints,
while the new smooth drift is inward on every face. Interlacing these
solutions at the index jump times constructs all approximants with
the same Brownian motions and marks.

The diagonal absolute-value estimate, obtained by smooth approximations
to $|\cdot|$ as in the proof of Lemma~\ref{fd:c1}, gives
for two approximants started at the same point
\[
 \sup_{t\le T}\E\norm{\boldsymbol{Z}_t^{(n)}-\boldsymbol{Z}_t^{(m)}}_{\ell^1}
 \le C_{H,T}\max_i\norm{p_{i,n}-p_{i,m}}_\infty.
\]
The drifts have uniformly bounded Lipschitz constants. For each
coordinate martingale difference, Doob's maximal inequality for square-integrable martingales and the
square-root modulus bound its expected supremum by
$C_{H,T}(\max_i\norm{p_{i,n}-p_{i,m}}_\infty)^{1/2}$. The drift difference is bounded
in expected integrated absolute value by
$C_{H,T}\max_i\norm{p_{i,n}-p_{i,m}}_\infty$. Hence
\[
 \lim_{n,m\to\infty}\E\sup_{t\le T}
 \norm{\boldsymbol Z_t^{(n)}-\boldsymbol Z_t^{(m)}}_{\ell^1}=0.
\]
The limit is adapted and cube-valued. In the path supremum norm,
the drift integrals converge in mean and the stochastic integrals converge
in mean square by the same estimates. The limit therefore solves the marked SDE with drift
$q_{i,H}'$. In the same-noise comparison of two solutions, each coordinate difference has zero local time at zero, and Tanaka's formula followed by Gronwall's inequality gives pathwise uniqueness and
\begin{equation}\label{fd:compact-state-coupling}
 \E\norm{\boldsymbol{Z}_t^{\boldsymbol{z}}-\boldsymbol{Z}_t^{\boldsymbol{z}'}}_{\ell^1}\le \e^{C_Ht}\norm{\boldsymbol{z}-\boldsymbol{z}'}_{\ell^1}
\end{equation}
when the mark paths agree. These statements apply successively between
the finitely many mark jumps on each bounded interval, including
the transition to $\dagger$. They give the unique joint law and its
Feller property, including all boundary starts. Equivalently, the
joint martingale problem is well posed: between successive jumps
it is the diagonal diffusion problem, and the finite-chain jump
rates are fixed. Its Feynman--Kac semigroup with bounded continuous
potential $V_k^H$ is strongly continuous on $C(D_H\times J_k)$
and preserves the closed subspace of functions vanishing at
$\dagger$. Its restriction to that subspace is the killed
Feynman--Kac semigroup used below.

\emph{Scalar diffusion and boundary derivatives.}
Hutzenthaler--Pieper, Lemma~3.1 \cite{HP}, applies to the scalar diffusion after the change of variables $r=2Hx$: its diffusion coefficient squared is
\[
 a_{i,H}(x)=\frac{q_{i,H}(2Hx)}{\eta(2H)^2},\qquad 0\le x\le1.
\]
It is $C^3$, positive in the interior and zero at the endpoints.
That lemma supplies preservation and strong continuity on $C^m$,
$0\le m\le3$. Lemma~3.8 supplies preservation for independent
coordinates, whose coefficients may differ. Scalar strong
continuity and approximation of $C^3$ functions by polynomials,
with the finite-dimensional $C^3$ bound from that lemma, also give
strong $C^3$ continuity of the coordinate product semigroup.
The combined drift--diffusion result in its Theorem~4.1 is stated
through $C^2$; the combined $C^3$ result below follows from splitting.

To identify the scalar derivative representations, set $b:=q_{i,H}/\eta$ and let $S_t$ be the scalar semigroup of $b\partial^2/2$. For a smooth $f$ and $\lambda$ above the $C^3$ semigroup growth bound, put $w:=\int_0^\infty\e^{-\lambda t}S_tf\,\d t$. The integral converges in $C^3$. On each compact interior subinterval the resolvent identity is
$bw''/2=\lambda w-f$. Its right side and $b$ are $C^3$, and $b>0$.
Thus $w''\in C^3$ there and $w\in C^5$ locally. Differentiating the
resolvent equation gives
\begin{align*}
 (\lambda-L_1)w'&=f',\\
 (\lambda-L_2-b''/2)w''&=f'',\\
 (\lambda-L_3-3b''/2)w'''&=f'''+(b'''/2)w'',
 \qquad L_k=\tfrac12b\partial^2+\tfrac k2b'\partial.
\end{align*}
The $L_k$ diffusion is the unique closed-interval solution of
\[
 \d Y_t=\tfrac k2b'(Y_t)\,\d t+\sqrt{b(Y_t)}\,\d B_t.
\]
Its drift is inward at both endpoints, and the same-noise estimate analogous to \eqref{fd:compact-state-coupling} proves Feller continuity there. Its scale density is proportional to $b^{-k}$. Because $b$ is
Lipschitz and vanishes at the endpoints,
\[
 b(r)\le C_H r,\qquad b(r)\le C_H(2H-r).
\]
Consequently the scale integrals diverge at both endpoints for every
$k\ge1$, even if $q_i'(0)=0$; an interior start cannot reach either
endpoint. When $q_i'(0)=0$, the auxiliary process started at zero may
be absorbing. The argument uses Feller continuity of the closed-interval
process and does not require an entrance boundary.

Apply stopped It\^o--Feynman--Kac to $w',w'',w'''$ on compact interior subintervals, first with a fixed terminal time. These functions are bounded and continuous on the closed interval and have at least two continuous derivatives locally in the interior. On exhausting the interior, the stopped exit contributions disappear because endpoint hitting is impossible on a finite time interval. Now take $\lambda$ larger than the bounded potentials and let the terminal time tend to infinity. This proves the derivative resolvent identities for interior starts.
Feller continuity extends their right sides, and continuity of the derivatives
extends their left sides, to both endpoints. Let $T^{(3)}(t)$ denote the
Feynman--Kac semigroup of the $L_3$ diffusion with potential $3b''/2$, and
write $R_\lambda^{(3)}g:=\int_0^\infty\e^{-\lambda s}T^{(3)}(s)g\,\d s$
for its resolvent. The identity for $w'''$ becomes
\[
 w'''=R_\lambda^{(3)}f'''+
       R_\lambda^{(3)}\bigl[(b'''/2)w''\bigr].
\]
Uniqueness of Laplace transforms, using strong $C^3$ continuity of $S_t$ and strong continuity of the Feynman--Kac semigroups, gives
\[
 (S_tf)'''=T^{(3)}(t)f'''+
       \int_0^tT^{(3)}(t-s)\bigl[(b'''/2)(S_sf)''\bigr]\,\d s.
\]
The first two orders follow in the same way. Approximation in $C^3$
extends these identities to $C^3$ inputs. Tensorization gives all
pure independent-coordinate derivative arrays. The linear drift generates
the flow $\boldsymbol{z}\mapsto\exp(t\mathbf{Q}_\eta)\boldsymbol{z}$. Its matrix is nonnegative with row sums
at most one, so it preserves $D_H$. The chain rule propagates
the derivative indices by independent killed walks; symmetry of
$\mathbf{Q}_\eta$ fixes the orientation of this action. This also proves
directly that a derivative array is zero after its first mark
is killed, whereas the scalar component is not killed.

\emph{Simultaneous splitting of the four arrays.}
Give $\mathcal E_{H,k}:=C(D_H\times\Lambda^k)$ the supremum norm, and
equip the direct sum
\[
 \mathcal E_H:=\bigoplus_{k=0}^3 C(D_H\times\Lambda^k),
 \qquad \Lambda^0:=\{\varnothing\},
\]
with the norm $\max_{0\le k\le3}\|w_k\|_\infty$ for $w=(w_0,w_1,w_2,w_3)$.
We identify each component for $k\ge1$ with the closed subspace of
$C(D_H\times J_k)$ that vanishes at $\dagger$.
On its $k$th component let $\mathcal M_k$ denote the generator of
the linear state drift $\mathbf{Q}_\eta\boldsymbol{z}$ together with
the killed index walks, and let $\mathcal D_k$ denote the generator
of pure coordinate diffusion together with the marked drift
$\sum_{r=1}^k q_{i_r,H}'(z_{i_r})D_{i_r}/(2\eta)$.
The latter freezes the marks. Thus the full diagonal generator is
$\mathcal M_k+\mathcal D_k+V_k^H$. For $k=0$ there are no marks
or potential. The only off-diagonal block is the bounded map
\[
 (C_{32}^Hw)(\boldsymbol{z};i,j,k)
   =\frac{q_{i,H}'''(z_i)}{2\eta}\1_{\{i=j=k\}}w(\boldsymbol{z};i,i),
 \qquad C_{32}^Hw(\boldsymbol{z};\dagger)=0.
\]
The preceding identities show that the jet
\[
 JF=(F,DF,D^2F,D^3F)
\]
intertwines each pure scalar semigroup with its corresponding block semigroup. The pure diffusion block includes $C_{32}^H$; the block generated by the $\mathcal M_k$ is diagonal. Therefore the same intertwining is exact for every finite product of the two pure semigroups.

We next prove convergence of these block products. For step size $h$,
realize each product of the two diagonal semigroups as follows.
During the first half of each interval $[jh,(j+1)h]$, double the linear
state drift $\mathbf{Q}_\eta\boldsymbol{z}$ and the index jump rates.
During the second half, double the coordinate diffusion generator and
the marked drift. The diagonal potential is also multiplied by two
during that second half. The diffusion coefficient itself is multiplied
by $\sqrt2$ when its generator is doubled. A complete cycle has transition
operator equal to the product of the two semigroups at time $h$.

For the unweighted state processes, bounded drift and diffusion coefficients give
\[
 \E\norm{\boldsymbol{Z}_t-\boldsymbol{Z}_s}_{\ell^1}^4\le C_{H,T}|t-s|^2,
 \qquad 0\le s,t\le T,
\]
uniformly in the step size. This gives tightness of the state paths in
$C([0,T],D_H)$ with the uniform metric. For $k\ge1$, the bounded total
jump rate gives tightness of the marks in $D([0,T],J_k)$ with the
Skorokhod $J_1$ topology. To identify a limit, take a function that is $C^2$
in the state for each mark tuple. On each full cycle, freeze its generator
integrands at the left endpoint. The two doubled half-cycle generators then
average exactly to $\mathcal M_k+\mathcal D_k$. The error tends to zero in
$L^1(\Omega)$ because the state oscillation on an interval of length $h$ tends
to zero uniformly in probability, the generator integrands are uniformly
continuous on the compact cube, and the probability of a mark jump on that
interval is at most $Ch$. The final incomplete cycle contributes at most $Ch$.
Passing the bounded martingale identities to a subsequential limit gives the
martingale problem for $A_k^H$. Its law is unique by the SDE argument above,
so the whole sequence converges.

The same reasoning applies to every convergent sequence of initial states and every sequence of terminal times converging in $[0,T]$. The limiting state paths are continuous, and the fixed-rate mark chains have no jump at a deterministic time. Hence terminal evaluations of continuous functions converge. Compactness of the initial state space now gives uniform convergence over initial states and bounded terminal-time intervals. For potentials, the same cycle-freezing argument replaces the doubled half-cycle integral by $\int V_k^H\,\d s$. Boundedness of the exponential weights and convergence of the path integrals give the identical uniform conclusion for the diagonal Feynman--Kac products. These conclusions also hold uniformly when the terminal function ranges over a compact subset of the relevant $C$ space: use a finite uniform-norm net and the common operator bound $\e^{T\norm{V_k^H}_\infty}$.

The off-diagonal block converges by a variation-of-constants argument. Let $A_k(h)$ be one full diagonal splitting step and let $B(h):\mathcal E_{H,2}\to\mathcal E_{H,3}$ be the off-diagonal block of that step. The pure diffusion variation-of-constants formula and strong continuity imply
\[
 \norm{B(h)}_{\mathcal E_{H,2}\to\mathcal E_{H,3}}\le Ch\e^{Ch},\qquad
 \big\|h^{-1}B(h)g-C_{32}^Hg\big\|_\infty\longrightarrow0
 \quad(h\downarrow0),
\]
uniformly for $g$ in compact subsets of $\mathcal E_{H,2}$. Because the only source is from order two to order three, the off-diagonal block of $n$ steps is exactly
\begin{equation}\label{fd:split-source-sum}
 \sum_{j=0}^{n-1}A_3(h)^{n-1-j}B(h)A_2(h)^j,
 \qquad h=t/n.
\end{equation}
Uniform diagonal convergence replaces $A_2(h)^jg$ by $T_2^H(jh)g$, uniformly in $j$. The latter functions form a compact set by strong continuity. Apply the preceding small-time formula to $B(h)$ and then uniform diagonal convergence on the resulting compact set of outputs. The total error in \eqref{fd:split-source-sum} tends to zero since $nh\le T$ and all diagonal operator norms are bounded. Its limit is the Riemann integral
\[
 \int_0^t T_3^H(t-s)C_{32}^H T_2^H(s)g\,\d s.
\]
This proves uniform convergence of all four block components, uniformly on bounded time intervals, for every initial jet.

The zeroth component is the cutoff lattice semigroup. For the split scalar functions, all derivatives through order three converge uniformly together with the functions. Integrating each derivative along a coordinate segment and taking limits identifies the first derivatives, and repeating the argument identifies the second and third derivatives, including one-sided boundary derivatives and all corner values. This proves the claimed jet formulas on $D_H$. In particular the limiting block evolution, whose diagonal parts are Feller semigroups and whose sole off-diagonal part is bounded, is strongly continuous. Its restriction to compatible jets therefore proves that $t\mapsto P_t^{\eta,H}F$ is continuous in $C^3(D_H)$.

\emph{Removal of the density cutoff and the backward equation.}
The uncut auxiliary SDEs exist up to explosion by the same local
construction. Their physical mass is $m(\boldsymbol{z})=\eta\sum_i z_i$.
The linear drift contributes
\[
 \eta\sum_{i=1}^{N-1}(\mathbf{Q}_\eta \boldsymbol{z})_i
      =-\frac{z_1+z_{N-1}}{2\eta}\le0.
\]
With at most three live marks the additional mass drift is at most
$3M_1/2$; after killing it is zero. For the cutoff systems,
\eqref{fd:cutoff-bounds} bounds this extra drift by
$3C_\theta M_1/2$, independently of $H$. Enlarging a constant $C$
to cover both bounds, stopping the nonnegative mass at the first
time a coordinate reaches a level $R$, and then using bounded
stopping times and localization of the stochastic integral, gives
\begin{equation}\label{fd:cutoff-exit}
 \Pp_{\boldsymbol{z}}\left(\sup_{s\le T}\max_i Z_i(s)\ge R\right)
 \le\frac{m(\boldsymbol{z})+CT}{\eta R}.
\end{equation}
For the uncut process the estimate is first applied below a larger localization level and then passed to the limit; it proves nonexplosion. Cut and uncut processes can be driven by the same Brownian motions and marks and agree until a coordinate reaches $H$. At fixed mesh their potentials and source coefficients have bounds independent of $H$.

Consequently all diagonal derivative representations converge uniformly for $t\le T$ and for initial states in a fixed compact subset of $\R_+^{N-1}$. The source representation has the same property: express its integrand by concatenating an order-three auxiliary process with an order-two process at the source time. This concatenated process still has at most three marks and satisfies \eqref{fd:cutoff-exit}, uniformly in the source time. Its bounded weights and source coefficient allow the identical coupling estimate, followed by integration over the source time. This proves local uniform convergence of the complete jets. Integration along coordinate segments again identifies their limits as the uncut derivatives. It also gives their joint local continuity in time and state. Their global boundedness at fixed mesh follows directly from the Feynman--Kac formulas, since the potentials and source are bounded.

Finally, on $D_H$ every $C^2$ function belongs to the domain of the scalar diffusion generator: spatial It\^o's formula gives $P_t^{\eta,H}f-f=\int_0^tP_s^{\eta,H}\mathcal{L}_\eta^Hf\,\d s$, and strong continuity on the compact state space gives the generator limit in the uniform norm. The $C^3$ preservation and continuity just proved thus imply
\[
 P_t^{\eta,H}F-F=\int_0^t\mathcal{L}_\eta^H P_s^{\eta,H}F\,\d s.
\]
On each fixed compact set of starting states the coefficients equal
the uncut coefficients for all sufficiently large $H$, and the
derivatives through order two converge uniformly for $s\le T$.
Passing to the limit gives
\[
 P_t^\eta F-F=\int_0^t \mathcal{L}_\eta P_s^\eta F\,\d s.
\]
Its integrand is jointly continuous locally, giving the stated time
differentiability and the backward $C^{1,2}$ regularity. Finally,
if $|D_iF|\le w_i$ for deterministic $w_i\ge0$, the first-order
representation has no potential and is killed at the mark exit.
Its mark marginal has semigroup $S_D^\eta$, so
\[
 |D_iP_t^\eta F(\boldsymbol{z})|\le (S_D^\eta(t)\boldsymbol{w})_i.
\]
This uses only the marginal law of the mark, without asserting
independence of the density and mark processes.
\end{proof}

\subsection{Heat-kernel and collision estimates}
The heat-kernel bounds control differences in the derivative indices.
The collision bounds control the Feynman--Kac weights in the Hessian
representation and the source in the third-derivative representation.
We state these estimates separately before using them to bound the
backward expectations.

All index differences keep $\boldsymbol{z}$ fixed. Assign an array the value
zero whenever an index is $0$ or $N$, and write
$\delta_i a_i:=a_{i+1}-a_i$ and
$\Delta_Da_i:=a_{i-1}-2a_i+a_{i+1}$, including boundary edges.
Fix a time horizon $T\ge t_k$.

\begin{lemma}\label{fd:heat-estimates}
For the killed kernel $K_D^\eta(t;i,j)$, the following bounds hold
uniformly in $\eta\le1$ and $0<t\le T$:
\begin{enumerate}[label=\textup{(\roman*)},ref=\roman*,leftmargin=*,itemsep=3pt]
\item\label{fd:heat0}
$\sup_{i,j}K_D^\eta(t;i,j)\le C_T(1\wedge\eta t^{-1/2})$;
\item\label{fd:heat1}
$\norm{\delta S_D^\eta(t)}_{\infty\to\infty}
       \le C_{T,K}(1\wedge\eta t^{-1/2})$;
\item\label{fd:heat2}
$\norm{\Delta_DS_D^\eta(t)}_{\infty\to\infty}
       \le C_{T,K}(1\wedge\eta^2/t)$;
\item\label{fd:heatpoint}
$\sup_{i,j}|\delta_iK_D^\eta(t;i,j)|
       \le C_{T,K}(1\wedge\eta^2/t)$;
\item\label{fd:diagheat}
For every array $\boldsymbol{b}=(b_i)_{i=1}^{N-1}$,
\[
 \norm{\delta_i(S_D^\eta(t)\otimes S_D^\eta(t))
       (\1_{\{i=j\}}b_i)}_\infty
       \le C_{T,K}(1\wedge\eta^2/t)\norm{\boldsymbol{b}}_\infty.
\]
\end{enumerate}
\end{lemma}

\begin{proof}
For completeness, the unrestricted-walk Fourier kernel is
\[
 k_t(n)=\frac1{2\pi}\int_{-\pi}^{\pi}
       \exp\{-t\eta^{-2}(1-\cos\theta)\}\e^{-\mathrm i n\theta}\,\d\theta.
\]
Its supremum is bounded by $C(1\wedge\eta/\sqrt t)$, using
$1-\cos\theta\ge c\theta^2$ for $|\theta|\le\pi$.
The differences $d_t(n)=k_t(n)-k_t(n+1)$, $n\ge0$, solve the
cooperative half-line system with the ordinary second-difference equation
for $n\ge1$ and
$\dot d_t(0)=(d_t(1)-3d_t(0))/(2\eta^2)$.
Its initial data are nonnegative, so positivity of that system gives
$d_t(n)\ge0$. Thus symmetry and unimodality give
$\sum_n|k_t(n+1)-k_t(n)|=2k_t(0)$.
Convolution at two half-times gives both the second-difference
$\ell^1$ bound and the first-difference supremum bound.
Periodization gives the corresponding estimates on the circle of
length $4K$; its constant mode is bounded by $C\eta/K$ and is
absorbed on $t\le T$ at fixed $K>0$.
Odd reflection at $0,N$ gives the killed estimates above, including
the differences adjacent to the endpoints. Positivity and subunit
row sums then yield part~\textup{(\ref{fd:diagheat})}.
\end{proof}

\begin{lemma}\label{fd:collision-estimates}
Let $I,J,H$ be independent walks with generator $\mathbf{Q}_\eta$, killed at $0,N$.
Then the following bounds hold uniformly over their live initial indices:
\begin{equation}\label{fd:collisions}
 \sup\Pp(I_t=J_t\text{ live})\le C(1\wedge\eta/\sqrt t),\qquad
 \sup\Pp(I_t=J_t=H_t\text{ live})\le C(1\wedge\eta^2/t).
\end{equation}
For $k\le3$, let $I^1,\ldots,I^k$ be independent such walks, write
$I_0=(I_0^1,\ldots,I_0^k)$, and let $\zeta$ be their first killing time.
Then, for every $\beta,T<\infty$,
\begin{equation}\label{fd:collisionexp}
 \sup_{\eta,I_0}\E\exp\left\{\frac\beta\eta
   \int_0^{T\wedge\zeta}\sum_{a<b}\1_{\{I_s^a=I_s^b\}}\,\d s\right\}
       \le C_{\beta,T},
\end{equation}

where the supremum ranges over the lattice spacings and live initial indices.
\end{lemma}

\begin{proof}
Killing can only decrease the corresponding unrestricted collision
probabilities. The heat-kernel bound therefore gives
\eqref{fd:collisions}. To prove \eqref{fd:collisionexp}, the expected
pair occupation multiplied by $\eta^{-1}$ over an interval of
length $t$ is at most $C\sqrt t$. The ordered-integral expansion
of the exponential is bounded by a geometric series on an
interval with $C\beta\sqrt t<1$. Iterating these intervals by
the Markov property proves the pair estimate for arbitrary $T$.
H\"older's inequality over at most three pairs proves
\eqref{fd:collisionexp}. This argument needs no independence
between distinct pair occupation times.
\end{proof}

\subsection{Uniform derivative bounds}
For $\phi\in C_c^\infty((-K,K))_+$, write
\[
 E_\phi^\eta(\boldsymbol z):=\exp\left\{-\eta\sum_i z_i\phi(x_i)\right\}.
\]
We now collect the derivative bounds needed for the comparison in
one norm. Its gradient and Hessian index terms are chosen to make
the transport and covariance errors tend to zero; the third derivative
controls the sources in the equations for those terms.
Let $\ell_\eta:=1+\log(1+\eta^{-2})$ and set
\begin{align}\label{fd:testnorm}
 \norm F_{\mathcal X_{\eta,D}}:={}&\norm F_\infty
 +\eta^{-1}\norm{DF}_\infty+\eta^{-2}\norm{D^2F}_\infty
 +\eta^{-5/2}\norm{D^3F}_\infty\notag\\
 &+\eta^{-2}\norm{\delta DF}_\infty
 +(\eta^3\ell_\eta)^{-1}\norm{\Delta_DDF}_\infty
 +\eta^{-5/2}\norm{\delta_iD_{ij}F}_\infty.
\end{align}
Derivatives are bounded continuous state derivatives. Undifferenced
arrays and second index differences are maximized over indices $1,\ldots,N-1$;
first differences range over all edges $i=0,\ldots,N-1$, including
both endpoint edges. All other indices range over $\{1,\ldots,N-1\}$,
and state suprema range over the orthant. We use the stated zero index-boundary
convention. The scalar function has no zero
boundary convention. For each fixed mesh this is an equivalent
norm on $C_b^3(\R_+^{N-1})$.

\begin{lemma}\label{fd:mesh}
Fix $K,T,M_1,M_2,M_3$. Then, uniformly in $\eta\le1$,
\begin{equation}\label{fd:stable}
 \sup_{t\le T}\norm{P_t^\eta F}_{\mathcal X_{\eta,D}}
       \le C_*\norm F_{\mathcal X_{\eta,D}}.
\end{equation}
If $\phi\in C_c^\infty((-K,K))_+$, then
the function $E_\phi^\eta$ has uniformly
bounded $\mathcal X_{\eta,D}$ norm, and multiplication by
$E_\phi^\eta$ is bounded in this norm, uniformly in the mesh.
\end{lemma}
\begin{proof}
Put $A:=\norm F_{\mathcal X_{\eta,D}}$. Lemma~\ref{fd:jets} and
\eqref{fd:collisionexp} give
$\norm{DP_t^\eta F}_\infty\le A\eta$ and
$\norm{D^2P_t^\eta F}_\infty\le C_*A\eta^2$.
The source in \eqref{fd:jets3} has magnitude at most
$C_*A\eta\1_{\{I=J=H\}}$. H\"older's inequality with
exponents $4$ and $4/3$ bounds its expected Feynman--Kac weight by
$C_*A\eta(1\wedge\eta^2/s)^{3/4}$. Since
\[
 \int_0^T(1\wedge\eta^2/s)^{3/4}\,\d s\le C_T\eta^{3/2},
\]
we get $\norm{D^3P_t^\eta F}_\infty\le C_*A\eta^{5/2}$.

\par\begingroup
We next prove the index estimates on a density cutoff cube at fixed mesh.
Lemma~\ref{fd:jets} has already established strong $C^3$ continuity on
this cube. Thus the first two derivative arrays have continuous trajectories
in $C^1$, which is the hypothesis needed in Lemma~\ref{fd:c1}; no fourth
state derivative is used. By~\eqref{fd:cutoff-bounds}, the estimates below
are uniform in the density cutoff, which we remove at fixed $\eta$ after
the estimates have been established. Their constants may depend on the
fixed reference coefficient through $M_1,M_2,M_3$. We suppress the cutoff
parameter in the following formulas.
Write $G_t:=DP_t^\eta F$ and $W_t:=D^2P_t^\eta F$.
\par\endgroup

Since $P_t^\eta$ acts on the state and $S_D^\eta(t)$ on the index,
\eqref{fd:g-duhamel} reads
\[
 G_t=P_t^\eta S_D^\eta(t)DF+
       \int_0^tP_{t-s}^\eta S_D^\eta(t-s)H_s\,\d s,
 \qquad
 H_{i,s}(\boldsymbol{z}):=\frac{q_i'(z_i)}{2\eta}W_{ii,s}(\boldsymbol{z}).
\]
We have $\norm{H_s}_\infty\le C_*A\eta$ for $0\le s\le T$.
Applying the first and second index differences to $S_D^\eta$ in this
formula and integrating the bounds in
Lemma~\ref{fd:heat-estimates}\textup{(\ref{fd:heat1}), (\ref{fd:heat2})} gives
\begin{equation}\label{fd:indexgradient}
 \norm{\delta G_t}_\infty\le C_*A\eta^2,\qquad
 \norm{\Delta_DG_t}_\infty\le C_*A\eta^3\ell_\eta.
\end{equation}
Here $\int_0^T(1\wedge\eta/\sqrt s)\,\d s\le C_T\eta$
and $\int_0^T(1\wedge\eta^2/s)\,\d s\le C_T\eta^2\ell_\eta$.
For the Hessian the sources are
\[
 R_{ij}:=\frac{q_i'(z_i)D_iW_{ij}+q_j'(z_j)D_jW_{ij}}{2\eta},
 \qquad
 B_{ij}:=\frac{q_i''(z_i)}{2\eta}\1_{\{i=j\}}W_{ii}.
\]
Their magnitudes are $C_*A\eta^{3/2}$ and
$C_*A\eta\1_{\{i=j\}}$, respectively. The first gains a factor
$\eta$ from Lemma~\ref{fd:heat-estimates}\textup{(\ref{fd:heat1})}; the second gains
$\eta^2\ell_\eta$ from Lemma~\ref{fd:heat-estimates}\textup{(\ref{fd:diagheat})}. Thus
\begin{equation}\label{fd:indexhessian}
 \norm{\delta_iW_{ij,t}}_\infty\le C_*A\eta^{5/2},
\end{equation}
using $\eta^3\ell_\eta\le C\eta^{5/2}$.
For the homogeneous initial-array terms, odd reflection followed
by periodic convolution preserves their first- and second-index
difference bounds. The state semigroup is a contraction commuting
with all these index operators. This also applies separately to
either Hessian index. The derivative bounds are uniform in the cutoff $H$.
For each fixed state $\boldsymbol z$, the local convergence proved in
Appendix~\ref{fd:jets-proof} gives the same bounds for the uncut system
as $H\to\infty$. Taking the supremum over $\boldsymbol z\in\R_+^{N-1}$
gives the asserted norm bounds.

Finally
$D_{i_1}\cdots D_{i_k}E_\phi^\eta
=(-\eta)^k\phi(x_{i_1})\cdots\phi(x_{i_k})E_\phi^\eta$.
Smoothness and vanishing near the endpoints give its index
difference bounds. The product rule proves the multiplication
assertion; Hessian index differences of a product use the
first-gradient difference bound in \eqref{fd:testnorm}.
\end{proof}

Take $K$ large enough that all $\phi_j$ are supported in $(-K,K)$.
For the functions $h_s$ in \eqref{fd:laplace-backward},
Lemma~\ref{fd:mesh} and the backward recursion~\eqref{fd:recursion} give
\begin{align}\label{fd:meshbounds}
 \norm{Dh_s}_\infty&\le C_*\eta,&
 \norm{D^2h_s}_\infty&\le C_*\eta^2,&
 \norm{D^3h_s}_\infty&\le C_*\eta^{5/2},\notag\\
 \norm{\delta Dh_s}_\infty&\le C_*\eta^2,&
 \norm{\Delta_DDh_s}_\infty&\le C_*\eta^3\ell_\eta,&
 \norm{\delta_iD_{ij}h_s}_\infty&\le C_*\eta^{5/2}.
\end{align}
These continuations take values in $[0,1]$.

\subsection{Bounds for the backward functions}\label{fd:backward-bounds-proof}
We use the distance from the supports of the test functions to the
spatial endpoints. Fix $u_0\in C_b(\R)_+\cap L^1(\R)$, put
$B:=\norm{u_0}_\infty$, and take $T\ge t_k$.

\begin{lemma}\label{fd:boundary}
Suppose $\operatorname{supp}\phi_j\subset[-R_\phi,R_\phi]$
and $R_\phi<K$. Put $M_\phi:=\sum_j\norm{\phi_j}_\infty$.
Then
\begin{equation}\label{fd:gradientweight}
 |D_ih_s|\le\eta\sum_{j:t_j\ge s}
             (S_D^\eta(t_j-s)\phi_j)_i,
\end{equation}
where the tests in this formula denote their lattice samples. In
particular
\begin{equation}\label{fd:gradientedge}
 |D_1h_s|,\ |D_{N-1}h_s|
       \le\frac{\eta^2M_\phi}{K-R_\phi}.
\end{equation}
\begingroup
For a weak solution $u$ on $\R$ with initial density $u_0$ and any stopping
time $\tau\le T$,
\begin{equation}\label{fd:boundaryerror}
 \frac{1}{2\eta^2}\E\int_0^\tau
       \bigl|u_s(-K)\,D_1h_s+u_s(K)\,D_{N-1}h_s\bigr|\,\d s
 \le\frac{M_\phi BT}{K-R_\phi}.
\end{equation}
\endgroup
\end{lemma}
\begin{proof}
Multiplication by $E_{\phi_j}^\eta$ adds at most
$\eta\phi_j$ to the gradient bound, since both scalar factors
are in $[0,1]$. Induction using \eqref{fd:weighted} proves
\eqref{fd:gradientweight}. A walk starting at site $1$ must
reach site $\lceil(K-R_\phi)/\eta\rceil$ before zero to see a
nonzero test value. Its gambler's-ruin probability is at most
$\eta/(K-R_\phi)$. The finite time constraint only reduces this
probability. Applying the same argument at the other endpoint
gives \eqref{fd:gradientedge}.
By Lemma~\ref{fd:mean-exit}, $\E[u_s(\pm K)]\le B$.
Using \eqref{fd:gradientedge}, the expected absolute value of the integrand
is at most $BM_\phi/(K-R_\phi)$. Integrating up to $T$ gives
\eqref{fd:boundaryerror} for every stopping time bounded by $T$.
\end{proof}

\begin{proof}[Proof of Lemma~\ref{fd:cone}]
Each $E_{\phi_j}^\eta$ is nonnegative and decreasing, with nonnegative
second derivatives. The first two representations in
Lemma~\ref{fd:jets} preserve these signs because their Feynman--Kac
weights are nonnegative. Products preserve the signs by the product rule,
so the backward recursion~\eqref{fd:recursion} gives
$D_i h_s\le0$ and $D_{ij}h_s\ge0$.
The bounds in \eqref{fd:meshbounds} imply
\eqref{fd:comparison-derivatives} and \eqref{fd:comparison-mixed-difference}.
Since the killed-walk semigroup
is a contraction, \eqref{fd:gradientweight} gives
$|D_i h_s|\le\eta\sum_j\norm{\phi_j}_\infty$.
Finally, \eqref{fd:gradientedge} with $R_\phi=R_H$ gives
\eqref{fd:comparison-edge}.
\end{proof}

\subsection{Derivative bounds for cylinder functions}\label{fd:cylinder-bounds-proof}
\begingroup
\begin{lemma}\label{fd:cylinder-derivatives}
With $t,K,\Psi,\phi_1,\ldots,\phi_d$ as in
Proposition~\ref{fd:cylinders}, set
\[
 \zeta_\alpha(\boldsymbol z):=\eta\sum_i z_i\phi_\alpha(x_i),\qquad
 \Phi(\boldsymbol z):=\Psi(\zeta_1(\boldsymbol z),\ldots,\zeta_d(\boldsymbol z)).
\]
Then $h_s:=P_{t-s}^\eta\Phi$ satisfies
\eqref{fd:comparison-signs}--\eqref{fd:comparison-edge} for $0\le s\le t$,
with $A_\Psi,R_\phi$ in place of $\sum_j\norm{\phi_j}_\infty,R_H$,
respectively. The constant $C_*$ may also depend on $\Psi$.
\end{lemma}
\endgroup
\begin{proof}
For $r=1,2,3$, the chain rule gives
\[
 D_{i_1}\cdots D_{i_r}\Phi(\boldsymbol{z})
 =\eta^r
   \sum_{\alpha_1,\ldots,\alpha_r=1}^d
   \partial_{\alpha_1\cdots\alpha_r}\Psi(\zeta(\boldsymbol{z}))
   \prod_{\ell=1}^r\phi_{\alpha_\ell}(x_{i_\ell}).
\]
Thus $\Phi\in C_b^3(\R_+^{N-1})$, with derivative bounds of orders
$\eta,\eta^2,\eta^3$. Index differences keep $\boldsymbol{z}$, and hence
$\zeta(\boldsymbol{z})$, fixed. The first and second index differences of
$D\Phi$ are $O(\eta^2)$ and $O(\eta^3)$, respectively, and the
first index differences of $D^2\Phi$ are $O(\eta^3)$.
The weights vanish near the spatial endpoints, so these estimates
also hold with the zero index-boundary convention.
Consequently $\norm{\Phi}_{\mathcal X_{\eta,D}}$ is bounded uniformly
in $\eta$, and Lemma~\ref{fd:mesh} gives the mesh estimates for
$h_s$, uniformly in $0\le s\le t$.

\par\begingroup
The derivative representations in Lemma~\ref{fd:jets} preserve
$D_i\Phi\le0$ and $D_{ij}\Phi\ge0$, so
$D_i h_s\le0$ and $D_{ij}h_s\ge0$. Moreover, if
$0\le\Psi\le1$, the Markov property gives $0\le h_s\le1$.
\par\endgroup
Set
$\omega_i:=\sum_\alpha\norm{\partial_\alpha\Psi}_\infty
\phi_\alpha(x_i)$.
By \eqref{fd:weighted},
\[
 |D_i h_s|\le\eta(S_D^\eta(t-s)\omega)_i\le\eta A_\Psi.
\]
Starting one site from either endpoint, the symmetric walk
reaches the support of $\omega$ before it is killed with probability at most
$1/\lceil(K-R_\phi)/\eta\rceil\le\eta/(K-R_\phi)$. Thus
\[
 |D_1h_s|,\ |D_{N-1}h_s|
       \le\frac{\eta^2A_\Psi}{K-R_\phi}.
\]
\end{proof}

\section{Perturbation by a first-order operator}\label{fd:c1-proof}

We prove a variation-of-constants formula on $C^1$ functions and apply it to the derivative arrays of the cutoff lattice semigroup.

\begin{lemma}\label{fd:c1}
Let $E:=\prod_{a=1}^d[0,R_a]$ and let $J$ be a finite set. Let $I$ be a continuous-time Markov chain on $J$ with fixed rates, independent of a $d$-dimensional Brownian motion. Consider the two equations, coupled with this same chain and Brownian motion,
\begin{align*}
 \d X_t^a&=A_a(X_t,I_t)\d t+\sigma_a(X_t^a)\d B_t^a,\\
 \d Y_t^a&=\bigl[A_a(Y_t,I_t)+\beta_a(Y_t,I_t)\bigr]\d t
                  +\sigma_a(Y_t^a)\d B_t^a.
\end{align*}
Assume that both equations have pathwise unique solutions in $E$, that $A$ and $\beta$ are Lipschitz in the state uniformly in the mark, and that the continuous coefficients satisfy
\[
 |\sigma_a(r)-\sigma_a(s)|^2\le C|r-s|.
\]
For $(x,i)\in E\times J$, let $\E_{x,i}$ denote expectation for the
coupled processes with $X_0=Y_0=x$ and $I_0=i$.
Let $V\in C(E\times J)$ be real-valued and define
\[
 \mathsf S_tf(x,i):=\E_{x,i}f(X_t,I_t),\qquad
 \mathsf U_tf(x,i):=\E_{x,i}\left[
    \e^{\int_0^tV(Y_s,I_s)\d s}f(Y_t,I_t)\right].
\]
Here $C^1(E\times J)$ refers to state derivatives, continuous up to
every face, with norm $\norm f_\infty+\norm{Df}_\infty$.
Derivatives at a face are one-sided, and the fundamental theorem
of calculus holds along every segment in the rectangle.
If $g\in C^1(E\times J)$ and
$[0,T]\ni s\mapsto\mathsf U_sg$ is continuous in $C^1(E\times J)$, then, for $0\le t\le T$,
\begin{equation}\label{fd:c1-duhamel}
 \mathsf U_tg=\mathsf S_tg+
 \int_0^t\mathsf S_{t-s}
   \left[\beta\cdot D(\mathsf U_sg)+V\mathsf U_sg\right]\d s.
\end{equation}
\end{lemma}

\begin{proof}
Write $B_h:=(\mathsf U_h-\mathsf S_h)/h$ and
$\mathcal Df:=\beta\cdot Df+Vf$. We first show that
\begin{equation}\label{fd:c1-difference}
 \lim_{h\downarrow0}\norm{B_hf-\mathcal Df}_\infty=0
\end{equation}
uniformly for $f$ in compact subsets of $C^1(E\times J)$.

To bound $B_h$ on $C^1$, write $\Delta_t:=Y_t-X_t$. Apply It\^o's
formula in each coordinate to smooth convex approximations $\varphi_n$
of the absolute value with $|\varphi_n'|\le1$ and
$|r|\varphi_n''(r)\le2/n$. Such approximations exist since
$\int_{0+}\d r/r=\infty$. The noise modulus bounds the second-order
term by $Ct/n$ in each coordinate. Letting $n\to\infty$ and using
the Lipschitz bound on $A$ and boundedness of $\beta$ gives
\[
 \E\norm{\Delta_t}_{\ell^1}
 \le C\int_0^t\E\norm{\Delta_s}_{\ell^1}\,\d s+Ct.
\]
Hence Gronwall's inequality gives
\begin{equation}\label{fd:c1-coupling}
 \sup_{x,i}\E_{x,i}\norm{Y_h-X_h}_{\ell^1}\le C_T h,\qquad 0\le h\le T.
\end{equation}
The bound on $Df$ controls the change from $f(X_h,I_h)$ to $f(Y_h,I_h)$,
and the exponential weight differs from $1$ by at most
$\e^{h\norm V_\infty}-1$. Thus
\begin{equation}\label{fd:c1-uniform-bound}
 \norm{B_hf}_\infty\le C_T\norm f_{C^1},\qquad 0<h\le T.
\end{equation}

Both semigroups are strongly continuous on $C(E\times J)$. Indeed, for
two copies of either equation started at $x,y$ with the same chain and
Brownian motion, the same absolute-value estimate bounds the expected
distance at time $s\le T$ by $C_T\norm{x-y}_{\ell^1}$. Uniform continuity of
$f$ and $V$ then gives the Feller property. Bounded coefficients give
$\E_{x,i}[\norm{X_h-x}_2^2+\norm{Y_h-x}_2^2]\le C_T h$ uniformly
in $(x,i)$, and the probability of a mark jump is $O(h)$. These bounds
give strong continuity at zero.

Suppose that $f(\cdot,i)$ is smooth on a neighbourhood of $E$ for each
$i\in J$. Let $\mathcal Lf$ denote the drift in It\^o's formula for
$f(X_t,I_t)$. The two equations have the same diffusion coefficients
and jump rates, so It\^o's formula for the two expectations gives
\[
 B_hf=\frac1h\int_0^h
 \bigl[\mathsf U_s(\mathcal Lf+\mathcal Df)-\mathsf S_s\mathcal Lf\bigr]\,\d s
 \longrightarrow\mathcal Df
 \quad\text{in }C(E\times J).
\]
To approximate $f\in C^1(E\times J)$ in the $C^1$ norm, first contract
the argument slightly toward the centre of the rectangle in each mark,
then mollify on the resulting neighbourhood of $E$. Since $\mathcal D$ is bounded
from $C^1$ to $C$, \eqref{fd:c1-uniform-bound} extends the convergence
to all $f\in C^1$. The same bound applied to a finite net gives uniform
convergence on compact subsets, as asserted in \eqref{fd:c1-difference}.

For fixed $t>0$ and $h=t/n$, the semigroup property gives
\[
 \mathsf U_tg-\mathsf S_tg
 =\sum_{j=0}^{n-1}\mathsf S_{(n-1-j)h}
        (\mathsf U_h-\mathsf S_h)\mathsf U_{jh}g.
\]
The set $\{\mathsf U_sg:0\le s\le t\}$ is compact in $C^1$ by hypothesis. Applying \eqref{fd:c1-difference} uniformly on this set changes the right side to
\[
 h\sum_{j=0}^{n-1}\mathsf S_{t-h-jh}\mathcal D\mathsf U_{jh}g+o(1).
\]
Strong continuity of $\mathsf S$ and continuity of $s\mapsto\mathcal D\mathsf U_sg$ make these sums converge in $C(E\times J)$ to the integral in \eqref{fd:c1-duhamel}.
\end{proof}

\paragraph{Application to derivative arrays.}
Fix $\eta,N,H$, write $P_t^{\eta,H}$ for the cutoff scalar semigroup, and set $S_D^\eta(t):=\exp(t\mathbf{Q}_\eta)$. For $k=1,2$, let
\[
 \mathsf S_t^{(k)}:=P_t^{\eta,H}(S_D^\eta(t))^{\otimes k},\qquad
 \beta_k(\boldsymbol{z},I):=\frac1{2\eta}\sum_{r=1}^kq_{i_r,H}'(z_{i_r})e_{i_r}.
\]
The state and index operators here commute. Take $V_1=0$ and
$V_2(\boldsymbol{z},i,j):=\1_{\{i=j\}}q_{i,H}''(z_i)/(2\eta)$ on live tuples.
For applying Lemma~\ref{fd:c1}, use the conservative
chain on $J_k$ and put $\beta_k=V_k=0$ at $\dagger$.
Extend every derivative array by zero there. Both the base and
auxiliary processes stay in the cube, and the added drifts are
bounded Lipschitz functions. Moreover,
\[
 \left|\sqrt{q_{i,H}(r)/\eta}-\sqrt{q_{i,H}(s)/\eta}\right|^2
 \le\eta^{-1}\norm{q_{i,H}'}_\infty|r-s|.
\]
The compact-cube $C^3$ continuity supplied by Lemma~\ref{fd:jets} implies that
$t\mapsto D P_t^{\eta,H}F$ and $t\mapsto D^2P_t^{\eta,H}F$ are
continuous in $C^1$ whenever $F\in C^3$ on the cube. The zero
cemetery extension preserves this continuity.
Lemma~\ref{fd:c1} therefore gives, after restriction
to live tuples and with all quantities evaluated for the cutoff system,
\begin{align}
 G_t&=\mathsf S_t^{(1)}DF+
       \int_0^t\mathsf S_{t-s}^{(1)}H_s\d s,\label{fd:g-duhamel}\\
 W_t&=\mathsf S_t^{(2)}D^2F+
       \int_0^t\mathsf S_{t-s}^{(2)}(R_s+B_s)\d s,\label{fd:w-duhamel}
\end{align}
where
\begin{align*}
 (H_s)_i&:=\frac{q_{i,H}'(z_i)}{2\eta}(W_s)_{ii},\\
 (R_s)_{ij}&:=\frac{q_{i,H}'(z_i)D_i(W_s)_{ij}
                         +q_{j,H}'(z_j)D_j(W_s)_{ij}}{2\eta},\\
 (B_s)_{ij}&:=\frac{q_{i,H}''(z_i)}{2\eta}
                   \1_{\{i=j\}}(W_s)_{ii}.
\end{align*}
Thus these formulas use at most three state derivatives of the scalar semigroup. The heat-kernel estimates apply to these cutoff identities with constants depending on the uniform bounds on $q_{i,H}',q_{i,H}'',q_{i,H}'''$. The local uniform convergence and exit estimate in Lemma~\ref{fd:jets} then pass the bounds to the uncut system.

\section{Comparison for cylinder functions}\label{fd:cylinder-comparison-proof}

\begin{proof}[Proof of Proposition~\ref{fd:cylinders}]
At $t=0$ the initial values agree. For $t>0$, first take
$0\le\Psi\le1$. Use $h_s=P_{t-s}^\eta\Phi$ from
Lemma~\ref{fd:cylinder-derivatives}, where $\Phi$ evaluates $\Psi$ at
the lattice sums $\eta\sum_i z_i\phi_\alpha(x_i)$ and $P^\eta$ is the
semigroup for $q_0$. Then $h_s$ satisfies \eqref{fd:semigroup-backward}.
Put $Z_i(s):=\eta^{-1}X_s(\chi_i)$, so
$Z_i(0)=v_i^\eta$. For $\sigma=t\wedge\tau_R$ or $\sigma=t$, It\^o's
formula and Lemma~\ref{fd:hats} give, with derivatives evaluated at
$\boldsymbol Z(s)$,
{
\[
\begin{aligned}
 \E[h_\sigma(\boldsymbol Z(\sigma))]-h_0(\boldsymbol v^\eta)
 ={}&\frac1{2\eta^2}\E\int_0^\sigma
   \bigl(u_s(-K)D_1h_s+u_s(K)D_{N-1}h_s\bigr)\,\d s\\
 &+\frac1{2\eta^2}\E\int_0^\sigma\sum_i D_{ii}h_s
   \int_\R\chi_i(x)(q-q_0)(x,u_s(x))\,\d x\,\d s+o(1).
\end{aligned}
\]}
The stochastic integral has mean zero by \eqref{fd:hatbracket},
$|D_i h_s|\le\eta A_\Psi$ and $\E X_s(1)=m$. The error tends to zero as
$\eta\downarrow0$, uniformly in $R$. Indeed, summation by parts pairs
$u_s(x_i)-Z_i(s)$ with
$(D_{i-1}h_s-2D_i h_s+D_{i+1}h_s)/(2\eta^2)$, giving an integrated
error of order $\sqrt\eta(1+\log(1+\eta^{-2}))$ by \eqref{fd:haterror}
and \eqref{fd:comparison-derivatives}. On each cell the linear weights
and \eqref{fd:comparison-mixed-difference} give
{
\[
 \left|\sum_{i,j}D_{ij}h_s\chi_i\chi_j-\sum_iD_{ii}h_s\chi_i\right|
 \le 2\max_{0\le i<N,\,1\le j<N}|D_{i+1,j}h_s-D_{ij}h_s|
 \le C\eta^{5/2}.
\]}
Since $q(x,r)\le Cr$, this contributes $O(\sqrt\eta)$ by
\eqref{fd:solution-estimates}. Under $\chi_i$, replacing $q_0(x_i,Z_i(s))$
by $q_0(x_i,u_s(x))$ costs $O(\sqrt\eta)$ by \eqref{fd:haterror},
$|D_{ii}h_s|\le C\eta^2$ and condition~\textup{(\ref{fd:reference-density})}.
Replacing $x_i$ by $x$ then costs $o(1)$ by
condition~\textup{(\ref{fd:reference-space})}, $\sum_i\chi_i\le1$ and
$\E X_s(1)=m$.

The term containing $u_s(\pm K)$ lies in $[-b_K,0]$, where
$b_K:=A_\Psi BT/(K-R_\phi)$, by the endpoint derivative bound and
$\E u_s(\pm K)\le B$. At time $t$, linear interpolation of the
$\phi_\alpha$ and $\E X_t(1)=m$ give
{
\[
 \left|\E\Phi(\boldsymbol Z(t))-
 \E\Psi\bigl(X_t(\phi_1),\ldots,X_t(\phi_d)\bigr)\right|
 \le m\eta\sum_{\alpha=1}^d
       \norm{\partial_\alpha\Psi}_\infty\norm{\phi_\alpha'}_\infty .
\]}
For the reference solution take $\sigma=t$. The coefficient
difference vanishes, so for some $e_\eta\to0$,
\begin{equation}\label{fd:cylinder-reference}
 -b_K-e_\eta
 \le
 \E\!\left[\Psi\bigl(X_t^0(\phi_1),\ldots,X_t^0(\phi_d)\bigr)\right]
       -h_0(\boldsymbol v^\eta)
 \le e_\eta.
\end{equation}
For $u$ take $\sigma=t\wedge\tau_R$. Since $D_{ii}h_s\ge0$,
the term containing $q-q_0$ is nonnegative if $q_0\le q$ on
$[-K,K]\times[0,R]$ and nonpositive under the reverse order.
Replacing $h_\sigma(\boldsymbol Z(\sigma))$ by $\Phi(\boldsymbol Z(t))$
in expectation costs at most $\delta_R(u_0)$, since $h_t=\Phi$ and $0\le h_s\le1$.
Subtracting \eqref{fd:cylinder-reference} cancels $h_0(\boldsymbol v^\eta)$.
Letting $\eta\downarrow0$ gives the lower and upper comparisons, respectively,
with error $b_K+\delta_R(u_0)$.
For a nonconstant bounded signed $\Psi$, apply the result to
$(\Psi-\inf\Psi)/\operatorname{osc}(\Psi)$ and rescale.
The boundary term retains $A_\Psi$, while the exit term becomes
$\operatorname{osc}(\Psi)\delta_R(u_0)$. For constant $\Psi$, the
expectations agree.
\end{proof}

\end{appendices}

\end{document}